\RequirePackage{fix-cm}
\documentclass[10pt,a4paper]{article}
\usepackage[left=18.5mm,right=18.5mm,top=17.5mm,bottom=18mm,headheight=10bp,headsep=9bp,footskip=17bp]{geometry}
\usepackage{fontspec}
\usepackage{amsmath,amssymb,array,booktabs,tabularx,graphicx,xcolor,tikz}
\usetikzlibrary{calc,arrows.meta,positioning,angles,quotes,decorations.pathreplacing}
\usepackage[unicode,hidelinks]{hyperref}
\hypersetup{pdftitle={Classification of Common Neighbor Numbers for Convex Monohedral Plane Tilings},pdfauthor={Yahui Yang, Erxiao Wang}}
\IfFontExistsTF{Times New Roman}{\setmainfont{Times New Roman}}{}
\makeatletter
\renewcommand\section{\@startsection{section}{1}{0pt}{-10bp plus -2bp minus -1bp}{5bp}{\normalfont\large\bfseries\raggedright}}
\renewcommand\subsection{\@startsection{subsection}{2}{0pt}{-7bp plus -1bp minus -1bp}{3bp}{\normalfont\normalsize\bfseries\raggedright}}
\makeatother
\newsavebox{\figbox}\newsavebox{\interbox}
\newcommand{\statement}[2]{\par\smallskip\noindent\textbf{#1.}\enspace #2\par\smallskip}
\newcommand{\captiontext}[1]{{\centering\fontsize{8.5bp}{11.5bp}\selectfont #1\par}}
\newenvironment{paperTable}{%
  \par\addvspace{6bp plus 1bp minus 1bp}%
  \noindent\begin{minipage}{\linewidth}%
  \centering\fontsize{9bp}{11bp}\selectfont
}{%
  \par\end{minipage}\par
  \addvspace{6bp plus 1bp minus 1bp}%
}
\newcommand{\paperTableHead}[1]{{\bfseries\boldmath #1}}
\newcommand{\paperTableCaption}[2]{%
  \textbf{#1}\quad #2\par\vspace{3bp}%
}
\newcommand{\paperTableSubtitle}[1]{%
  \textit{#1}\par\vspace{3bp}%
}
\makeatletter
\def\ps@paper{\def\@oddhead{\hfil\fontsize{8bp}{9bp}\selectfont Classification of Common Neighbor Numbers for Convex Monohedral Plane Tilings\hfil}%
 \let\@evenhead\@oddhead\def\@oddfoot{\hfil\small\thepage\hfil}\let\@evenfoot\@oddfoot}
\makeatother
\definecolor{paperEdge}{HTML}{354553}
\definecolor{paperLight}{HTML}{CFE1EB}
\definecolor{paperDark}{HTML}{ACCBD9}
\definecolor{paperTeal}{HTML}{A6CEC5}
\definecolor{paperWarm}{HTML}{F1BA8C}
\definecolor{paperSand}{HTML}{F2E4C9}
\definecolor{paperCut}{HTML}{A33436}

\begin{document}
\fontsize{9.9bp}{11.85bp}\selectfont
\setlength{\abovedisplayskip}{4bp}\setlength{\belowdisplayskip}{4bp}
\setlength{\abovedisplayshortskip}{2.5bp}\setlength{\belowdisplayshortskip}{3bp}
\thispagestyle{plain}
\newif\ifcomputationsattached

\begin{center}
  {\fontsize{16bp}{19bp}\selectfont\bfseries
  Classification of Common Neighbor Numbers for Convex Monohedral Plane Tilings\par}

  \vspace{5bp}
  {\large Yahui Yang\qquad Jie Wu\qquad Erxiao Wang\footnotemark\par }

  \vspace{3bp}
  Zhejiang Normal University\par
\end{center}

\footnotetext{Corresponding author (wang.eric@zjnu.edu.cn).
Research was supported by National Natural Science Foundation of China
NSFC-RGC 12361161603.}

\begin{center}
\begin{minipage}{0.96\linewidth}
\fontsize{9.5bp}{13bp}\selectfont
{\centering\textbf{Abstract}\par}
\smallskip
\noindent We study the common neighbor numbers of tilings of the Euclidean plane by congruent copies of a single compact convex set with nonempty interior. The tilings need not be edge-to-edge or periodic, and two distinct tiles are neighbors if they share a point. Using face curvature estimates on disks, angle incidence counts and side matching, we restrict the possible local configurations, reduce the problem to finitely many cases and verify these cases by exact arithmetic. We prove that the common neighbor numbers of convex monohedral tilings of the plane are precisely
\[
  \mathbf{6,7,8,9,10,12,14,16,21},
\]
thereby excluding the seven previously undecided integers \textbf{11, 13, 15, 17, 18, 19, 20} within the known bounds and resolving the monohedral classification problem posed by L. Fejes Tóth. 


\end{minipage}
\end{center}

\pdfbookmark[1]{1 Introduction}{chapter-1}
\section*{1\quad Introduction}
Let the Euclidean plane be tiled by congruent copies of a compact convex set $P$ with nonempty interior. Two distinct tiles are neighbors if they have a point in common, even if they meet at only one point. If every tile has exactly $N$ neighbors, we call $N$ the common neighbor number of the tiling. Reflections are allowed. We assume neither that the tiling is edge-to-edge nor that it is periodic.

The problem has its origins in László Fejes Tóth's work on packings with a constant number of neighbors [6]. He constructed nine convex monohedral tilings of the plane with common neighbor numbers $6,7,8,9,10,12,14,16,21$ and asked again in 1975 whether any other value could occur [7]. These constructions provided the starting point for subsequent work and establish the existence part of our classification. More generally, Fejes Tóth wrote $K(N)$ for the minimum number of convex polygonal prototiles needed to realize common neighbor number $N$. The monohedral problem is therefore to determine the integers $N$ for which $K(N)=1$. It appears as Problem C13 in the problem collection of Croft, Falconer, and Guy [4]. Adams also records the conjecture that these nine values exhaust the monohedral case [1].

Gábor Fejes Tóth studied the problem with more than one prototile. He proved that every integer $N\ge6$ occurs as the common neighbor number of a tiling by convex polygons and that $K(N)\le\lfloor(N+1)/2\rfloor$ for all such $N$ [5]. His tiling with 11 neighbors uses just two convex polygonal prototiles [7], as do Wegner's construction with 13 neighbors and the construction of Friedman and van der Zwaag with 15 neighbors [7, 8]. László Fejes Tóth's nine examples thus give the starting point for the monohedral classification, while Gábor Fejes Tóth's bound and two-prototile construction show how the number of available prototiles affects the possible neighbor numbers.

The nine-value classification was already known under additional hypotheses. Robinson treated the case in which all tiles incident with a tiling vertex have the same interior angle there [7]. Bezdek proved the classification for edge-to-edge tilings by congruent convex polygons. He obtained the same conclusion for tilings by convex polygons with uniformly bounded diameters and inradii bounded away from zero, provided that every tile has the same number of tiling vertices on its boundary [2]. In a general monohedral tiling, a corner of one tile may lie in the interior of an edge of another, so congruent tiles need not have the same number of tiling vertices on their boundaries.

\statement{Theorem 1 (Classification of Common Neighbor Numbers)}{There exists a convex monohedral plane tiling in which every tile has exactly $N$ neighbors if and only if
\[
N\in\{6,\allowbreak 7,\allowbreak 8,\allowbreak 9,\allowbreak 10,\allowbreak 12,\allowbreak 14,\allowbreak 16,\allowbreak 21\}.
\]}

\par\smallskip\noindent\begin{minipage}{\linewidth}
\noindent\makebox[\linewidth][c]{\sbox{\figbox}{%
\begin{tikzpicture}[x=0.88bp,y=-0.88bp,line join=round,
  surrounding/.style={draw=figOnePale,fill=white,line width=.35bp},
  neighbor/.style={draw=figOneInk,fill=figOneTeal,line width=.52bp},
  central/.style={draw=figOneInk,fill=figOneOrange,line width=.75bp}]
\definecolor{figOneInk}{HTML}{354553}
\definecolor{figOnePale}{HTML}{CFD7DD}
\definecolor{figOneTeal}{HTML}{A6CEC5}
\definecolor{figOneOrange}{HTML}{F1BA8C}
\begin{scope}[shift={(0,0)}]
\draw[figOnePale,line width=.4bp] (0,0) rectangle (160,147);
\begin{scope}\clip (4,6) rectangle (156,127);
\path[surrounding] (19.215,-15.400) -- (-1.053,-27.096) -- (-21.318,-15.400) -- (-21.318,8.000) -- (-1.053,19.704) -- (19.215,8.000) -- cycle;
\path[surrounding] (19.215,54.804) -- (-1.053,43.100) -- (-21.318,54.796) -- (-21.318,78.204) -- (-1.053,89.896) -- (19.215,78.204) -- cycle;
\path[surrounding] (39.471,19.704) -- (19.215,8.000) -- (-1.053,19.704) -- (-1.053,43.100) -- (19.215,54.804) -- (39.471,43.100) -- cycle;
\path[surrounding] (59.736,-15.400) -- (39.471,-27.096) -- (19.215,-15.400) -- (19.215,8.000) -- (39.471,19.704) -- (59.736,8.000) -- cycle;
\path[surrounding] (19.215,125.000) -- (-1.053,113.296) -- (-21.318,125.000) -- (-21.318,148.396) -- (-1.053,160.091) -- (19.215,148.396) -- cycle;
\path[surrounding] (39.471,89.896) -- (19.215,78.204) -- (-1.053,89.896) -- (-1.053,113.296) -- (19.215,125.000) -- (39.471,113.296) -- cycle;
\path[surrounding] (100.265,-15.400) -- (80.000,-27.096) -- (59.736,-15.400) -- (59.736,8.000) -- (80.000,19.704) -- (100.265,8.000) -- cycle;
\path[surrounding] (59.736,125.000) -- (39.471,113.296) -- (19.215,125.000) -- (19.215,148.396) -- (39.471,160.091) -- (59.736,148.396) -- cycle;
\path[surrounding] (140.785,-15.400) -- (120.529,-27.096) -- (100.265,-15.400) -- (100.265,8.000) -- (120.529,19.704) -- (140.785,8.000) -- cycle;
\path[surrounding] (100.265,125.000) -- (80.000,113.296) -- (59.736,125.000) -- (59.736,148.396) -- (80.000,160.091) -- (100.265,148.396) -- cycle;
\path[surrounding] (161.049,19.704) -- (140.785,8.000) -- (120.529,19.704) -- (120.529,43.100) -- (140.785,54.804) -- (161.049,43.100) -- cycle;
\path[surrounding] (181.318,-15.400) -- (161.049,-27.096) -- (140.785,-15.400) -- (140.785,8.000) -- (161.049,19.704) -- (181.318,8.000) -- cycle;
\path[surrounding] (140.785,125.000) -- (120.529,113.296) -- (100.265,125.000) -- (100.265,148.396) -- (120.529,160.091) -- (140.785,148.396) -- cycle;
\path[surrounding] (161.049,89.896) -- (140.785,78.204) -- (120.529,89.896) -- (120.529,113.296) -- (140.785,125.000) -- (161.049,113.296) -- cycle;
\path[surrounding] (181.318,54.804) -- (161.049,43.100) -- (140.785,54.804) -- (140.785,78.204) -- (161.049,89.896) -- (181.318,78.204) -- cycle;
\path[surrounding] (181.318,125.000) -- (161.049,113.296) -- (140.785,125.000) -- (140.785,148.396) -- (161.049,160.091) -- (181.318,148.396) -- cycle;
\path[neighbor] (59.736,54.804) -- (39.471,43.100) -- (19.215,54.804) -- (19.215,78.204) -- (39.471,89.896) -- (59.736,78.204) -- cycle;
\path[neighbor] (80.000,19.704) -- (59.736,8.000) -- (39.471,19.704) -- (39.471,43.100) -- (59.736,54.804) -- (80.000,43.100) -- cycle;
\path[neighbor] (80.000,89.896) -- (59.736,78.204) -- (39.471,89.896) -- (39.471,113.296) -- (59.736,125.000) -- (80.000,113.296) -- cycle;
\path[neighbor] (120.529,19.704) -- (100.265,8.000) -- (80.000,19.704) -- (80.000,43.100) -- (100.265,54.804) -- (120.529,43.100) -- cycle;
\path[neighbor] (120.529,89.896) -- (100.265,78.204) -- (80.000,89.896) -- (80.000,113.296) -- (100.265,125.000) -- (120.529,113.296) -- cycle;
\path[neighbor] (140.785,54.804) -- (120.529,43.100) -- (100.265,54.804) -- (100.265,78.204) -- (120.529,89.896) -- (140.785,78.204) -- cycle;
\path[central] (100.265,54.804) -- (80.000,43.100) -- (59.736,54.804) -- (59.736,78.204) -- (80.000,89.896) -- (100.265,78.204) -- cycle;
\end{scope}
\node[font=\small,inner sep=0pt] at (80,137) {(a) $N=6$};
\end{scope}
\begin{scope}[shift={(167,0)}]
\draw[figOnePale,line width=.4bp] (0,0) rectangle (160,147);
\begin{scope}\clip (4,6) rectangle (156,127);
\path[surrounding] (-28.570,75.190) -- (14.861,75.190) -- (14.861,53.468) -- (-6.861,31.759) -- (-28.570,53.468) -- cycle;
\path[surrounding] (-28.570,75.190) -- (14.861,75.190) -- (14.861,96.899) -- (-6.861,118.608) -- (-28.570,96.899) -- cycle;
\path[surrounding] (-6.861,10.041) -- (36.570,10.041) -- (36.570,-11.672) -- (14.861,-33.390) -- (-6.861,-11.672) -- cycle;
\path[surrounding] (-6.861,10.041) -- (36.570,10.041) -- (36.570,31.759) -- (14.861,53.468) -- (-6.861,31.759) -- cycle;
\path[surrounding] (-6.861,140.330) -- (36.570,140.330) -- (36.570,118.608) -- (14.861,96.899) -- (-6.861,118.608) -- cycle;
\path[surrounding] (36.570,10.041) -- (80.001,10.041) -- (80.001,-11.672) -- (58.292,-33.390) -- (36.570,-11.672) -- cycle;
\path[surrounding] (36.570,140.330) -- (80.001,140.330) -- (80.001,118.608) -- (58.292,96.899) -- (36.570,118.608) -- cycle;
\path[surrounding] (80.001,10.041) -- (123.432,10.041) -- (123.432,-11.672) -- (101.710,-33.390) -- (80.001,-11.672) -- cycle;
\path[surrounding] (80.001,140.330) -- (123.432,140.330) -- (123.432,118.608) -- (101.710,96.899) -- (80.001,118.608) -- cycle;
\path[surrounding] (123.432,10.041) -- (166.858,10.041) -- (166.858,-11.672) -- (145.141,-33.390) -- (123.432,-11.672) -- cycle;
\path[surrounding] (123.432,10.041) -- (166.858,10.041) -- (166.858,31.759) -- (145.141,53.468) -- (123.432,31.759) -- cycle;
\path[surrounding] (123.432,140.330) -- (166.858,140.330) -- (166.858,118.608) -- (145.141,96.899) -- (123.432,118.608) -- cycle;
\path[surrounding] (145.141,75.190) -- (188.572,75.190) -- (188.572,53.468) -- (166.858,31.759) -- (145.141,53.468) -- cycle;
\path[surrounding] (145.141,75.190) -- (188.572,75.190) -- (188.572,96.899) -- (166.858,118.608) -- (145.141,96.899) -- cycle;
\path[neighbor] (14.861,75.190) -- (58.292,75.190) -- (58.292,53.468) -- (36.570,31.759) -- (14.861,53.468) -- cycle;
\path[neighbor] (14.861,75.190) -- (58.292,75.190) -- (58.292,96.899) -- (36.570,118.608) -- (14.861,96.899) -- cycle;
\path[neighbor] (36.570,10.041) -- (80.001,10.041) -- (80.001,31.759) -- (58.292,53.468) -- (36.570,31.759) -- cycle;
\path[neighbor] (58.292,75.190) -- (101.710,75.190) -- (101.710,96.899) -- (80.001,118.608) -- (58.292,96.899) -- cycle;
\path[neighbor] (80.001,10.041) -- (123.432,10.041) -- (123.432,31.759) -- (101.710,53.468) -- (80.001,31.759) -- cycle;
\path[neighbor] (101.710,75.190) -- (145.141,75.190) -- (145.141,53.468) -- (123.432,31.759) -- (101.710,53.468) -- cycle;
\path[neighbor] (101.710,75.190) -- (145.141,75.190) -- (145.141,96.899) -- (123.432,118.608) -- (101.710,96.899) -- cycle;
\path[central] (58.292,75.190) -- (101.710,75.190) -- (101.710,53.468) -- (80.001,31.759) -- (58.292,53.468) -- cycle;
\end{scope}
\node[font=\small,inner sep=0pt] at (80,137) {(b) $N=7$};
\end{scope}
\begin{scope}[shift={(334,0)}]
\draw[figOnePale,line width=.4bp] (0,0) rectangle (160,147);
\begin{scope}\clip (4,6) rectangle (156,127);
\path[surrounding] (-9.712,156.208) -- (26.179,156.208) -- (26.179,120.322) -- (-9.712,120.322) -- cycle;
\path[surrounding] (-9.712,120.322) -- (26.179,120.322) -- (26.179,84.440) -- (-9.712,84.440) -- cycle;
\path[surrounding] (-9.712,84.440) -- (26.179,84.440) -- (26.179,48.558) -- (-9.712,48.558) -- cycle;
\path[surrounding] (-9.712,48.558) -- (26.179,48.558) -- (26.179,12.680) -- (-9.712,12.680) -- cycle;
\path[surrounding] (-9.712,12.680) -- (26.179,12.680) -- (26.179,-23.210) -- (-9.712,-23.210) -- cycle;
\path[surrounding] (26.179,156.208) -- (62.061,156.208) -- (62.061,120.322) -- (26.179,120.322) -- cycle;
\path[surrounding] (26.179,12.680) -- (62.061,12.680) -- (62.061,-23.210) -- (26.179,-23.210) -- cycle;
\path[surrounding] (62.061,156.208) -- (97.938,156.208) -- (97.938,120.322) -- (62.061,120.322) -- cycle;
\path[surrounding] (62.061,12.680) -- (97.938,12.680) -- (97.938,-23.210) -- (62.061,-23.210) -- cycle;
\path[surrounding] (97.938,156.208) -- (133.820,156.208) -- (133.820,120.322) -- (97.938,120.322) -- cycle;
\path[surrounding] (97.938,12.680) -- (133.820,12.680) -- (133.820,-23.210) -- (97.938,-23.210) -- cycle;
\path[surrounding] (133.820,156.208) -- (169.711,156.208) -- (169.711,120.322) -- (133.820,120.322) -- cycle;
\path[surrounding] (133.820,120.322) -- (169.711,120.322) -- (169.711,84.440) -- (133.820,84.440) -- cycle;
\path[surrounding] (133.820,84.440) -- (169.711,84.440) -- (169.711,48.558) -- (133.820,48.558) -- cycle;
\path[surrounding] (133.820,48.558) -- (169.711,48.558) -- (169.711,12.680) -- (133.820,12.680) -- cycle;
\path[surrounding] (133.820,12.680) -- (169.711,12.680) -- (169.711,-23.210) -- (133.820,-23.210) -- cycle;
\path[neighbor] (26.179,120.322) -- (62.061,120.322) -- (62.061,84.440) -- (26.179,84.440) -- cycle;
\path[neighbor] (26.179,84.440) -- (62.061,84.440) -- (62.061,48.558) -- (26.179,48.558) -- cycle;
\path[neighbor] (26.179,48.558) -- (62.061,48.558) -- (62.061,12.680) -- (26.179,12.680) -- cycle;
\path[neighbor] (62.061,120.322) -- (97.938,120.322) -- (97.938,84.440) -- (62.061,84.440) -- cycle;
\path[neighbor] (62.061,48.558) -- (97.938,48.558) -- (97.938,12.680) -- (62.061,12.680) -- cycle;
\path[neighbor] (97.938,120.322) -- (133.820,120.322) -- (133.820,84.440) -- (97.938,84.440) -- cycle;
\path[neighbor] (97.938,84.440) -- (133.820,84.440) -- (133.820,48.558) -- (97.938,48.558) -- cycle;
\path[neighbor] (97.938,48.558) -- (133.820,48.558) -- (133.820,12.680) -- (97.938,12.680) -- cycle;
\path[central] (62.061,84.440) -- (97.938,84.440) -- (97.938,48.558) -- (62.061,48.558) -- cycle;
\end{scope}
\node[font=\small,inner sep=0pt] at (80,137) {(c) $N=8$};
\end{scope}
\begin{scope}[shift={(0,153)}]
\draw[figOnePale,line width=.4bp] (0,0) rectangle (160,147);
\begin{scope}\clip (4,6) rectangle (156,127);
\path[surrounding] (7.171,75.212) -- (-24.498,75.212) -- (-24.498,93.488) -- (-8.668,102.629) -- cycle;
\path[surrounding] (7.171,75.212) -- (-8.668,47.778) -- (-24.498,56.931) -- (-24.498,75.212) -- cycle;
\path[surrounding] (7.171,75.212) -- (23.001,47.778) -- (7.171,38.642) -- (-8.668,47.778) -- cycle;
\path[surrounding] (38.831,20.361) -- (7.171,20.361) -- (7.171,38.642) -- (23.001,47.778) -- cycle;
\path[surrounding] (-24.498,20.361) -- (-8.668,47.778) -- (7.171,38.642) -- (7.171,20.361) -- cycle;
\path[surrounding] (-24.498,20.361) -- (7.171,20.361) -- (7.171,2.081) -- (-8.668,-7.060) -- cycle;
\path[surrounding] (38.831,20.361) -- (23.001,-7.060) -- (7.171,2.081) -- (7.171,20.361) -- cycle;
\path[surrounding] (38.831,20.361) -- (54.670,-7.060) -- (38.831,-16.209) -- (23.001,-7.060) -- cycle;
\path[surrounding] (-24.498,130.059) -- (7.171,130.059) -- (7.171,111.769) -- (-8.668,102.629) -- cycle;
\path[surrounding] (38.831,130.059) -- (23.001,102.629) -- (7.171,111.769) -- (7.171,130.059) -- cycle;
\path[surrounding] (7.171,75.212) -- (-8.668,102.629) -- (7.171,111.769) -- (23.001,102.629) -- cycle;
\path[surrounding] (38.831,130.059) -- (54.670,102.629) -- (38.831,93.488) -- (23.001,102.629) -- cycle;
\path[surrounding] (7.171,75.212) -- (23.001,102.629) -- (38.831,93.488) -- (38.831,75.212) -- cycle;
\path[surrounding] (7.171,75.212) -- (38.831,75.212) -- (38.831,56.931) -- (23.001,47.778) -- cycle;
\path[surrounding] (38.831,20.361) -- (23.001,47.778) -- (38.831,56.931) -- (54.670,47.778) -- cycle;
\path[surrounding] (38.831,20.361) -- (54.670,47.778) -- (70.500,38.642) -- (70.500,20.361) -- cycle;
\path[surrounding] (38.831,20.361) -- (70.500,20.361) -- (70.500,2.081) -- (54.670,-7.060) -- cycle;
\path[surrounding] (102.169,20.361) -- (86.331,-7.060) -- (70.500,2.081) -- (70.500,20.361) -- cycle;
\path[surrounding] (102.169,20.361) -- (118.000,-7.060) -- (102.169,-16.209) -- (86.331,-7.060) -- cycle;
\path[surrounding] (38.831,130.059) -- (70.500,130.059) -- (70.500,111.769) -- (54.670,102.629) -- cycle;
\path[surrounding] (102.169,130.059) -- (86.331,102.629) -- (70.500,111.769) -- (70.500,130.059) -- cycle;
\path[surrounding] (102.169,130.059) -- (118.000,102.629) -- (102.169,93.488) -- (86.331,102.629) -- cycle;
\path[surrounding] (133.830,75.212) -- (149.669,47.778) -- (133.830,38.642) -- (118.000,47.778) -- cycle;
\path[surrounding] (165.499,20.361) -- (133.830,20.361) -- (133.830,38.642) -- (149.669,47.778) -- cycle;
\path[surrounding] (102.169,20.361) -- (118.000,47.778) -- (133.830,38.642) -- (133.830,20.361) -- cycle;
\path[surrounding] (102.169,20.361) -- (133.830,20.361) -- (133.830,2.081) -- (118.000,-7.060) -- cycle;
\path[surrounding] (165.499,20.361) -- (149.669,-7.060) -- (133.830,2.081) -- (133.830,20.361) -- cycle;
\path[surrounding] (165.499,20.361) -- (181.329,-7.060) -- (165.499,-16.209) -- (149.669,-7.060) -- cycle;
\path[surrounding] (102.169,130.059) -- (133.830,130.059) -- (133.830,111.769) -- (118.000,102.629) -- cycle;
\path[surrounding] (165.499,130.059) -- (149.669,102.629) -- (133.830,111.769) -- (133.830,130.059) -- cycle;
\path[surrounding] (133.830,75.212) -- (118.000,102.629) -- (133.830,111.769) -- (149.669,102.629) -- cycle;
\path[surrounding] (165.499,130.059) -- (181.329,102.629) -- (165.499,93.488) -- (149.669,102.629) -- cycle;
\path[surrounding] (133.830,75.212) -- (149.669,102.629) -- (165.499,93.488) -- (165.499,75.212) -- cycle;
\path[surrounding] (133.830,75.212) -- (165.499,75.212) -- (165.499,56.931) -- (149.669,47.778) -- cycle;
\path[surrounding] (165.499,20.361) -- (149.669,47.778) -- (165.499,56.931) -- (181.329,47.778) -- cycle;
\path[neighbor] (70.500,75.212) -- (38.831,75.212) -- (38.831,93.488) -- (54.670,102.629) -- cycle;
\path[neighbor] (70.500,75.212) -- (54.670,47.778) -- (38.831,56.931) -- (38.831,75.212) -- cycle;
\path[neighbor] (70.500,75.212) -- (86.331,47.778) -- (70.500,38.642) -- (54.670,47.778) -- cycle;
\path[neighbor] (102.169,20.361) -- (70.500,20.361) -- (70.500,38.642) -- (86.331,47.778) -- cycle;
\path[neighbor] (70.500,75.212) -- (54.670,102.629) -- (70.500,111.769) -- (86.331,102.629) -- cycle;
\path[neighbor] (133.830,75.212) -- (102.169,75.212) -- (102.169,93.488) -- (118.000,102.629) -- cycle;
\path[neighbor] (70.500,75.212) -- (86.331,102.629) -- (102.169,93.488) -- (102.169,75.212) -- cycle;
\path[neighbor] (133.830,75.212) -- (118.000,47.778) -- (102.169,56.931) -- (102.169,75.212) -- cycle;
\path[neighbor] (102.169,20.361) -- (86.331,47.778) -- (102.169,56.931) -- (118.000,47.778) -- cycle;
\path[central] (70.500,75.212) -- (102.169,75.212) -- (102.169,56.931) -- (86.331,47.778) -- cycle;
\end{scope}
\node[font=\small,inner sep=0pt] at (80,137) {(d) $N=9$};
\end{scope}
\begin{scope}[shift={(167,153)}]
\draw[figOnePale,line width=.4bp] (0,0) rectangle (160,147);
\begin{scope}\clip (4,6) rectangle (156,127);
\path[surrounding] (-16.958,5.500) -- (-16.958,32.018) -- (6.000,18.761) -- (6.000,-7.761) -- cycle;
\path[surrounding] (-16.958,85.071) -- (6.000,71.802) -- (-16.958,58.540) -- (-39.930,71.802) -- cycle;
\path[surrounding] (-16.958,85.071) -- (-16.958,111.589) -- (6.000,98.328) -- (6.000,71.802) -- cycle;
\path[surrounding] (6.000,45.279) -- (28.971,32.018) -- (6.000,18.761) -- (-16.958,32.018) -- cycle;
\path[surrounding] (6.000,45.279) -- (-16.958,32.018) -- (-16.958,58.540) -- (6.000,71.802) -- cycle;
\path[surrounding] (6.000,45.279) -- (6.000,71.802) -- (28.971,58.540) -- (28.971,32.018) -- cycle;
\path[surrounding] (28.971,5.500) -- (6.000,-7.761) -- (6.000,18.761) -- (28.971,32.018) -- cycle;
\path[surrounding] (28.971,5.500) -- (28.971,32.018) -- (51.943,18.761) -- (51.943,-7.761) -- cycle;
\path[surrounding] (6.000,124.851) -- (28.971,111.589) -- (6.000,98.328) -- (-16.958,111.589) -- cycle;
\path[surrounding] (6.000,124.851) -- (-16.958,111.589) -- (-16.958,138.112) -- (6.000,151.369) -- cycle;
\path[surrounding] (6.000,124.851) -- (6.000,151.369) -- (28.971,138.112) -- (28.971,111.589) -- cycle;
\path[surrounding] (28.971,85.071) -- (6.000,71.802) -- (6.000,98.328) -- (28.971,111.589) -- cycle;
\path[surrounding] (51.943,45.279) -- (74.910,32.018) -- (51.943,18.761) -- (28.971,32.018) -- cycle;
\path[surrounding] (74.910,5.500) -- (51.943,-7.761) -- (51.943,18.761) -- (74.910,32.018) -- cycle;
\path[surrounding] (74.910,5.500) -- (74.910,32.018) -- (97.881,18.761) -- (97.881,-7.761) -- cycle;
\path[surrounding] (51.943,124.851) -- (74.910,111.589) -- (51.943,98.328) -- (28.971,111.589) -- cycle;
\path[surrounding] (51.943,124.851) -- (28.971,111.589) -- (28.971,138.112) -- (51.943,151.369) -- cycle;
\path[surrounding] (51.943,124.851) -- (51.943,151.369) -- (74.910,138.112) -- (74.910,111.589) -- cycle;
\path[surrounding] (97.881,45.279) -- (120.853,32.018) -- (97.881,18.761) -- (74.910,32.018) -- cycle;
\path[surrounding] (120.853,5.500) -- (97.881,-7.761) -- (97.881,18.761) -- (120.853,32.018) -- cycle;
\path[surrounding] (120.853,5.500) -- (120.853,32.018) -- (143.820,18.761) -- (143.820,-7.761) -- cycle;
\path[surrounding] (97.881,124.851) -- (120.853,111.589) -- (97.881,98.328) -- (74.910,111.589) -- cycle;
\path[surrounding] (97.881,124.851) -- (74.910,111.589) -- (74.910,138.112) -- (97.881,151.369) -- cycle;
\path[surrounding] (97.881,124.851) -- (97.881,151.369) -- (120.853,138.112) -- (120.853,111.589) -- cycle;
\path[surrounding] (120.853,85.071) -- (120.853,111.589) -- (143.820,98.328) -- (143.820,71.802) -- cycle;
\path[surrounding] (143.820,45.279) -- (166.783,32.018) -- (143.820,18.761) -- (120.853,32.018) -- cycle;
\path[surrounding] (143.820,45.279) -- (120.853,32.018) -- (120.853,58.540) -- (143.820,71.802) -- cycle;
\path[surrounding] (143.820,45.279) -- (143.820,71.802) -- (166.783,58.540) -- (166.783,32.018) -- cycle;
\path[surrounding] (166.783,5.500) -- (143.820,-7.761) -- (143.820,18.761) -- (166.783,32.018) -- cycle;
\path[surrounding] (143.820,124.851) -- (166.783,111.589) -- (143.820,98.328) -- (120.853,111.589) -- cycle;
\path[surrounding] (143.820,124.851) -- (120.853,111.589) -- (120.853,138.112) -- (143.820,151.369) -- cycle;
\path[surrounding] (143.820,124.851) -- (143.820,151.369) -- (166.783,138.112) -- (166.783,111.589) -- cycle;
\path[surrounding] (166.783,85.071) -- (189.754,71.802) -- (166.783,58.540) -- (143.820,71.802) -- cycle;
\path[surrounding] (166.783,85.071) -- (143.820,71.802) -- (143.820,98.328) -- (166.783,111.589) -- cycle;
\path[neighbor] (28.971,85.071) -- (51.943,71.802) -- (28.971,58.540) -- (6.000,71.802) -- cycle;
\path[neighbor] (28.971,85.071) -- (28.971,111.589) -- (51.943,98.328) -- (51.943,71.802) -- cycle;
\path[neighbor] (51.943,45.279) -- (28.971,32.018) -- (28.971,58.540) -- (51.943,71.802) -- cycle;
\path[neighbor] (51.943,45.279) -- (51.943,71.802) -- (74.910,58.540) -- (74.910,32.018) -- cycle;
\path[neighbor] (74.910,85.071) -- (51.943,71.802) -- (51.943,98.328) -- (74.910,111.589) -- cycle;
\path[neighbor] (74.910,85.071) -- (74.910,111.589) -- (97.881,98.328) -- (97.881,71.802) -- cycle;
\path[neighbor] (97.881,45.279) -- (74.910,32.018) -- (74.910,58.540) -- (97.881,71.802) -- cycle;
\path[neighbor] (97.881,45.279) -- (97.881,71.802) -- (120.853,58.540) -- (120.853,32.018) -- cycle;
\path[neighbor] (120.853,85.071) -- (143.820,71.802) -- (120.853,58.540) -- (97.881,71.802) -- cycle;
\path[neighbor] (120.853,85.071) -- (97.881,71.802) -- (97.881,98.328) -- (120.853,111.589) -- cycle;
\path[central] (74.910,85.071) -- (97.881,71.802) -- (74.910,58.540) -- (51.943,71.802) -- cycle;
\end{scope}
\node[font=\small,inner sep=0pt] at (80,137) {(e) $N=10$};
\end{scope}
\begin{scope}[shift={(334,153)}]
\draw[figOnePale,line width=.4bp] (0,0) rectangle (160,147);
\begin{scope}\clip (4,6) rectangle (156,127);
\path[surrounding] (4.001,52.591) -- (23.001,19.682) -- (-14.999,19.682) -- cycle;
\path[surrounding] (-14.999,19.682) -- (23.001,19.682) -- (4.001,-13.228) -- cycle;
\path[surrounding] (23.001,19.682) -- (42.000,-13.228) -- (4.001,-13.228) -- cycle;
\path[surrounding] (4.001,118.411) -- (23.001,85.501) -- (-14.999,85.501) -- cycle;
\path[surrounding] (-14.999,85.501) -- (23.001,85.501) -- (4.001,52.591) -- cycle;
\path[surrounding] (23.001,85.501) -- (42.000,52.591) -- (4.001,52.591) -- cycle;
\path[surrounding] (4.001,52.591) -- (42.000,52.591) -- (23.001,19.682) -- cycle;
\path[surrounding] (42.000,52.591) -- (61.000,19.682) -- (23.001,19.682) -- cycle;
\path[surrounding] (23.001,19.682) -- (61.000,19.682) -- (42.000,-13.228) -- cycle;
\path[surrounding] (61.000,19.682) -- (80.000,-13.228) -- (42.000,-13.228) -- cycle;
\path[surrounding] (-14.999,151.320) -- (23.001,151.320) -- (4.001,118.411) -- cycle;
\path[surrounding] (23.001,151.320) -- (42.000,118.411) -- (4.001,118.411) -- cycle;
\path[surrounding] (4.001,118.411) -- (42.000,118.411) -- (23.001,85.501) -- cycle;
\path[surrounding] (61.000,19.682) -- (98.999,19.682) -- (80.000,-13.228) -- cycle;
\path[surrounding] (98.999,19.682) -- (117.999,-13.228) -- (80.000,-13.228) -- cycle;
\path[surrounding] (23.001,151.320) -- (61.000,151.320) -- (42.000,118.411) -- cycle;
\path[surrounding] (61.000,151.320) -- (80.000,118.411) -- (42.000,118.411) -- cycle;
\path[surrounding] (117.999,52.591) -- (136.999,19.682) -- (98.999,19.682) -- cycle;
\path[surrounding] (98.999,19.682) -- (136.999,19.682) -- (117.999,-13.228) -- cycle;
\path[surrounding] (136.999,19.682) -- (155.998,-13.228) -- (117.999,-13.228) -- cycle;
\path[surrounding] (61.000,151.320) -- (98.999,151.320) -- (80.000,118.411) -- cycle;
\path[surrounding] (98.999,151.320) -- (117.999,118.411) -- (80.000,118.411) -- cycle;
\path[surrounding] (136.999,85.501) -- (155.998,52.591) -- (117.999,52.591) -- cycle;
\path[surrounding] (117.999,52.591) -- (155.998,52.591) -- (136.999,19.682) -- cycle;
\path[surrounding] (155.998,52.591) -- (174.998,19.682) -- (136.999,19.682) -- cycle;
\path[surrounding] (136.999,19.682) -- (174.998,19.682) -- (155.998,-13.228) -- cycle;
\path[surrounding] (98.999,151.320) -- (136.999,151.320) -- (117.999,118.411) -- cycle;
\path[surrounding] (136.999,151.320) -- (155.998,118.411) -- (117.999,118.411) -- cycle;
\path[surrounding] (117.999,118.411) -- (155.998,118.411) -- (136.999,85.501) -- cycle;
\path[surrounding] (155.998,118.411) -- (174.998,85.501) -- (136.999,85.501) -- cycle;
\path[surrounding] (136.999,85.501) -- (174.998,85.501) -- (155.998,52.591) -- cycle;
\path[surrounding] (136.999,151.320) -- (174.998,151.320) -- (155.998,118.411) -- cycle;
\path[neighbor] (42.000,118.411) -- (61.000,85.501) -- (23.001,85.501) -- cycle;
\path[neighbor] (23.001,85.501) -- (61.000,85.501) -- (42.000,52.591) -- cycle;
\path[neighbor] (61.000,85.501) -- (80.000,52.591) -- (42.000,52.591) -- cycle;
\path[neighbor] (42.000,52.591) -- (80.000,52.591) -- (61.000,19.682) -- cycle;
\path[neighbor] (80.000,52.591) -- (98.999,19.682) -- (61.000,19.682) -- cycle;
\path[neighbor] (42.000,118.411) -- (80.000,118.411) -- (61.000,85.501) -- cycle;
\path[neighbor] (80.000,118.411) -- (98.999,85.501) -- (61.000,85.501) -- cycle;
\path[neighbor] (98.999,85.501) -- (117.999,52.591) -- (80.000,52.591) -- cycle;
\path[neighbor] (80.000,52.591) -- (117.999,52.591) -- (98.999,19.682) -- cycle;
\path[neighbor] (80.000,118.411) -- (117.999,118.411) -- (98.999,85.501) -- cycle;
\path[neighbor] (117.999,118.411) -- (136.999,85.501) -- (98.999,85.501) -- cycle;
\path[neighbor] (98.999,85.501) -- (136.999,85.501) -- (117.999,52.591) -- cycle;
\path[central] (61.000,85.501) -- (98.999,85.501) -- (80.000,52.591) -- cycle;
\end{scope}
\node[font=\small,inner sep=0pt] at (80,137) {(f) $N=12$};
\end{scope}
\begin{scope}[shift={(0,306)}]
\draw[figOnePale,line width=.4bp] (0,0) rectangle (160,147);
\begin{scope}\clip (4,6) rectangle (156,127);
\path[surrounding] (-1.329,141.729) -- (18.999,162.070) -- (18.999,121.401) -- cycle;
\path[surrounding] (-1.329,141.729) -- (18.999,121.401) -- (-21.670,121.401) -- cycle;
\path[surrounding] (-1.329,101.068) -- (-21.670,121.401) -- (18.999,121.401) -- cycle;
\path[surrounding] (-1.329,101.068) -- (18.999,121.401) -- (18.999,80.732) -- cycle;
\path[surrounding] (-1.329,101.068) -- (18.999,80.732) -- (-21.670,80.732) -- cycle;
\path[surrounding] (-1.329,60.399) -- (-21.670,80.732) -- (18.999,80.732) -- cycle;
\path[surrounding] (-1.329,60.399) -- (18.999,80.732) -- (18.999,40.071) -- cycle;
\path[surrounding] (-1.329,60.399) -- (18.999,40.071) -- (-21.670,40.071) -- cycle;
\path[surrounding] (-1.329,19.730) -- (-21.670,40.071) -- (18.999,40.071) -- cycle;
\path[surrounding] (-1.329,19.730) -- (18.999,40.071) -- (18.999,-0.598) -- cycle;
\path[surrounding] (-1.329,19.730) -- (18.999,-0.598) -- (-21.670,-0.598) -- cycle;
\path[surrounding] (39.331,141.729) -- (59.668,162.070) -- (59.668,121.401) -- cycle;
\path[surrounding] (39.331,141.729) -- (59.668,121.401) -- (18.999,121.401) -- cycle;
\path[surrounding] (39.331,141.729) -- (18.999,121.401) -- (18.999,162.070) -- cycle;
\path[surrounding] (39.331,101.068) -- (18.999,121.401) -- (59.668,121.401) -- cycle;
\path[surrounding] (39.331,101.068) -- (18.999,80.732) -- (18.999,121.401) -- cycle;
\path[surrounding] (39.331,60.399) -- (59.668,40.071) -- (18.999,40.071) -- cycle;
\path[surrounding] (39.331,60.399) -- (18.999,40.071) -- (18.999,80.732) -- cycle;
\path[surrounding] (39.331,19.730) -- (18.999,40.071) -- (59.668,40.071) -- cycle;
\path[surrounding] (39.331,19.730) -- (59.668,40.071) -- (59.668,-0.598) -- cycle;
\path[surrounding] (39.331,19.730) -- (59.668,-0.598) -- (18.999,-0.598) -- cycle;
\path[surrounding] (39.331,19.730) -- (18.999,-0.598) -- (18.999,40.071) -- cycle;
\path[surrounding] (80.000,141.729) -- (100.328,162.070) -- (100.328,121.401) -- cycle;
\path[surrounding] (80.000,141.729) -- (100.328,121.401) -- (59.668,121.401) -- cycle;
\path[surrounding] (80.000,141.729) -- (59.668,121.401) -- (59.668,162.070) -- cycle;
\path[surrounding] (80.000,101.068) -- (59.668,121.401) -- (100.328,121.401) -- cycle;
\path[surrounding] (80.000,19.730) -- (59.668,40.071) -- (100.328,40.071) -- cycle;
\path[surrounding] (80.000,19.730) -- (100.328,40.071) -- (100.328,-0.598) -- cycle;
\path[surrounding] (80.000,19.730) -- (100.328,-0.598) -- (59.668,-0.598) -- cycle;
\path[surrounding] (80.000,19.730) -- (59.668,-0.598) -- (59.668,40.071) -- cycle;
\path[surrounding] (120.669,141.729) -- (141.002,162.070) -- (141.002,121.401) -- cycle;
\path[surrounding] (120.669,141.729) -- (141.002,121.401) -- (100.328,121.401) -- cycle;
\path[surrounding] (120.669,141.729) -- (100.328,121.401) -- (100.328,162.070) -- cycle;
\path[surrounding] (120.669,101.068) -- (100.328,121.401) -- (141.002,121.401) -- cycle;
\path[surrounding] (120.669,101.068) -- (141.002,121.401) -- (141.002,80.732) -- cycle;
\path[surrounding] (120.669,60.399) -- (141.002,80.732) -- (141.002,40.071) -- cycle;
\path[surrounding] (120.669,60.399) -- (141.002,40.071) -- (100.328,40.071) -- cycle;
\path[surrounding] (120.669,19.730) -- (100.328,40.071) -- (141.002,40.071) -- cycle;
\path[surrounding] (120.669,19.730) -- (141.002,40.071) -- (141.002,-0.598) -- cycle;
\path[surrounding] (120.669,19.730) -- (141.002,-0.598) -- (100.328,-0.598) -- cycle;
\path[surrounding] (120.669,19.730) -- (100.328,-0.598) -- (100.328,40.071) -- cycle;
\path[surrounding] (161.330,141.729) -- (181.671,121.401) -- (141.002,121.401) -- cycle;
\path[surrounding] (161.330,141.729) -- (141.002,121.401) -- (141.002,162.070) -- cycle;
\path[surrounding] (161.330,101.068) -- (141.002,121.401) -- (181.671,121.401) -- cycle;
\path[surrounding] (161.330,101.068) -- (181.671,80.732) -- (141.002,80.732) -- cycle;
\path[surrounding] (161.330,101.068) -- (141.002,80.732) -- (141.002,121.401) -- cycle;
\path[surrounding] (161.330,60.399) -- (141.002,80.732) -- (181.671,80.732) -- cycle;
\path[surrounding] (161.330,60.399) -- (181.671,40.071) -- (141.002,40.071) -- cycle;
\path[surrounding] (161.330,60.399) -- (141.002,40.071) -- (141.002,80.732) -- cycle;
\path[surrounding] (161.330,19.730) -- (141.002,40.071) -- (181.671,40.071) -- cycle;
\path[surrounding] (161.330,19.730) -- (181.671,-0.598) -- (141.002,-0.598) -- cycle;
\path[surrounding] (161.330,19.730) -- (141.002,-0.598) -- (141.002,40.071) -- cycle;
\path[neighbor] (39.331,101.068) -- (59.668,121.401) -- (59.668,80.732) -- cycle;
\path[neighbor] (39.331,101.068) -- (59.668,80.732) -- (18.999,80.732) -- cycle;
\path[neighbor] (39.331,60.399) -- (18.999,80.732) -- (59.668,80.732) -- cycle;
\path[neighbor] (39.331,60.399) -- (59.668,80.732) -- (59.668,40.071) -- cycle;
\path[neighbor] (80.000,101.068) -- (100.328,121.401) -- (100.328,80.732) -- cycle;
\path[neighbor] (80.000,101.068) -- (100.328,80.732) -- (59.668,80.732) -- cycle;
\path[neighbor] (80.000,101.068) -- (59.668,80.732) -- (59.668,121.401) -- cycle;
\path[neighbor] (80.000,60.399) -- (100.328,80.732) -- (100.328,40.071) -- cycle;
\path[neighbor] (80.000,60.399) -- (100.328,40.071) -- (59.668,40.071) -- cycle;
\path[neighbor] (80.000,60.399) -- (59.668,40.071) -- (59.668,80.732) -- cycle;
\path[neighbor] (120.669,101.068) -- (141.002,80.732) -- (100.328,80.732) -- cycle;
\path[neighbor] (120.669,101.068) -- (100.328,80.732) -- (100.328,121.401) -- cycle;
\path[neighbor] (120.669,60.399) -- (100.328,80.732) -- (141.002,80.732) -- cycle;
\path[neighbor] (120.669,60.399) -- (100.328,40.071) -- (100.328,80.732) -- cycle;
\path[central] (80.000,60.399) -- (59.668,80.732) -- (100.328,80.732) -- cycle;
\end{scope}
\node[font=\small,inner sep=0pt] at (80,137) {(g) $N=14$};
\end{scope}
\begin{scope}[shift={(167,306)}]
\draw[figOnePale,line width=.4bp] (0,0) rectangle (160,147);
\begin{scope}\clip (4,6) rectangle (156,127);
\path[surrounding] (-2.429,43.258) -- (-2.429,81.341) -- (14.050,52.780) -- cycle;
\path[surrounding] (-2.429,43.258) -- (14.050,52.780) -- (30.542,24.228) -- cycle;
\path[surrounding] (-2.429,43.258) -- (30.542,24.228) -- (-2.429,24.228) -- cycle;
\path[surrounding] (-2.429,5.189) -- (-2.429,24.228) -- (30.542,24.228) -- cycle;
\path[surrounding] (-2.429,5.189) -- (30.542,24.228) -- (14.050,-4.329) -- cycle;
\path[surrounding] (30.542,-13.850) -- (30.542,24.228) -- (47.030,-4.329) -- cycle;
\path[surrounding] (30.542,-13.850) -- (14.050,-4.329) -- (30.542,24.228) -- cycle;
\path[surrounding] (-2.429,119.410) -- (-2.429,138.450) -- (30.542,138.450) -- cycle;
\path[surrounding] (-2.429,119.410) -- (30.542,138.450) -- (14.050,109.889) -- cycle;
\path[surrounding] (-2.429,119.410) -- (14.050,109.889) -- (-2.429,81.341) -- cycle;
\path[surrounding] (30.542,100.371) -- (30.542,138.450) -- (47.030,109.889) -- cycle;
\path[surrounding] (30.542,100.371) -- (30.542,81.341) -- (-2.429,81.341) -- cycle;
\path[surrounding] (30.542,100.371) -- (-2.429,81.341) -- (14.050,109.889) -- cycle;
\path[surrounding] (30.542,100.371) -- (14.050,109.889) -- (30.542,138.450) -- cycle;
\path[surrounding] (30.542,62.302) -- (-2.429,81.341) -- (30.542,81.341) -- cycle;
\path[surrounding] (30.542,62.302) -- (47.030,52.780) -- (30.542,24.228) -- cycle;
\path[surrounding] (30.542,62.302) -- (30.542,24.228) -- (14.050,52.780) -- cycle;
\path[surrounding] (30.542,62.302) -- (14.050,52.780) -- (-2.429,81.341) -- cycle;
\path[surrounding] (63.509,43.258) -- (80.001,52.780) -- (96.489,24.228) -- cycle;
\path[surrounding] (63.509,43.258) -- (96.489,24.228) -- (63.509,24.228) -- cycle;
\path[surrounding] (63.509,43.258) -- (63.509,24.228) -- (30.542,24.228) -- cycle;
\path[surrounding] (63.509,43.258) -- (30.542,24.228) -- (47.030,52.780) -- cycle;
\path[surrounding] (63.509,5.189) -- (30.542,24.228) -- (63.509,24.228) -- cycle;
\path[surrounding] (63.509,5.189) -- (63.509,24.228) -- (96.489,24.228) -- cycle;
\path[surrounding] (63.509,5.189) -- (96.489,24.228) -- (80.001,-4.329) -- cycle;
\path[surrounding] (63.509,5.189) -- (47.030,-4.329) -- (30.542,24.228) -- cycle;
\path[surrounding] (96.489,-13.850) -- (96.489,24.228) -- (112.972,-4.329) -- cycle;
\path[surrounding] (96.489,-13.850) -- (80.001,-4.329) -- (96.489,24.228) -- cycle;
\path[surrounding] (63.509,119.410) -- (30.542,138.450) -- (63.509,138.450) -- cycle;
\path[surrounding] (63.509,119.410) -- (63.509,138.450) -- (96.489,138.450) -- cycle;
\path[surrounding] (63.509,119.410) -- (96.489,138.450) -- (80.001,109.889) -- cycle;
\path[surrounding] (63.509,119.410) -- (47.030,109.889) -- (30.542,138.450) -- cycle;
\path[surrounding] (96.489,100.371) -- (96.489,138.450) -- (112.972,109.889) -- cycle;
\path[surrounding] (96.489,100.371) -- (112.972,109.889) -- (129.460,81.341) -- cycle;
\path[surrounding] (96.489,100.371) -- (80.001,109.889) -- (96.489,138.450) -- cycle;
\path[surrounding] (129.460,43.258) -- (129.460,81.341) -- (145.952,52.780) -- cycle;
\path[surrounding] (129.460,43.258) -- (145.952,52.780) -- (162.431,24.228) -- cycle;
\path[surrounding] (129.460,43.258) -- (162.431,24.228) -- (129.460,24.228) -- cycle;
\path[surrounding] (129.460,43.258) -- (129.460,24.228) -- (96.489,24.228) -- cycle;
\path[surrounding] (129.460,43.258) -- (96.489,24.228) -- (112.972,52.780) -- cycle;
\path[surrounding] (129.460,43.258) -- (112.972,52.780) -- (129.460,81.341) -- cycle;
\path[surrounding] (129.460,5.189) -- (96.489,24.228) -- (129.460,24.228) -- cycle;
\path[surrounding] (129.460,5.189) -- (129.460,24.228) -- (162.431,24.228) -- cycle;
\path[surrounding] (129.460,5.189) -- (162.431,24.228) -- (145.952,-4.329) -- cycle;
\path[surrounding] (129.460,5.189) -- (112.972,-4.329) -- (96.489,24.228) -- cycle;
\path[surrounding] (162.431,-13.850) -- (145.952,-4.329) -- (162.431,24.228) -- cycle;
\path[surrounding] (129.460,119.410) -- (96.489,138.450) -- (129.460,138.450) -- cycle;
\path[surrounding] (129.460,119.410) -- (129.460,138.450) -- (162.431,138.450) -- cycle;
\path[surrounding] (129.460,119.410) -- (162.431,138.450) -- (145.952,109.889) -- cycle;
\path[surrounding] (129.460,119.410) -- (145.952,109.889) -- (129.460,81.341) -- cycle;
\path[surrounding] (129.460,119.410) -- (129.460,81.341) -- (112.972,109.889) -- cycle;
\path[surrounding] (129.460,119.410) -- (112.972,109.889) -- (96.489,138.450) -- cycle;
\path[surrounding] (162.431,100.371) -- (162.431,81.341) -- (129.460,81.341) -- cycle;
\path[surrounding] (162.431,100.371) -- (129.460,81.341) -- (145.952,109.889) -- cycle;
\path[surrounding] (162.431,100.371) -- (145.952,109.889) -- (162.431,138.450) -- cycle;
\path[surrounding] (162.431,62.302) -- (129.460,81.341) -- (162.431,81.341) -- cycle;
\path[surrounding] (162.431,62.302) -- (162.431,24.228) -- (145.952,52.780) -- cycle;
\path[surrounding] (162.431,62.302) -- (145.952,52.780) -- (129.460,81.341) -- cycle;
\path[neighbor] (30.542,100.371) -- (47.030,109.889) -- (63.509,81.341) -- cycle;
\path[neighbor] (30.542,100.371) -- (63.509,81.341) -- (30.542,81.341) -- cycle;
\path[neighbor] (30.542,62.302) -- (30.542,81.341) -- (63.509,81.341) -- cycle;
\path[neighbor] (30.542,62.302) -- (63.509,81.341) -- (47.030,52.780) -- cycle;
\path[neighbor] (63.509,43.258) -- (63.509,81.341) -- (80.001,52.780) -- cycle;
\path[neighbor] (63.509,43.258) -- (47.030,52.780) -- (63.509,81.341) -- cycle;
\path[neighbor] (63.509,119.410) -- (80.001,109.889) -- (63.509,81.341) -- cycle;
\path[neighbor] (63.509,119.410) -- (63.509,81.341) -- (47.030,109.889) -- cycle;
\path[neighbor] (96.489,100.371) -- (129.460,81.341) -- (96.489,81.341) -- cycle;
\path[neighbor] (96.489,100.371) -- (96.489,81.341) -- (63.509,81.341) -- cycle;
\path[neighbor] (96.489,100.371) -- (63.509,81.341) -- (80.001,109.889) -- cycle;
\path[neighbor] (96.489,62.302) -- (96.489,81.341) -- (129.460,81.341) -- cycle;
\path[neighbor] (96.489,62.302) -- (129.460,81.341) -- (112.972,52.780) -- cycle;
\path[neighbor] (96.489,62.302) -- (112.972,52.780) -- (96.489,24.228) -- cycle;
\path[neighbor] (96.489,62.302) -- (96.489,24.228) -- (80.001,52.780) -- cycle;
\path[neighbor] (96.489,62.302) -- (80.001,52.780) -- (63.509,81.341) -- cycle;
\path[central] (96.489,62.302) -- (63.509,81.341) -- (96.489,81.341) -- cycle;
\end{scope}
\node[font=\small,inner sep=0pt] at (80,137) {(h) $N=16$};
\end{scope}
\begin{scope}[shift={(334,306)}]
\draw[figOnePale,line width=.4bp] (0,0) rectangle (160,147);
\begin{scope}\clip (4,6) rectangle (156,127);
\path[surrounding] (6.000,53.430) -- (6.000,81.911) -- (30.664,39.192) -- cycle;
\path[surrounding] (6.000,53.430) -- (30.664,39.192) -- (-18.664,39.192) -- cycle;
\path[surrounding] (6.000,24.954) -- (-18.664,39.192) -- (30.664,39.192) -- cycle;
\path[surrounding] (6.000,24.954) -- (30.664,39.192) -- (6.000,-3.527) -- cycle;
\path[surrounding] (30.664,10.712) -- (30.664,39.192) -- (55.336,-3.527) -- cycle;
\path[surrounding] (30.664,10.712) -- (6.000,-3.527) -- (30.664,39.192) -- cycle;
\path[surrounding] (6.000,110.403) -- (-18.664,124.642) -- (30.664,124.642) -- cycle;
\path[surrounding] (6.000,110.403) -- (30.664,124.642) -- (6.000,81.911) -- cycle;
\path[surrounding] (30.664,96.161) -- (6.000,81.911) -- (30.664,124.642) -- cycle;
\path[surrounding] (30.664,67.673) -- (30.664,39.192) -- (6.000,81.911) -- cycle;
\path[surrounding] (55.336,53.430) -- (80.000,39.192) -- (30.664,39.192) -- cycle;
\path[surrounding] (55.336,24.954) -- (30.664,39.192) -- (80.000,39.192) -- cycle;
\path[surrounding] (55.336,24.954) -- (80.000,39.192) -- (55.336,-3.527) -- cycle;
\path[surrounding] (55.336,24.954) -- (55.336,-3.527) -- (30.664,39.192) -- cycle;
\path[surrounding] (80.000,10.712) -- (80.000,39.192) -- (104.664,-3.527) -- cycle;
\path[surrounding] (80.000,10.712) -- (55.336,-3.527) -- (80.000,39.192) -- cycle;
\path[surrounding] (55.336,110.403) -- (30.664,124.642) -- (80.000,124.642) -- cycle;
\path[surrounding] (104.664,53.430) -- (129.336,39.192) -- (80.000,39.192) -- cycle;
\path[surrounding] (104.664,24.954) -- (80.000,39.192) -- (129.336,39.192) -- cycle;
\path[surrounding] (104.664,24.954) -- (129.336,39.192) -- (104.664,-3.527) -- cycle;
\path[surrounding] (104.664,24.954) -- (104.664,-3.527) -- (80.000,39.192) -- cycle;
\path[surrounding] (129.336,10.712) -- (129.336,39.192) -- (154.000,-3.527) -- cycle;
\path[surrounding] (129.336,10.712) -- (104.664,-3.527) -- (129.336,39.192) -- cycle;
\path[surrounding] (104.664,110.403) -- (80.000,124.642) -- (129.336,124.642) -- cycle;
\path[surrounding] (129.336,96.161) -- (129.336,124.642) -- (154.000,81.911) -- cycle;
\path[surrounding] (129.336,67.673) -- (154.000,81.911) -- (129.336,39.192) -- cycle;
\path[surrounding] (154.000,53.430) -- (178.664,39.192) -- (129.336,39.192) -- cycle;
\path[surrounding] (154.000,53.430) -- (129.336,39.192) -- (154.000,81.911) -- cycle;
\path[surrounding] (154.000,24.954) -- (129.336,39.192) -- (178.664,39.192) -- cycle;
\path[surrounding] (154.000,24.954) -- (154.000,-3.527) -- (129.336,39.192) -- cycle;
\path[surrounding] (154.000,110.403) -- (129.336,124.642) -- (178.664,124.642) -- cycle;
\path[surrounding] (154.000,110.403) -- (154.000,81.911) -- (129.336,124.642) -- cycle;
\path[neighbor] (30.664,96.161) -- (30.664,124.642) -- (55.336,81.911) -- cycle;
\path[neighbor] (30.664,96.161) -- (55.336,81.911) -- (6.000,81.911) -- cycle;
\path[neighbor] (30.664,67.673) -- (6.000,81.911) -- (55.336,81.911) -- cycle;
\path[neighbor] (30.664,67.673) -- (55.336,81.911) -- (30.664,39.192) -- cycle;
\path[neighbor] (55.336,53.430) -- (55.336,81.911) -- (80.000,39.192) -- cycle;
\path[neighbor] (55.336,53.430) -- (30.664,39.192) -- (55.336,81.911) -- cycle;
\path[neighbor] (55.336,110.403) -- (80.000,124.642) -- (55.336,81.911) -- cycle;
\path[neighbor] (55.336,110.403) -- (55.336,81.911) -- (30.664,124.642) -- cycle;
\path[neighbor] (80.000,96.161) -- (80.000,124.642) -- (104.664,81.911) -- cycle;
\path[neighbor] (80.000,96.161) -- (104.664,81.911) -- (55.336,81.911) -- cycle;
\path[neighbor] (80.000,96.161) -- (55.336,81.911) -- (80.000,124.642) -- cycle;
\path[neighbor] (80.000,67.673) -- (104.664,81.911) -- (80.000,39.192) -- cycle;
\path[neighbor] (80.000,67.673) -- (80.000,39.192) -- (55.336,81.911) -- cycle;
\path[neighbor] (104.664,53.430) -- (104.664,81.911) -- (129.336,39.192) -- cycle;
\path[neighbor] (104.664,53.430) -- (80.000,39.192) -- (104.664,81.911) -- cycle;
\path[neighbor] (104.664,110.403) -- (129.336,124.642) -- (104.664,81.911) -- cycle;
\path[neighbor] (104.664,110.403) -- (104.664,81.911) -- (80.000,124.642) -- cycle;
\path[neighbor] (129.336,96.161) -- (154.000,81.911) -- (104.664,81.911) -- cycle;
\path[neighbor] (129.336,96.161) -- (104.664,81.911) -- (129.336,124.642) -- cycle;
\path[neighbor] (129.336,67.673) -- (104.664,81.911) -- (154.000,81.911) -- cycle;
\path[neighbor] (129.336,67.673) -- (129.336,39.192) -- (104.664,81.911) -- cycle;
\path[central] (80.000,67.673) -- (55.336,81.911) -- (104.664,81.911) -- cycle;
\end{scope}
\node[font=\small,inner sep=0pt] at (80,137) {(i) $N=21$};
\end{scope}
\end{tikzpicture}%
}\ifdim\wd\figbox>\linewidth\sbox{\interbox}{\resizebox{\linewidth}{!}{\usebox{\figbox}}}\else\sbox{\interbox}{\usebox{\figbox}}\fi\ifdim\dimexpr\ht\interbox+\dp\interbox\relax>427bp\resizebox*{!}{427bp}{\usebox{\interbox}}\else\usebox{\interbox}\fi}\par\vspace{3bp}\captiontext{Figure 1\quad Convex monohedral tilings realizing the nine known common neighbor numbers, redrawn after [7].}
\end{minipage}\par\smallskip%
Figure 1 redraws the nine realizations given by Fejes Tóth [7], establishing the sufficiency of the condition in Theorem 1. For necessity, congruent compact convex tiles have a common positive inradius and a common finite circumradius. Section 2 shows that the prototile must be a convex polygon. The tiling therefore satisfies the hypotheses of the planar six-neighbor theorem for normal tilings [9], which guarantees that at least one tile has at least six neighbors. Hence $N\ge6$. On the other hand, [14] gives the upper bound $N\le21$ for convex monohedral tilings and proves rigidity in the equality case. Up to similarity, the unique tiling with $N=21$ is the $(\pi/6,\pi/6,2\pi/3)$ tiling obtained by joining the centroid of each triangle in the regular triangular grid to its three vertices. The proof of Theorem 1 thus reduces to excluding the seven integers between the two bounds that do not appear in the list:
\[
11,\quad 13,\quad 15,\quad 17,\quad 18,\quad 19,\quad 20.
\]

As $N$ decreases, more side counts and more ways for tiles to meet locally become possible. When $N>14$, the known restrictions on the number of sides and the existence of low-degree vertices force the prototile to be a triangle in one of the four families in Table 1. Combining the zero-sum balance of angle incidences with curvature estimates for groups of three tiles, we exclude $17\le N\le20$ and $N=15$ in Sections 3 and 4, respectively. When $N=13$ (Section 5), we must also consider quadrilaterals and triangles outside the four families in Table 1. A lower bound on the frequency of 3-valent full vertices restricts the quadrilaterals to three one-parameter families of angles and ultimately to finitely many rational angle spectra. Uniform curvature transfer at 4-valent half-vertices and grouping tiles into 9-valent stars exclude triangles outside the four families in Table 1. When $N=11$, the same prototile may admit 3-, 9-, and 10-valent vertices, as well as several ways to subdivide original edges and to meet with an offset. In Section 6, discharging across the inner and outer rings around 10-valent vertices first forces 9-valent vertices to occur with positive frequency, leading to the exclusion of all quadrilaterals. We then classify triangles by the rank of their angle incidence vectors, reducing the possibilities to exactly two right triangles, with smallest angles $\pi/6$ and $\pi/8$. In Section 7, we use control of the seams between orientation classes of right triangles and count the same contact segments of the tiling from both endpoints to obtain homogeneous balance equations. An explicit choice of integer dual weights yields a contradiction with the total frequency, completing the proof of Theorem 1 and giving $K(11)=K(13)=K(15)=2$. In the proof, we first reduce the continuous parameter families analytically. Several open intervals sharing a common side-length order are treated uniformly by finite local enumeration or by checking incidence weights. Exact-arithmetic programs also carry out the finite compatibility screening and verify the integer dual weights for the remaining discrete rational-angle prototiles and the final two right triangles.

\pdfbookmark[1]{2 Preliminaries and unified methods}{chapter-2}
\section*{2\quad Preliminaries and unified methods}
Let the prototile $P$ have area $A$ and diameter $D$. Every tile meeting a bounded region lies in its $D$-neighborhood. Area comparison shows that there are only finitely many such tiles, so the tiling is locally finite. The boundary of each tile is covered by its intersections with finitely many neighbors. Since two neighboring tiles have disjoint interiors, their intersection is a compact convex set in the plane with empty interior and must be either a single point or a closed line segment. Hence $P$ is a convex polygon. The number $n$ of original edges of a convex polygon that tiles the plane monohedrally satisfies $3\le n\le6$ [1]. For the general classification of convex polygons that tile the plane, see [15].

A maximal closed line segment on the boundary of a tile is called an original edge. The common endpoint of two adjacent original edges is called a corner, and its interior angle is less than $\pi$. A point where at least three tiles meet is called a tiling vertex. We denote the number of tiles meeting at a vertex $v$ by $q(v)$. The angles they contribute at $v$ sum to $2\pi$. If $v$ is a corner of every incident tile, we call $v$ a full vertex. If $v$ lies in the relative interior of an original edge of one tile and is a corner of every other incident tile, we call $v$ a half-vertex. The unique tile contributing a straight angle there is called the straight-angle tile. Section 2 of [10] counts the degree of a vertex in a spherical tiling by the number of tile corners there. This count is $q(v)$ at a full vertex and $q(v)-1$ at a half-vertex. A tiling vertex in the interior of an original edge of a tile $T$ is called a subdivision vertex of $T$. The segment between two consecutive tiling vertices on a tile boundary is shared by two tiles and is called a tiling edge (Figure 2).

\par\smallskip\noindent\begin{minipage}{\linewidth}
\noindent\makebox[\linewidth][c]{\sbox{\figbox}{%
\begin{tikzpicture}[x=1bp,y=1bp,line cap=round,line join=round]
  \definecolor{figTwoInk}{HTML}{354553}
  \definecolor{figTwoRim}{HTML}{8998A6}
  \definecolor{figTwoBlue}{HTML}{CFE1EB}
  \definecolor{figTwoTeal}{HTML}{A6CEC5}
  \definecolor{figTwoSand}{HTML}{F2E4C9}
  \definecolor{figTwoOrange}{HTML}{F1BA8C}
  \begin{scope}
    \fill[figTwoTeal] (0,0) -- (32,0) arc[start angle=0,end angle=123.69,radius=32bp] -- cycle;
    \fill[figTwoBlue] (0,0) -- (123.69:32bp) arc[start angle=123.69,end angle=243.94,radius=32bp] -- cycle;
    \fill[figTwoSand] (0,0) -- (243.94:32bp) arc[start angle=243.94,end angle=360,radius=32bp] -- cycle;
    \foreach \direction in {0,123.69,243.94}
      \draw[figTwoInk,line width=.7bp] (0,0) -- (\direction:32bp);
    \draw[figTwoRim,line width=.55bp] (0,0) circle[radius=32bp];
    \fill[figTwoInk] (0,0) circle[radius=1.55bp];
    \node[anchor=south west,inner sep=1.8bp,font=\small] at (0,0) {$v_1$};
    \node[anchor=north,inner sep=0pt,font=\small] at (0,-38) {Full vertex};
  \end{scope}
  \begin{scope}[shift={(142,0)}]
    \fill[figTwoTeal] (0,0) -- (32,0) arc[start angle=0,end angle=107.35,radius=32bp] -- cycle;
    \fill[figTwoBlue] (0,0) -- (107.35:32bp) arc[start angle=107.35,end angle=180,radius=32bp] -- cycle;
    \fill[figTwoOrange] (0,0) -- (-32,0) arc[start angle=180,end angle=360,radius=32bp] -- cycle;
    \draw[figTwoInk,line width=.7bp] (0,0) -- (107.35:32bp);
    \draw[figTwoInk,line width=.9bp] (-32,0) -- (32,0);
    \draw[figTwoRim,line width=.55bp] (0,0) circle[radius=32bp];
    \fill[figTwoInk] (0,0) circle[radius=1.55bp];
    \node[anchor=north west,inner sep=1.8bp,font=\small] at (0,0) {$v_2$};
    \node[anchor=north,inner sep=0pt,font=\small] at (0,-38) {\shortstack{Half-vertex\\(straight-angle tile in orange)}};
  \end{scope}
\end{tikzpicture}%
}\ifdim\wd\figbox>\linewidth\sbox{\interbox}{\resizebox{\linewidth}{!}{\usebox{\figbox}}}\else\sbox{\interbox}{\usebox{\figbox}}\fi\ifdim\dimexpr\ht\interbox+\dp\interbox\relax>91bp\resizebox*{!}{91bp}{\usebox{\interbox}}\else\usebox{\interbox}\fi}\par\vspace{3bp}\captiontext{Figure 2\quad The two ways in which three tiles can meet.}
\end{minipage}\par\smallskip

\subsection*{2.1\quad Tile-wise identity, face curvature, and bounded transfer}
Let $\mathcal V(T)$ denote the set of tiling vertices on the boundary of a tile $T$, and let $\mathcal V_\pi(T)$ denote the subset of subdivision vertices. Writing $m(T)=|\mathcal V(T)|$ and $h(T)=|\mathcal V_\pi(T)|$, we have $m(T)=n+h(T)$. The neighbor-count identity established in [14] relates the local degrees in a monohedral tiling:
\[
N=\sum_{v\in\mathcal V(T)}(q(v)-2),\qquad\text{equivalently,}\qquad \sum_{v\in\mathcal V(T)}q(v)=N+2m(T).\tag{2.1}
\]
Since $q(v)\ge3$ at every tiling vertex, we have $m(T)\le N$ and, for every boundary vertex, $q(v)\le N+3-n$. We denote the total contribution of the subdivision vertices to the neighbor count in (2.1) by
\[
C_T=\sum_{v\in\mathcal V_\pi(T)}(q(v)-2)\ge h(T).\tag{2.2}
\]
In particular, when $T$ is a triangle, the degrees $q_\alpha(T),q_\beta(T),q_\gamma(T)$ at its three corners satisfy $q_\alpha(T)+q_\beta(T)+q_\gamma(T)+C_T=N+6$.

Fix an origin in the plane. Let $B_R$ be the closed disk of radius $R$ centered at the origin, let $\mathcal F_R$ be the set of tiles contained in $B_R$, and set $f_R=|\mathcal F_R|$.

The face curvature of a tile $T$ is defined by [11, 14]%
\[
\kappa(T)=1-\frac{m(T)}2+\sum_{v\in\mathcal V(T)}\frac1{q(v)}.\tag{2.3}
\]
By area comparison and boundary estimates for the Euler characteristic on large disks [14], as $R\to\infty$ we have
\[
f_R=\frac{\pi R^2}{A}+O(R),\qquad \sum_{T\in\mathcal F_R}\kappa(T)=O(R).\tag{2.4}
\]
For fixed $m=m(T)$, strict convexity of $1/x$ implies that transferring part of a smaller degree to a larger one, while respecting the fixed sum and the upper and lower bounds, strictly increases the sum of reciprocals. This gives the local upper bound on face curvature [14]:
\[
\kappa(T)\le\frac{4-m(T)}6+\frac1{N+3-m(T)}.\tag{2.5}
\]
The right-hand side is strictly decreasing on $3\le m(T)\le N$. When stronger lower bounds on the degrees or specific vertex degrees are known, we use the same convexity argument to estimate sums of reciprocals.

A fixed-width annulus around the circle $\partial B_R$ meets only $O(R)$ tiles. Consider local counts or curvature transfers within a uniformly bounded distance, with uniform bounds on the number of times each tile participates and on the absolute amount of each transfer. When curvature is added to one tile and the same amount is subtracted from another, summing over $\mathcal F_R$ incurs only an $O(R)$ boundary error. Hence (2.4) continues to hold for the adjusted curvature $\widetilde\kappa(T)$.

For fixed $N$, the original curvature takes only finitely many values. The transfer amounts used here belong to a fixed finite set of rational numbers, and the number of transfers involving any tile is bounded, so the adjusted curvature also takes only finitely many values. Partition the tiles into disjoint groups of uniformly bounded diameter, counting each otherwise ungrouped tile as a group of its own. Area comparison gives a uniform bound on the number of tiles in each group. If the average curvature of every group is strictly negative, then there is a uniform constant $\eta>0$ such that $\sum_{T\in\mathcal F_R}\widetilde\kappa(T)\le-\eta f_R+O(R)$, contradicting (2.4) and $f_R\asymp R^2$. If an estimate already gives a uniform negative upper bound, we may use it directly.

More generally, suppose that $\widetilde\kappa(T)\le0$ for every tile. For any fixed $\eta>0$, the tiles satisfying $\widetilde\kappa(T)\le-\eta$ number only $O(R)$ inside the disk. Suppose each remaining tile can be assigned, within a uniformly bounded distance, to such a tile or to a group of bounded diameter containing one. If the number of times any negative-curvature tile is chosen directly or counted through a group is uniformly bounded, then $f_R=O(R)$, again a contradiction. We call this the bounded curvature-transfer principle.

\subsection*{2.2\quad Angle-incidence balance in triangles and the families arising from low-degree vertices}

For a triangular prototile, write the interior angles in nondecreasing order as $\alpha\le\beta\le\gamma$ and their opposite side lengths as $a,b,c$, respectively. Denote the corresponding corners of a tile $T$ by $p_\alpha(T),p_\beta(T),p_\gamma(T)$. The subscripts identify the three corner positions of the prototile. Each tile inherits these labels by a fixed congruence, and positions remain distinct even when their angles are equal. The type of a tiling vertex $v$ is $\tau=(r,s,t;\varepsilon)$, where $r,s,t$ are the multiplicities of $\alpha,\beta,\gamma$, respectively, and $\varepsilon=0,1$ indicates a full vertex or a half-vertex, respectively. Set $h_v=2-\varepsilon(v)$. The angle sum and degree at the vertex then satisfy%
\[
r\alpha+s\beta+t\gamma=\pi h_v,\qquad q(v)=r+s+t+\varepsilon(v)\ge3.\tag{2.6}
\]
The angle-sum equation constrains one vertex at a time. To determine whether several candidate types can occur with positive frequency in the same tiling, we must also compare the total numbers of occurrences of the three labeled angles. The angle-incidence count in [13] motivates the following lemma.

\statement{Lemma 2.1 (Zero-sum balance)}{For a triangular prototile, define the angle-deviation vector at each tiling vertex $v$ by
\[
w(v)=(r,s,t)-h_v(1,1,1).
\]
Then in the disk $B_R$ we have $\sum_{v\in B_R}w(v)=O(R)$. In particular, suppose that a linear functional $L$ is nonnegative on the vectors $w(v)$ of all admissible vertex types. The vertices for which $L(w(v))>0$ and the tiles within any fixed number of layers of them each number only $O(R)$ in $B_R$. Along a common sequence of radii tending to infinity, let $x_\tau$ be the limiting frequencies obtained by dividing the counts of each vertex type by $f_R$. For a type $\tau$, denote its degree and straight-angle indicator by $q_\tau,\varepsilon_\tau$, respectively, and write $x_\pi=\sum_\tau\varepsilon_\tau x_\tau$. Then
\[
\sum_\tau rx_\tau=\sum_\tau sx_\tau=\sum_\tau tx_\tau=\sum_\tau(2-\varepsilon_\tau)x_\tau=1,\qquad \sum_\tau x_\tau w(\tau)=0.\tag{2.7}
\]
We also have the following global degree identities and the bound in terms of the angles:
\[
\sum_\tau(q_\tau-2)x_\tau=2,\quad \sum_\tau(q_\tau-3)x_\tau=\frac{3-x_\pi}{2},\quad N=\sum_\tau q_\tau(q_\tau-2)x_\tau\le2\pi\left(\frac1\alpha+\frac1\beta+\frac1\gamma\right)-6.\tag{2.8}
\]
Furthermore, if $N$ is odd, then at least one vertex type of odd degree satisfies $x_\tau>0$.}

\noindent\textbf{Proof.} Each triangular tile contributes one angle at each of the three labeled positions. Counting first by tiles and then by vertices in $B_R$ introduces a discrepancy only in the boundary annulus of width $D$. Thus the sums of $r,s,t$ over $B_R$ are each $f_R+O(R)$. Summing (2.6) over $v\in B_R$ and using $\alpha+\beta+\gamma=\pi$ gives $\sum_{v\in B_R}h_v=f_R+O(R)$. Subtraction yields $\sum_{v\in B_R}w(v)=O(R)$. For fixed $N$ there are only finitely many admissible vertex types, so a nonnegative linear functional has a uniform positive lower bound on the types where it is positive. It is therefore positive at only $O(R)$ vertices. Since vertex degrees and the number of neighbors per tile are uniformly bounded, a neighborhood of any fixed number of layers around these vertices also contains only $O(R)$ tiles. The type counts divided by $f_R$ are uniformly bounded, and passing to a common convergent subsequence gives (2.7). The first three relations in (2.8) follow from $2\sum x_\tau=1+x_\pi$, $\sum qx_\tau=3+x_\pi$, and the identity $\sum_{v\in B_R}q(v)(q(v)-2)=Nf_R+O(R)$ obtained by summing (2.1) over the tiles. Applying the Cauchy--Schwarz inequality at each vertex to its $q$ angles, including any straight angle, gives $q^2\le2\pi(r/\alpha+s/\beta+t/\gamma+\varepsilon/\pi)$. Summing with weights $x_\tau$ and canceling $2x_\pi$ on both sides yields the last inequality in (2.8). If $N$ is odd, (2.1) forces every tile to be incident with an odd-degree vertex. Each vertex is incident with at most $N$ tiles, so $B_R$ contains at least $f_R/N$ odd-degree vertices. At least one odd-degree type therefore has positive frequency.\hfill$\square$

\statement{Lemma 2.2 (Odd neighbor numbers and 5-valent full vertices)}{Suppose that a triangular tiling has odd common neighbor number $N$ and contains neither 3-valent vertices nor 4-valent full vertices. If $p_R$ is the number of 5-valent full vertices in $B_R$, then
\[
p_R\ge\frac{f_R}{12}-O(R).\tag{2.9}
\]}

\noindent\textbf{Proof.} By (2.7), $\sum(r+s+t)=3f_R+O(R)$ and $\sum h_v=f_R+O(R)$, whence $\sum_{v\in B_R}(q(v)-6+2\varepsilon(v))=\sum_{v\in B_R}(r+s+t-3h_v)=O(R)$. In the absence of 3-valent vertices and 4-valent full vertices, the only negative summands occur at 5-valent full vertices, where the value is $-1$. For every other odd-degree vertex (a full vertex with $q\ge7$ or a half-vertex with $q\ge5$), direct calculation gives $q\le7(q-6+2\varepsilon)$. Together these vertices therefore account for at most $7p_R+O(R)$ tile incidences, while the 5-valent full vertices themselves account for $5p_R$. Since $N$ is odd, every tile is incident with an odd-degree vertex, so $f_R\le12p_R+O(R)$.\hfill$\square$

By [14], pentagonal and hexagonal prototiles satisfy $N\le8$, and quadrilateral prototiles satisfy $N\le14$. Thus, for $N\ge11$, only triangles and quadrilaterals need be considered. If $N>14$, the prototile must be a triangle, and the discharging estimate for 4-valent half-vertices in [14] guarantees a 3-valent vertex or a 4-valent full vertex. A 3-valent full vertex must satisfy $3\gamma=2\pi$, and a 3-valent half-vertex must satisfy $2\gamma+\pi=2\pi$. A 4-valent full vertex satisfies $4\gamma=2\pi$, $3\gamma+\alpha=2\pi$, or $3\gamma+\beta=2\pi$. Table 1 groups the corresponding triangular prototiles into four families $\mathrm{A},\mathrm{B},\mathrm{C},\mathrm{R}$. A subscript on the family name denotes the smallest angle of the prototile.

\begin{paperTable}
\paperTableCaption{Table 1}{The four families of triangular prototiles and their zero-sum balance functionals $E$}
\begin{tabular}{@{}cllcc@{}}
\hline\noalign{\vskip 2bp}
\paperTableHead{Family} & \paperTableHead{Angle relation} & \paperTableHead{$(\alpha,\beta,\gamma)$} & \paperTableHead{Upper bound on $\alpha$} & \paperTableHead{$E(v)$}\\\noalign{\vskip 2bp}
\hline
$\mathrm{A}$ & $3\gamma+\alpha=2\pi$ & $(\alpha,\pi/3-2\alpha/3,2\pi/3-\alpha/3)$ & $\pi/5$ & $3h_v-s-2t$\\
$\mathrm{B}$ & $3\gamma+\beta=2\pi$ & $(\alpha,\pi/2-3\alpha/2,\pi/2+\alpha/2)$ & $\pi/5$ & $2h_v-s-t$\\
$\mathrm{C}$ & $\gamma=2\pi/3$ & $(\alpha,\pi/3-\alpha,2\pi/3)$ & $\pi/6$ & $3h_v-s-2t$\\
$\mathrm{R}$ & $\gamma=\pi/2$ & $(\alpha,\pi/2-\alpha,\pi/2)$ & $\pi/4$ & $r-s$\\
\hline
\end{tabular}
\end{paperTable}

Each functional $E(v)$ in the last column of Table 1 is linear in $w(v)$, so Lemma 2.1 gives $\sum_{v\in B_R}E(v)=O(R)$. Set $u=\alpha/\pi$ and substitute the entries of Table 1 into the angle-sum equation (2.6). For the four families $\mathrm{A},\mathrm{B},\mathrm{C},\mathrm{R}$, the upper bounds $u_{\max}$ on the parameter are $1/5,1/5,1/6,1/4$, respectively. If $E<0$ and the angle-sum equation has a solution in $(0,u_{\max}]$, then the sum of the non-straight angles, an affine function of $u$, is strictly greater than $h_v\pi$ at $u=0$ and at most $h_v\pi$ at $u=u_{\max}$. These two endpoint conditions give the bounded integer ranges in Table 2. For $h_v\in\{1,2\}$, enumerating the nonnegative integer triples $(r,s,t)$ and retaining the solutions with $0<u\le u_{\max}$ yields the 35 distinct prototiles in the table, with the isosceles endpoint $\mathrm{A}_{\pi/5}=\mathrm{B}_{\pi/5}$ common to two families.

\begin{paperTable}
\paperTableCaption{Table 2}{All exceptional parameters $u=\alpha/\pi$ admitting $E<0$ in the four families}
\setlength{\tabcolsep}{2.5bp}
\begin{tabular}{@{}cllc@{}}
\hline\noalign{\vskip 2bp}
\paperTableHead{Family} & \paperTableHead{Search range ($h_v=1,2$)} & \paperTableHead{Formula for $u$} & \paperTableHead{Exceptional values of $u$}\\\noalign{\vskip 2bp}
\hline
$\mathrm{A}$ & \shortstack[l]{$s+2t>3h_v$\\$r+s+3t\le5h_v$} & $(s+2t-3h_v)/(2s+t-3r)$ & $\frac1{14},\frac1{11},\frac18,\frac2{13},\frac16,\frac15$\\[2bp]
$\mathrm{B}$ & \shortstack[l]{$s+t>2h_v$\\$r+s+3t\le5h_v$} & $(s+t-2h_v)/(3s-t-2r)$ & \shortstack[l]{$\frac1{15},\frac1{13},\frac1{11},\frac19,\frac18,\frac17,$\\[2bp]$\frac3{19},\frac16,\frac3{17},\frac2{11},\frac5{27},\frac15$}\\[2bp]
$\mathrm{C}$ & \shortstack[l]{$s+2t>3h_v$\\$r+s+4t\le6h_v$} & $(s+2t-3h_v)/(3(s-r))$ & \shortstack[l]{$\frac1{21},\frac1{18},\frac1{15},\frac1{12},\frac2{21},\frac19,$\\[2bp]$\frac18,\frac2{15},\frac17,\frac4{27},\frac5{33},\frac16$}\\[2bp]
$\mathrm{R}$ & \shortstack[l]{$s>r,\ s+t>2h_v$\\$r+s+2t\le4h_v$} & $(s+t-2h_v)/(2(s-r))$ & $\frac1{10},\frac18,\frac16,\frac15,\frac3{14},\frac14$\\
\hline
\end{tabular}
\end{paperTable}

\statement{Lemma 2.3 (Parity and upper bound for nonexceptional parameters)}{Every prototile in families $\mathrm{A}$, $\mathrm{B}$, and $\mathrm{R}$ outside Table 2 satisfies $N\le16$. For the nonexceptional parameters in families $\mathrm{A}$ and $\mathrm{B}$, $N$ must be even. For the nonexceptional parameters in family $\mathrm{R}$, $N\ne15$.}
\noindent\textbf{Proof.} Outside Table 2, every vertex satisfies $E(v)\ge0$. By Lemma 2.1, apart from $O(R)$ vertices in $B_R$ and their neighborhoods of any fixed number of layers, every vertex satisfies $E(v)=0$. For family $\mathrm{A}$, solving $E=0$ together with the angle-sum equation gives all six zero-balance types:
\[
(4,6,0;0),\ (3,4,1;0),\ (2,2,2;0),\ (1,0,3;0),\ (2,3,0;1),\ (1,1,1;1).
\]
Interchanging the first two multiplicities gives the six zero-balance types for family $\mathrm{B}$. All six types have even degree. After $O(R)$ exceptional tiles are removed, all the boundary vertices of every remaining tile have even degree, so $N$ must be even. Denote the limiting frequencies of the six types, in the order given, by $x_1,\ldots,x_6$. Substitution in (2.8) and elimination of the total angle counts give $N=16-8x_2-8x_3-16x_5-8x_6\le16$. For family $\mathrm{R}$, the zero-balance condition gives $r=s$ and $s+t=2h_v$, hence $q=2h_v+r+\varepsilon\le8$. Substituting $q(q-2)\le8(q-2)$ into (2.8) gives $N\le16$. If $N=15$, let $H_R$ be the number of half-vertices in $B_R$. Consider the identity
\[
q(q-2)=3(q-2)+6(q-3)-(q-3)(8-q).
\]

The product in the last term is nonnegative for $3\le q\le8$ and vanishes at both endpoints. The following sums run over the tiling vertices in $B_R$. The finite-disk count in the proof of Lemma 2.1 gives
\[
\sum (q-2)=2f_R+O(R),\qquad \sum(q-3)=(3f_R-H_R)/2+O(R),\qquad \sum q(q-2)=15f_R+O(R).
\]
Substituting in the identity yields $3H_R+\sum(q-3)(8-q)=O(R)$. After $O(R)$ exceptional vertices are discarded, all summands are nonnegative, and every zero-balance full vertex has degree $q=4+r\ge4$. Thus all but $O(R)$ vertices are 8-valent full vertices of type $(4,4,0;0)$. This type has no right angle and cannot account for the $f_R+O(R)$ right angles, a contradiction.\hfill$\square$

\subsection*{2.3\quad Radial edge matching, whole-edge subdivision, and cross-class seams}
Consecutive unsubdivided triangular tiles around a full vertex $v$ meet along complete edges on their common rays. Write $u_i$ for the far endpoints of the rays in order. Applying (2.1) to each tile gives%
\[
q(u_i)+q(u_{i+1})=N+6-q(v).\tag{2.10}
\]
Thus the far-endpoint degrees agree two rays apart. If the unsubdivided tiles surround a full vertex of odd degree, all far-endpoint degrees are equal. For a scalene triangle, if all radial edges at a full vertex $v$ are matched along their entire lengths, then the numbers of incident radial edge ends of lengths $a,b,c$, namely $s+t,r+t,r+s$, are all even. Hence $r,s,t$ have the same parity. For any triangle, a longest edge with no interior subdivision vertex can match only a single longest edge of the opposite tile, along its entire length. We shall also use the \textbf{longest-edge pairing result} of [14]. Suppose that $\alpha<\beta<\gamma$ and that $v$ is a full vertex. If every tile contributing an $\alpha$ angle at $v$ has no subdivision vertices and at most one $\beta$ angle occurs at its $\beta$ corner, then the multiplicities at the central vertex satisfy $r\le s$.

\statement{Corollary 2.4 (When a rational-angle triangle admits no whole-edge subdivision)}{Let the interior angles of a scalene triangle be rational multiples of $\pi$. Except for the triangle $(\pi/6,\pi/3,\pi/2)$, no original edge can be assembled end to end from two or more shorter original edges. Consequently, for these nonexceptional prototiles, an original edge joining two full vertices must coincide with a single original edge on the opposite side. For every prototile, if two original edges of unequal lengths extend along the same ray from a full vertex, the far endpoint of the shorter edge is the first subdivision vertex on the longer edge.}

\noindent\textbf{Proof.} By the triangle inequality $a+b>c$, shorter edges of different lengths cannot both appear in such a subdivision. If a longer edge is assembled from $m\ge2$ shorter edges of equal length, let $u,v$ be the angles opposite the shorter and longer edges, respectively. Then $0<u<v$, $u+v<\pi$, and $\sin u/\sin v=1/m$. Set $v'=\min\{v,\pi-v\}$, so that $0<u<v'\le\pi/2$ and $\sin v'=\sin v$. McMullen's classification of rational sine ratios [12] leaves only $u=\pi/6$, $v'=v=\pi/2$, and $m=2$. For any remaining prototile, suppose that an original edge joining two full vertices $x,y$ contains an interior subdivision vertex. The opposite tiles have corners at every subdivision vertex and at both endpoints, and each segment between consecutive points is a complete original edge of an opposite tile. This would assemble $xy$ from at least two shorter original edges. Thus $xy$ has no subdivision vertex, and since its endpoints are full vertices, it coincides with the entire opposite original edge.

Finally, if two original edges of unequal lengths issue along the same ray from a full vertex, the two tiles lie on opposite sides of the shorter edge, and no third tile meets the open segment of contact. At the far endpoint of the shorter edge, one tile contributes a corner angle and the other a straight angle. Other tiles must fill the remaining angle, so this point is the first subdivision vertex on the longer edge.\hfill$\square$

For the following three classes of right-triangle prototiles, the groups of differences between corners of tiles in distinct orientation classes intersect in $\{0\}$. Thus the corner cosets of two tiles in different classes have at most one point in common. The next lemma uses this property to control cross-class seams at full vertices and half-vertices.

\statement{Lemma 2.5 (Orientation classes and cross-class seams for right triangles)}{Let a right-triangle prototile have short leg $a=1$ and opposite angle $\alpha$, and suppose one of the following holds: (i) $\alpha=pg$, where $g=\pi/(2\ell)$, $\ell\ge2$, and $\gcd(p,\ell)=1$; (ii) the triangle is isosceles with $\alpha=\pi/4$; (iii) the leg ratio is $b/a=2$. The tiles of the tiling can then be divided into two classes according to the parity of their edge-direction index. At a full vertex, or in the interior of the open chain of non-straight angles at a half-vertex, call the common ray between consecutive tiles of different classes a \textbf{seam}. Writing $k(v)$ for the number of seams issuing from a vertex $v$, we have
\[
\sum_{\substack{v\in B_R\\v\text{ full}}}k(v)+
\sum_{\substack{v\in B_R\\v\text{ half},\,k(v)>0}}\bigl(k(v)-1\bigr)=O(R).\tag{2.11}
\]
Thus, after removing $O(R)$ exceptional vertices in $B_R$ and their neighborhoods of any fixed number of layers, no full vertex has a cross-class seam, and the open chain of non-straight angles at each half-vertex contains at most one cross-class seam.}

\noindent\textbf{Proof.} Choose a reference tile with its short leg horizontal. Interior points of any two tiles can be joined by a polygonal path that avoids tiling vertices and crosses finitely many tiling edges transversely. At each crossing, an original edge on one side is collinear with an original edge on the other. In case (i), the angle between any two edges of a tile is an integer multiple of $g$. Thus every original edge in the tiling has direction $jg\bmod\pi$, and we classify the tiles by the parity of the index $j$ of the short leg. Relative to the short leg, the indices of the long leg and the hypotenuse differ modulo $2$ by $\ell$ and $\ell-p$, respectively, and these parities are unchanged by reflection. Set $K=\mathbb Q(\cos2g)$, $s_0=\sin2g$, and $c_0=\cos g$. Since $\cot(pg)=\sin(2pg)/(1-\cos(2pg))\in s_0 K$, differences between corners of any tile with horizontal short leg lie in $V_0=K\times s_0 K$. Rotation through $2g$ and reflection in the horizontal axis both preserve $V_0$, whereas rotation through $g$ maps $V_0$ into $V_1=c_0 K\times(s_0/(2c_0))K$. By the degree formula for real cyclotomic fields, $[\mathbb Q(c_0):K]=\varphi(4\ell)/\varphi(2\ell)=2$, so $c_0\notin K$ and $V_0\cap V_1=\{0\}$. In case (ii), partition the tiles according to their pairs of leg directions $\{0,\pi/2\}$ and $\{\pi/4,3\pi/4\}$. Corner differences in the two classes lie in $\mathbb Q^2$ and $(1/\sqrt2)\mathbb Q^2$, respectively. In case (iii), $2\cos(2\alpha)=6/5$ is not an algebraic integer, so $\alpha/\pi$ is irrational, and each short-leg direction has a unique representation $k\alpha\bmod(\pi/2)$. Since $\cos(2\alpha)=3/5$ and $\sin(2\alpha)=4/5$, rotation through $2\alpha$ preserves $\mathbb Q^2$, and the corner differences in the even and odd classes belong to $\mathbb Q^2$ and $(1/\sqrt5)\mathbb Q^2$, respectively. In each of the three cases the additive groups of the two classes intersect in $\{0\}$. Hence the corner cosets of tiles in different classes meet in at most one point.

Trace each seam from its initial vertex along its ray. The initial vertex is already the unique common point of the two cosets, so the next vertex cannot be a corner of both tiles flanking the ray. It must therefore be a half-vertex, and the line being traced follows the original edge of the straight-angle tile. If $k(v)=0$ there, the tiles in the open chain of non-straight angles belong to the same class and share a corner, so they have the same corner coset. Both flanking cosets are therefore preserved as the trace continues in a straight line. If $k(v)>0$, the trace terminates at that vertex.

Choose $R<R'<R+1$ so that the circle $\partial B_{R'}$ avoids all vertices and crosses the tiling edges transversely. Count both the initial and terminal vertices of the seams throughout $B_{R'}$. By local finiteness, each trace either crosses the circle or ends at a half-vertex inside the disk where $k(v)>0$. At most one segment can reach any such terminal vertex. For segments arriving from the same direction, the two flanking cosets are fixed and the initial vertex is unique. For segments arriving from opposite directions, the two terminal tiles opposite the straight-angle tile both belong to the other class and share the terminal vertex, so they lie in the same coset. The two segments would then have the same initial vertex and could not arrive from opposite directions. The same argument shows that at most one segment reaches each transverse crossing of the circle. Thus the left-hand side of (2.11) for $B_{R'}$ is bounded by the number of intersections of the circle with tiling edges, which is $O(R+1)$. All summands on the left are nonnegative and $B_R\subset B_{R'}$, so the sum for $B_R$ is also $O(R)$.\hfill$\square$

We use the following finite local compatibility test both for fixed rational-angle prototiles and for real parameter intervals or generic parameter families with common admissible vertex types, side-length conditions, and rules for whole-edge subdivision. If an original edge of length $L$ has $k\ge1$ subdivision vertices, the segment between each consecutive pair contains a complete original edge of an opposite tile, and the two end segments have positive length. Thus $(k-1)\min\{a,b,c\}<L$. By (2.1) and (2.6), we obtain a finite set $\mathcal S_0$ of candidate single-tile configurations by recording the vertex types at the three labeled corners, the ordered list of subdivision vertices on each original edge, the whole-edge matchings, and the edges carrying the straight angles. For a continuous parameter interval, the initial list uses the angle types, side-length order or rational interval bounds, and whole-edge subdivision rules common to the entire interval. It therefore covers the actual nonexceptional configurations for every parameter in the interval.

Given $\mathcal S\subseteq\mathcal S_0$, let $\Phi(\mathcal S)$ retain the configurations that satisfy the following necessary conditions. At each corner or subdivision vertex, configurations from $\mathcal S$ must form a closed cycle of angles or a half-fan containing that incidence, subject to the angle sum, side-length matching, whole-edge subdivision rules, and the requirement that the same edge carry the straight angle at a half-vertex. Side lengths are compared using their common strict order or exact algebraic equalities. Strict inequalities can be certified using outward-rounded rational intervals. For $\mathrm{R}_{\pi/6}$ we allow $c=a+a$. Along each contact segment, a single opposite tile must also satisfy the fan conditions simultaneously at both endpoints.

The orientation-class restriction of Lemma 2.5 is used only for fixed right-triangle prototiles satisfying its hypotheses. The relevant branches appear in Table 5 and Section 7, and Section 6.2 describes how the restriction is applied in each row of Table 10. The three open intervals of the double-angle family in Section 6.2 and the generic right-triangle family in the first row of Table 10, which includes irrational angles, are treated without this restriction. Here an exceptional set must have the property that, for every fixed number of layers, its neighborhood in $B_R$ meets only $O(R)$ tiles. It may include vertices excluded by a linear functional of constant sign in Lemma 2.1, as well as the exceptional vertices of Lemma 2.5.

\statement{Lemma 2.6 (Finite local compatibility test)}{Suppose that a finite initial set $S_0$ contains the configuration records of all tiles outside the exceptional neighborhoods in every actual tiling by the prototile under consideration (or for every parameter in a real interval). Suppose also that every rule used by the reduction operator $\Phi$ at each step holds uniformly for that prototile (or throughout the interval). Set $S_{t+1}=\Phi(S_t)$. If, after finitely many iterations, either $S_t=\varnothing$ or every configuration in $S_t$ has strictly negative face curvature, with $\max_{U\in S_t}\kappa(U)\le-\eta<0$, then the prototile admits no convex monohedral tiling with common neighbor number $N$. For a parameter interval the same conclusion holds for every prototile in the interval.}

\noindent\textbf{Proof.} Fix the number $t$ of iterations. In $B_R$, enlarge the neighborhoods of the disk boundary and of the exceptional set for the branch in question at each step. A fixed number of additional layers at each step suffices to include the angle fans, contact segments, and the tiles witnessing them, so only $O(R)$ tiles are omitted in total. For $r<t$, the tiles witnessing any actual tile in the region retained at step $r+1$ all lie in the region retained at step $r$. By induction the configuration of the tile belongs to $\mathcal S_{r+1}$. If $\mathcal S_t=\varnothing$, then $f_R=O(R)$. If $\max_{U\in\mathcal S_t}\kappa(U)\le-\eta<0$, then $\sum_{T\in\mathcal F_R}\kappa(T)\le-\eta f_R+O(R)$. Both conclusions contradict (2.4).\hfill$\square$

\pdfbookmark[1]{3 Excluding seventeen to twenty neighbors}{chapter-3}

\section*{3\quad Excluding seventeen to twenty neighbors}
\statement{Proposition 3.1}{The common neighbor number of a convex monohedral plane tiling does not belong to $\{17,18,19,20\}$.}

We first exclude all triangular prototiles with smallest angle $\alpha\ge\pi/6$, leaving only $\alpha<\pi/6$.

\statement{Lemma 3.2}{If the smallest angle of a triangular prototile satisfies $\alpha\ge\pi/6$, then $N\le16$ or $N=21$.}

\noindent\textbf{Proof.} Every vertex has degree at most $12$. Suppose first that the tiling has no 3-valent vertex, and assume $N\ge17$. The three corner degrees of an unsubdivided tile sum to at least $23$ and all lie in $[4,12]$. The sum of their reciprocals is maximized at $(4,7,12)$, so $\kappa(T)\le-1/2+1/4+1/7+1/12=-1/42$. For a subdivided tile with $m=4$, the four vertices cannot all have degree four, since this would give $N=8$. Thus $\kappa(T)\le-1+3/4+1/5=-1/20$. If $m\ge5$, then $\kappa(T)\le1-m/4\le-1/4$. Each case contradicts (2.4). If there is a 3-valent half-vertex, the prototile is a right triangle. On the interval $\pi/6\le\alpha\le\pi/4$, (2.8) gives $N\le\pi^2/[\alpha(\pi/2-\alpha)]-2\le16$. If there is a 3-valent full vertex, then $\gamma\le2\pi/3$ forces this vertex to have type $(2\pi/3)^3$, which uniquely determines the prototile as $(\pi/6,\pi/6,2\pi/3)$. For this isosceles prototile, the bound $N\le21$ leaves only $17\le N\le20$ to consider. The possible degrees are $3,6,9,12$ at full vertices and $4,7$ at half-vertices. Only obtuse angles occur at vertices of degree three, and only acute angles at vertices of degree seven or twelve. A subdivided tile has at most one 3-valent vertex, and all its other vertices have degree at least $4$. When $m=4$, the sum of the reciprocals is at most $1/3+2/4+1/(N-3)$. For $N=17,18$ the curvature bounds are therefore $-2/21,-1/10$, respectively, and for $N=19,20$ the curvature is strictly negative. When $m\ge5$, we have $\kappa\le1+1/12-m/4<0$. The corner degrees of an unsubdivided tile sum to $N+6$. Taking account of the corner positions, the sets of feasible unordered triples for $N=17,18,19,20$ are, respectively, $\{(4,7,12),(7,7,9)\}$, $\{(3,9,12),(6,6,12),(6,9,9)\}$, $\{(4,9,12),(6,7,12),(7,9,9)\}$, and $\varnothing$. Among these, only the case $N=18$ with degree triple $(3,9,12)$ has positive curvature, equal to $1/36$. When $N=18$, group the three incident tiles at each 3-valent full vertex. The groups are disjoint because each tile has only one obtuse angle. If all three tiles in a group were unsubdivided, (2.10) would force the degrees at the three outer acute corners to alternate between $9$ and $12$, which is impossible on an odd cycle. Thus every group contains at least one subdivided tile, and the sum of its curvatures is at most $2/36-1/10=-2/45$. The tiles outside these groups also have a uniform negative upper bound on their curvature, contradicting (2.4).\hfill$\square$

Assume henceforth that $17\le N\le20$. By the reduction according to the number of sides in Section 2 and by Lemma 3.2, the prototile belongs to one of the four families in Table 1, with $\alpha<\pi/6$. For parameters outside Table 2, Lemma 2.3 shows that for families $\mathrm{A}$, $\mathrm{B}$, and $\mathrm{R}$ we have $N\le16$. It remains to treat the exceptional parameters of families $\mathrm{A}$ and $\mathrm{B}$, the whole of family $\mathrm{C}$, and the two right-triangle prototiles $\mathrm{R}_{\pi/10},\mathrm{R}_{\pi/8}$. In the vertex types below, exponents denote angle multiplicities, and an additional symbol $\pi$ denotes the straight angle at a half-vertex.

\subsection*{3.1\quad Exceptional parameters of families $\mathrm{A}$ and $\mathrm{B}$}

For the prototiles of families $\mathrm{A}$ and $\mathrm{B}$ in Table 2 with $\alpha<\pi/6$, direct inspection of (2.6) rules out 3-valent vertices. A 4-valent solution with $s\ge2$ occurs only for $\mathrm{B}_{\pi/9}$ [14]. A subdivided tile satisfies $\kappa\le1-m/4\le0$, with equality only when all degrees are four, which gives $N=8$. The three corner degrees of an unsubdivided tile sum to $N+6$. If the two smallest degrees are neither $(4,4)$ nor $(4,5)$, the sum of the reciprocals is at most $\max\{1/4+1/6+1/(N-4),2/5+1/(N-4)\}<1/2$. Thus a tile of nonnegative curvature has degree triple $(4,4,N-2)$ or $(4,5,N-3)$. Write $v$ for its high-degree corner. On any incident tile, the boundary vertices other than $v$ contribute at most $5$ neighbors in total and at least $2$ each. Hence $v$ is a full vertex, all its incident tiles are unsubdivided, and the angle multiplicities $r,s,t$ at the center have the same parity.

Case 1. $q(v)=N-2$. All the far endpoints are 4-valent. Except for $\mathrm{B}_{\pi/9}$, the longest-side pairing result of Section 2.3 gives $r\le s$. Since $\alpha+\beta>\pi/3$, the angle sum at the center exceeds $q(v)\pi/6$, contradicting $q(v)\ge15$. For $\mathrm{B}_{\pi/9}$, substituting $q=N-2$ into the angle equation $r+3s+5t=18$ and imposing the parity condition leaves only $N=20$ with center $\alpha^{18}$. Consider a longest side $c$ shared by two inner tiles $T_1,T_2$ (Figure 3). Their common $\beta$-corner $v_1$ is a 4-valent half-vertex of type $\beta^3\pi$. The tiles $T_2,T_1$ have their $\gamma$-corners at $v_2,v_3$, respectively, both 4-valent full vertices. At $v_1$ the third $\beta$-angle is supplied by the outer tile $T_3$. Its short side $a$ must match a whole side of $T_1$, since otherwise its side $c$ would extend past the full vertex $v_3$. Thus the side of $T_3$ of length $c$ extends outward from $v_1$ along the line of the straight angle. In the opposite direction, the straight-angle tile covers the entire short side of $T_2$, of length $a$, and stops at $v_2$. Its other endpoint $p_1$ is therefore separated from $v_1$ by a distance $b-a$ or $c-a$. It is a subdivision vertex of $T_3$ in the interior of its side $c$. Both corners of $T_3$ corresponding to the angles $\beta,\gamma$ have degree four. If it has just one subdivision vertex, the remaining two degrees sum to $20$, so $\kappa(T_3)\le-1+2/4+1/4+1/16=-3/16$. If it has at least two subdivision vertices, then $\kappa(T_3)\le-1/4$. Group the two tiles $T_1,T_2$, each of curvature $1/18$, with $T_3$. The group curvature sum is at most $2/18-3/16=-11/144$. Each inner tile determines its partner along $c$ at its unique 18-valent corner, and the outer tile determines the pair from its unique $\beta$-angle. The three-tile groups are therefore pairwise disjoint.

\par\smallskip\noindent\begin{minipage}{\linewidth}
\noindent\makebox[\linewidth][c]{\sbox{\figbox}{%
\begin{tikzpicture}[x=1.04cm,y=1.04cm,font=\small,line join=round,line cap=round]
  \definecolor{tileEdge}{HTML}{354553}
  \definecolor{tileBlue}{HTML}{CFE1EB}
  \definecolor{tileBlueDark}{HTML}{ACCBD9}
  \definecolor{tileOrange}{HTML}{F1BA8C}
  \definecolor{cutMark}{HTML}{A33436}
  \pgfmathsetmacro{\blength}{sin(60)/sin(20)}
  \pgfmathsetmacro{\clength}{sin(100)/sin(20)}
  \coordinate (v1) at (0,0);
  \coordinate (v) at (120:\clength);
  \coordinate (v2) at (-1,0);
  \coordinate (v3) at (60:1);
  \coordinate (right) at (\clength,0);
  \coordinate (p1) at ({\blength-1},0);
  \path[draw=tileEdge,fill=tileBlue,line width=.52pt] (v)--(v1)--(v3)--cycle;
  \path[draw=tileEdge,fill=tileBlueDark,line width=.52pt] (v)--(v2)--(v1)--cycle;
  \path[draw=tileEdge,fill=tileOrange,line width=.52pt] (v1)--(right)--(v3)--cycle;
  \node at (barycentric cs:v=1,v1=1,v3=1) {$T_1$};
  \node at (barycentric cs:v=1,v2=1,v1=1) {$T_2$};
  \node at (barycentric cs:v1=1,right=1,v3=1) {$T_3$};
  \foreach \pt in {v,v1,v2,v3} \fill[tileEdge] (\pt) circle[radius=1.25pt];
  \fill[cutMark] (p1) circle[radius=1.6pt];
  \node[above left,inner sep=1.5pt] at (v) {$v$};
  \node[below,inner sep=2pt] at (v1) {$v_1$};
  \node[below,inner sep=2pt] at (v2) {$v_2$};
  \node[above right,inner sep=1.5pt] at (v3) {$v_3$};
  \node[below,text=cutMark,inner sep=2pt] at (p1) {$p_1$};
\end{tikzpicture}%
}\ifdim\wd\figbox>\linewidth\sbox{\interbox}{\resizebox{\linewidth}{!}{\usebox{\figbox}}}\else\sbox{\interbox}{\usebox{\figbox}}\fi\ifdim\dimexpr\ht\interbox+\dp\interbox\relax>109bp\resizebox*{!}{109bp}{\usebox{\interbox}}\else\usebox{\interbox}\fi}\par\vspace{3bp}\captiontext{Figure 3\quad Local configuration around an 18-valent full vertex for \(B_{\pi/9}\) when \(N=20\).}
\end{minipage}\par\smallskip%
\textbf{Case 2. $q(v)=N-3$.} By (2.10), consecutive far endpoints around the center have alternating degrees $4$ and $5$. Thus $N-3$ is even, leaving only $N=17,19$. For the prototiles of families $\mathrm{A}$ and $\mathrm{B}$ in Table 2 with $\alpha<\pi/6$, first check the 5-valent solutions and then the center solutions of total multiplicity $N-3$ whose multiplicities all have the same parity. For $N=17$ only $(\mathrm{A}_{\pi/8};\alpha^{12}\beta^2)$ and $(\mathrm{B}_{\pi/7};\alpha^{14})$ occur. For $N=19$ only $(\mathrm{A}_{\pi/8};\alpha^{16})$, $(\mathrm{B}_{\pi/15};\alpha^{14}\gamma^2)$, and $(\mathrm{B}_{\pi/11};\alpha^{14}\beta^2)$ occur. For $\mathrm{B}_{\pi/15}$ the only 5-valent type is $\beta^5$. In the other four cases the center contains no $\gamma$, the longest and shorter sides alternate, and $r>s$. Hence at least two tiles with central angle $\alpha$ share their longest side. Their far endpoint has a repeated $\beta$ and must be 5-valent. Consequently all 5-valent far endpoints lie on longest sides. The degree-five angle equation shows that a 5-valent full vertex of a tile of nonnegative curvature must have one of the types $\beta^3\gamma^2,\beta^5,\beta^4\gamma$. In none of these three types do the multiplicities have the same parity. A longer side must therefore meet a shorter one, so at least one incident tile is subdivided. Let every tile of nonnegative curvature make a transfer through its unique 5-valent corner. For $N=17,19$ the amounts transferred are $3/140,1/80$, respectively. At a half-vertex the straight-angle tile receives the transfer. At a full vertex choose one of the subdivided incident tiles as recipient. Suppose a tile receives transfers at $j$ full vertices ($j\le2$, since only the two corners $\beta,\gamma$ can receive them) and at $k$ subdivision vertices of degree five. At each of these vertices at most four tiles can send a transfer. Maximizing the reciprocal sums gives the upper bounds in the table for the original curvature and the incoming transfer. Their sum is strictly negative in every row.

\begin{paperTable}
\begin{tabular}{cccc}
\hline\noalign{\vskip 2bp}
\paperTableHead{$N$} & \paperTableHead{\shortstack{Condition on the number\\of receiving vertices}} & \paperTableHead{\shortstack{Upper bound on curvature\\before transfer}} & \paperTableHead{\shortstack{Upper bound on\\incoming transfer}}\\
\noalign{\vskip 2bp}
\hline
$19$ & $k\le1$ & $-11/60$ & $12/80$\\
$17$ & $k\le1,\ j+k\le2$ & $-9/52$ & $24/140$\\
$17$ & $j=2,\ k=1$ & $-3/10$ & $36/140$\\
$17,19$ & $k\ge2$ & $1/4-3k/10$ & $3(8+4k)/140$\\
\hline
\end{tabular}
\end{paperTable}

The bounded curvature-transfer principle therefore excludes all exceptional parameters of families $\mathrm{A}$ and $\mathrm{B}$.

\subsection*{3.2\quad Three-tile groups and exceptional angles in family $\mathrm{C}$}

In family $\mathrm{C}$, every 3-valent vertex is a full vertex of type $\gamma^3$, every 4-valent vertex is a half-vertex of type $\alpha\beta\gamma\pi$, and 5-valent vertices occur only for $\mathrm{C}_{\pi/12}$ and $\mathrm{C}_{\pi/9}$ [14]. We first estimate the curvature of a three-tile group under the assumption $q\le N-3$. At each vertex of type $\gamma^3$, denote the vertex by $v$ and group its three incident tiles together. The groups are disjoint because every tile has only one obtuse angle. The three sides of length $a$ cannot all match in pairs, so every group contains a subdivided tile. If the group has a total of $K\ge1$ subdivision vertices, then
\[
 \sum_{T\ni v}\kappa(T)\le-\frac{19K}{420},\qquad
 \kappa(T)\le-\frac{2k}{21}\quad\text{(for a tile with $k\ge1$ subdivision vertices)}.\tag{3.1}
\]
Indeed, a tile with $k\ge1$ subdivision vertices has at most one 3-valent corner, and all its other vertices have degree at least $4$. Hence $\kappa(T)\le1/12-k/4+1/(N-1-2k)$. For $k=1,2$ use $N\ge17$, and for $k\ge3$ use the fact that the denominator is at least $4$. This gives the second bound in (3.1). The two acute corner degrees of an unsubdivided tile in the group sum to $N+3$ and are each at most $N-3$. Both are therefore at least $6$, and its curvature is at most $1/(N-3)\le1/14$. If at least two tiles in the group are subdivided, the group curvature sum is at most $1/14-2K/21\le-19K/420$.

If only $T_3$ is subdivided, the other two tiles $T_1,T_2$ must meet along a whole side of length $b$. Otherwise they meet along a side of length $a$, and $T_3$ has a side of length $a$ that subdivides the side of length $b$ of one of them. The tiles $T_1,T_2$ share their $\alpha$-corner $w$, so by (2.1) their $\beta$-corners have the same degree. On $T_1$, the $\beta$-corner is the first subdivision vertex on the side of $T_3$ of length $b$. Denote it by $p_1$. On $T_2$, the $\beta$-corner coincides with the corner of $T_3$ carrying angle $\beta$, at $v_1$ (Figure 4). Put $d=q(p_1)=q(v_1)$. Counting the neighbors of $T_3$ gives $6\le d\le(N+1)/2$. With $\ell=K-1$ denoting the number of remaining subdivision vertices of $T_3$, maximizing the sum of the reciprocals gives%
\[
 \sum_{T\ni v}\kappa(T)\le-1+\frac{2}{N+3-d}+\frac4d-\frac{\ell}{4}
       +\frac{1}{N-2d+5-2\ell}.\tag{3.2}
\]

When $\ell=0$, the right-hand side decreases in $N$. For $6\le d\le9$, set $N=17$. By convexity it suffices to check the endpoints, which give $-19/210$ and $-49/396$. For $d=10$, setting $N=19$ gives $-11/60$. When $\ell>0$, put $D_0=N-2d+5\ge6$, with $D_0-2\ell\ge4$. The increase in the last term is $2\ell/[D_0(D_0-2\ell)]\le\ell/12$. Relative to its value at $\ell=0$, the right-hand side thus decreases by at least $\ell/6$. This proves the first bound in (3.1).

\par\smallskip\noindent\begin{minipage}{\linewidth}
\noindent\makebox[\linewidth][c]{\sbox{\figbox}{%
\begin{tikzpicture}[x=1.10cm,y=1.10cm,font=\small,line join=round,line cap=round]
  \definecolor{tileEdge}{HTML}{354553}
  \definecolor{tileBlue}{HTML}{CFE1EB}
  \definecolor{tileBlueDark}{HTML}{ACCBD9}
  \definecolor{tileOrange}{HTML}{F1BA8C}
  \definecolor{cutMark}{HTML}{A33436}
  \pgfmathsetmacro{\blength}{sin(44)/sin(16)}
  \coordinate (v) at (0,0);
  \coordinate (w) at (20:\blength);
  \coordinate (p1) at (140:1);
  \coordinate (v1) at (260:1);
  \coordinate (far) at (140:\blength);
  \path[draw=tileEdge,fill=tileBlueDark,line width=.52pt] (v)--(p1)--(w)--cycle;
  \path[draw=tileEdge,fill=tileBlue,line width=.52pt] (v)--(w)--(v1)--cycle;
  \path[draw=tileEdge,fill=tileOrange,line width=.52pt] (v)--(v1)--(far)--cycle;
  \node at (barycentric cs:v=1,p1=1,w=1) {$T_1$};
  \node at (barycentric cs:v=1,w=1,v1=1) {$T_2$};
  \node at (barycentric cs:v=1,v1=1,far=1) {$T_3$};
  \path (v)--(w) node[pos=.69,above,inner sep=.65pt] {\scriptsize$b$};
  \path (v)--(p1) node[pos=.58,above right,inner sep=.4pt] {\scriptsize$a$};
  \path (v)--(v1) node[pos=.62,right,inner sep=.9pt] {\scriptsize$a$};
  \foreach \pt in {v,v1,w} \fill[tileEdge] (\pt) circle[radius=1.25pt];
  \fill[cutMark] (p1) circle[radius=1.6pt];
  \node[left,inner sep=1.5pt] at (v) {$v$};
  \node[right,inner sep=2pt] at (w) {$w$};
  \node[above right,text=cutMark,inner sep=2pt] at (p1) {$p_1\ (q=d)$};
  \node[below,inner sep=2pt] at (v1) {$v_1\ (q=d)$};
\end{tikzpicture}%
}\ifdim\wd\figbox>\linewidth\sbox{\interbox}{\resizebox{\linewidth}{!}{\usebox{\figbox}}}\else\sbox{\interbox}{\usebox{\figbox}}\fi\ifdim\dimexpr\ht\interbox+\dp\interbox\relax>118bp\resizebox*{!}{118bp}{\usebox{\interbox}}\else\usebox{\interbox}\fi}\par\vspace{3bp}\captiontext{Figure 4\quad Local configuration around a 3-valent full vertex \(v\) for a prototile in family \(C\).}
\end{minipage}\par\smallskip%
For $\alpha\ne\pi/12$ we first show that $q\le N-3$. This argument also applies to $N=15$ in Section 4. Each acute corner and each subdivision vertex contributes at least $2$, and the $\gamma$-corner contributes at least $1$. Hence the degree of any corner is at most $N-1$, and the three corners of the straight-angle tile at a half-vertex contribute at least $5$ in total. A vertex of degree $N-1$ or $N-2$ is therefore a full vertex and all its incident tiles are unsubdivided. On a tile with central angle $\alpha$, the $\beta$-corner has degree at most $5$. When $\alpha\notin\{\pi/12,\pi/9\}$ there are no 5-valent vertices, so each such $\beta$-corner has type $\alpha\beta\gamma\pi$. When $\alpha=\pi/9$, suppose that two tiles with central angle $\alpha$ match along $c$. Their common $\beta$-corner must have type $\beta^3\gamma^2$, and their respective $\gamma$-corners both have type $\gamma^3$. Their two sides of length $a$ each join two full vertices and must match edge-to-edge by Corollary 2.4. The two opposite tiles are distinct and supply two more $\beta$-angles at the common endpoint, exceeding the capacity of $\beta^3\gamma^2$. Hence $r\le s$ for all these parameters, giving a central angle sum of at least $q\pi/6>2\pi$. (For $N=15$ the degrees $q=13,14$ to be excluded also satisfy $q\pi/6>2\pi$.) This is a contradiction, so $q\le N-3$.

For generic parameters $\alpha\notin\{\pi/12,\pi/9\}$, every unsubdivided tile outside the groups has all corner degrees at least $4$, no 5-valent corner, and at most one 4-valent corner (otherwise the third corner has degree $N-2$). Its curvature is therefore at most $-1/2+1/4+1/6+1/(N-4)\le-1/156$. Together with (3.1), this gives a uniform negative upper bound on the average curvature, a contradiction.

\textbf{Direct exclusion of the exceptional parameter $\mathrm{C}_{\pi/9}$.} The only tiles outside the groups whose curvature can exceed $-1/156$ have degree triple $(4,5,N-3)$. Let $P_R$ be the number of these exceptional tiles in the disk and $s_R$ the total number of subdivision vertices in the disk. Use capital letters for vertex types, writing $D=\gamma^3$, $X=\alpha\beta\gamma\pi$, $G=\beta^3\gamma^2$, and $Y=\alpha^3\gamma\pi$. By the angle equation $r+2s+6t=9(2-\varepsilon)$, a vertex of degree $N-3$ must be a full vertex containing only acute angles. Denote its type by $H$. In $(\alpha,\beta,\gamma)$ order, the corner types of an exceptional tile can only be $P_1=(H,G,X)$, $P_2=(H,X,G)$, $P_3=(X,H,G)$, or $P_4=(Y,H,X)$. The last entry of $P_2,P_3$ cannot be $Y$. Indeed, if the radial edge from the center to this endpoint of type $Y$ matched a whole opposite edge, the unique $\gamma$-angle would be repeated at the endpoint. A shorter opposite edge would subdivide the tile, and a longer one would give the opposite tile too many neighbors. Each tile of type $P_3$ matches along the whole of its side $c$ with a tile of type $P_2$. If the partner had its $\gamma$-corner at a vertex of type $D$, it would need one 4-valent subdivision vertex. But $c$ is already matched, $b$ joins two full vertices, and $a$ is the shortest side issuing from the 3-valent full vertex, so none can be subdivided. Conversely, for a tile of type $P_2$, the only possible partner along $c$ other than $P_3$ has type $(X,H,D)$ and is a subdivided tile $U$ whose unique subdivision vertex has degree four and lies on $b$. Denote the number of tiles of type $P_i$ by $n_i$ and the number of pairs of the latter kind by $e$. Then $n_2=n_3+e+O(R)$. On the other hand, the original edges opposite $P_1.b,P_3.b,P_4.a$ all start at full vertices. Denote the type-$X$ endpoint of the indicated side by $x$. The opposite original edge must extend past $x$, since equality of lengths would repeat at $x$ the respective angles $\gamma,\alpha,\gamma$. Assign each such tile to the subdivision vertex $x$ of the opposite tile. Two assignments in the same direction at one subdivision vertex would give overlapping interiors. Assignments from opposite directions would require the edge containing them to have length $2b$ or $a+b$, both greater than $c$, while two oppositely directed sides of length $a$ would repeat at $x$ its $\gamma$-angle. Each of the $e$ additional pairs uses a separate subdivision vertex on $U.b$. The endpoints of $U.b$ have types $D,X$, whereas the preceding three types require a full endpoint of type $G$ or $H$. Hence $n_1+n_3+n_4+e\le s_R+O(R)$, which gives $P_R\le 2s_R+O(R)$. Of the remaining tiles in the disk, count those that avoid vertices of type $D$, are unsubdivided, and do not have the exceptional degree triple $(4,5,N-3)$. Denote their number by $M_R$. Each has curvature at most $-1/156$. By (3.1), each subdivision vertex accounts for a curvature deficit of at least $19/420$. Even after subtracting the positive curvature $2\times3/140$ of at most two exceptional tiles, a net deficit of at least $1/420$ remains. Consequently $\sum_{T\in F_R}\kappa(T)\le-s_R/420-M_R/156+O(R)$ and $f_R\le5s_R+M_R+O(R)$, contradicting (2.4).

\textbf{Direct exclusion of the exceptional parameter $\mathrm{C}_{\pi/12}$.} The angle-sum equation is $r+3s+8t=12(2-\varepsilon)$. There is just one vertex type of each of degrees three, four, and five, namely $D=\gamma^3,\ X=\alpha\beta\gamma\pi,\ J=\beta^4\pi$, respectively [14]. Corollary 2.4 applies: take a full vertex $u$ and an original edge $uv$ issuing from it. If this edge is subdivided, the other endpoint $v$ must be a half-vertex whose straight angle lies along $uv$, and $uv$ cannot be the shortest side $a$. We show that $q\le N-4$, also covering $N=15$ in Section 4.

\noindent Every half-vertex satisfies $q=13-2s-7t\ne12$ and $q\le13$. (For $N=15$, the three corners of the straight-angle tile contribute at least $5$, giving $q\le11$.) It therefore suffices to rule out full vertices of degrees $N-1,N-2,N-3$. 
$q=N-1$. On each incident tile the vertices other than the center contribute $3$, so all incident tiles are unsubdivided. The center contains only acute angles, the other acute corner has type $X$, and the $\gamma$-corner has type $D$. The central $\beta$-tiles can only match their sides of length $a$ in pairs. At their common vertex of type $D$, the two tiles leave two full sides of length $b$. The third tile contributes $\gamma$ at this vertex, and its side of length $a$ subdivides one of those sides, a contradiction. A center consisting entirely of $\alpha$-angles would require $24$ tiles, also impossible.

$q=N-2$. All incident tiles are again unsubdivided. Suppose a tile with central angle $\alpha$ has its $\beta,\gamma$ corners at vertices of types $J,D$, respectively. Following the sides $b,c$ around the center forces every central angle to be $\alpha$, which would require $24$ tiles. In all other configurations both far endpoints have type $X$. Thus along $c$ the only pair is $\alpha,\beta$, and along $b$ the only pair is $\alpha,\gamma$. This gives $r=s=t=2$, contradicting the degree of the center.

$q=N-3$. Write $P=\alpha^2\beta^2\gamma^2$ and $V=\alpha^4\gamma\pi$ for the two 6-valent types. The vertices other than the center contribute $5$, leaving only six candidate tiles (the asterisk marks the center, and the final entry gives the type of the subdivision vertex): $T_{\alpha,1}=(*,X,D;X)$, $T_{\alpha,2}=(*,P,D;-)$, $T_{\alpha,3}=(*,J,X;-)$, $T_{\beta,1}=(X,*,D;X)$, $T_{\beta,2}=(P\text{ or }V,*,D;-)$, and $T_{\gamma,1}=(X,J,*;-)$. The subdivision vertex of $T_{\alpha,1}$ must lie on $c$, so at its type-$X$ corner of angle $\beta$ the straight angle lies along $c$. But at its type-$D$ corner of angle $\gamma$, the tile across $a$ either repeats the angle at the above $\beta$-corner by supplying another $\beta$, or forces the straight angle there to lie along $a$ as well. Both are impossible. A tile of type $T_{\alpha,2}$ can only match another of its own type along $b$. At their common vertex of type $D$, the third tile then extends a side of length $b$ past the full endpoint of type $P$, a contradiction. For $T_{\beta,1}$, an unsubdivided side $c$ has no possible partner. Thus the subdivision vertex lies on $c$ and the side $b$ is unsubdivided. Consequently the central $\beta$-tiles can match their sides of length $a$ only in pairs. At their common vertex of type $D$, the third tile again uses its side of length $a$ to subdivide a side of length $b$, a contradiction. Only $T_{\alpha,3},T_{\gamma,1}$ remain. Pairing along $b$ gives $r=t$, but $9r=24$ has no integer solution.

Thus for $17\le N\le20$ we have $q\le N-4$. This also rules out tiles with degree triple $(4,5,N-3)$ outside the groups, and (3.1) completes the exclusion of family $\mathrm{C}$.

\subsection*{3.3\quad The two right-triangle prototiles $\mathrm{R}_{\pi/10}$ and $\mathrm{R}_{\pi/8}$}

Both prototiles satisfy $2a<b<c<a+b$ and $c<4a$, and every acute corner has degree at least $4$. At a 3-valent half-vertex $\gamma^2\pi$, suppose that both tiles contributing right angles are unsubdivided. Since $2b>c$, the only possible match is $b/b$ along the entire side. The straight-angle tile runs along the two outer $a$-sides and extends past at least one of their far $\beta$-corners. Since $4a>c$, each supporting edge contains at most one such pair. Now suppose that one tile $S$ is subdivided and the other tile $T$ is unsubdivided. If unequal legs meet, the short leg $a$ subdivides $S$ along its $b$-side. The remaining length of the straight-angle tile is at most $c-b<a$ and subdivides $S$ along its $a$-side. Both subdivision vertices contain acute angles and thus have degree at least $4$, so $\kappa(S)\le-1/6$. If equal legs meet, let $u$ be the degree of their shared acute corner. The other acute corner of $T$ has degree $w=N+3-u$. If $S$ has at least two subdivision vertices, then $\kappa(S)\le1/u-1/4$ (for an $a/a$ match the bound improves to $1/u-1/3$). If $S$ has only one subdivision vertex, of degree $d$, its degree and that of the remaining acute corner of $S$ sum to $w+2$. Maximizing the sum of reciprocals gives%
\[
\kappa(S)+\kappa(T)\le
\begin{cases}
-7/12+2/u+1/w+1/(w-2), & d\ge4,\\
-1/2+2/u+1/w+1/(w-1), & d=3.
\end{cases}\tag{3.3}
\]
Moreover, since every acute corner has degree at least four, any tile with $m\ge5$ satisfies $\kappa\le1/3-(m-3)/6<0$. Equality with zero would require $(4,4,3,3,3)$, whose degree sum is $17\ne N+10$.

For $N=17$, apply Lemma 2.6 to $\mathrm{R}_{\pi/10}$ and $\mathrm{R}_{\pi/8}$, incorporating the orientation-class restriction of Lemma 2.5. The initial $247238$ and $47272$ candidate configurations are reduced to the empty set in $3$ and $2$ rounds of compatibility filtering, respectively (Table 5). We give direct proofs for $N=18,19,20$.

Prototile $\mathrm{R}_{\pi/10}$. The angle equation $r+4s+5t=10(2-\varepsilon)$ gives three types with $q\ge15$, namely $\alpha^{15}\gamma,\alpha^{16}\beta,\alpha^{20}$. Every tile incident with the last type has at least $21$ neighbors. For $N=18$, at a vertex of type $\alpha^{16}\beta$ every tile with central angle $\alpha$ must match along $c$ with a distinct tile with central angle $\beta$, since otherwise the far endpoint $\alpha\beta\gamma\pi$ would contain a second $\beta$. At a vertex of type $\alpha^{15}\gamma$, the tile with central angle $\gamma$ subdivides with its $a$-side the opposite tile with central angle $\alpha$, giving the latter at least $19$ neighbors. Thus $q\le14$. For $N=19$, we first rule out $q(v)\in\{16,17\}$. Suppose that in tile $T_1$ the angle at the full vertex $v$ is $\alpha$, that its other two corners $v_1=p_{\beta}(T_1),v_2=p_{\gamma}(T_1)$ have types $\alpha\beta\gamma\pi,\gamma^2\pi$, respectively, and that $T_1$ has just one subdivision vertex, on its $c$-side (Figure 5(a)). Since $v$ is a full vertex, the straight line at $v_1$ runs along $T_1.c$. The tile opposite the ray $v_1v_2$ must extend past $v_2$ with a longer edge, giving the straight line at $v_2$. At $v_2$, the tile $T_2$ contributing the other right angle matches along the whole of $T_1.b$ and at $v$ contributes angle $\alpha$. The straight-angle tile covers both segments of length $a$, namely $v_1v_2,v_2v_3$, and ends at $v_1$. Since $b,c>2a$, it must extend past $v_3=p_{\beta}(T_2)$. Thus the straight line at $v_3$ runs along $T_2.a$, and $T_2.c$ cannot have a subdivision vertex. Hence $T_2$ is unsubdivided and $q(v_3)=22-q(v)$. Let $T_3$ be the only tile at $v$ that does not contribute angle $\alpha$. Its $a$-side subdivides the opposite tile with central angle $\alpha$, namely $T_1$. When $q(v)=16$, tile $T_3$ at $v$ contributes angle $\gamma$ and the subdivision vertex is $p_{\beta}(T_3)$, of degree at least four. When $q(v)=17$, tile $T_3$ at $v$ contributes angle $\beta$ and this vertex is $p_{\gamma}(T_3)$, of degree at least three. In the two cases, the lower bounds on the total contribution to the neighbor count of $T_1$ are $14+2+1+2=19$ and $15+2+1+1=19$, respectively. Thus $p_{\beta}(T_1),p_{\gamma}(T_1)$ are a 4-valent half-vertex and a 3-valent half-vertex, respectively, and the tile has only one subdivision vertex. If $T_1.c$ were unsubdivided, the tile matching it along the whole edge would have to contribute at $v$ an angle other than $\alpha$, for otherwise the corner $p_{\beta}(T_1)$ would receive a second $\beta$. The 16-valent center has no tile with central angle $\beta$. At the 17-valent center the only tile with central angle $\beta$ is $T_3$, and the tile it meets along $T_3.a$ is already $T_1$. Hence the subdivision vertex must lie on $T_1.c$. In the 16-valent case this gives $q(v_3)=6$, whereas a half-vertex containing $\beta$ can have only degrees $4,5,8$, a contradiction. In the 17-valent case $p_1=p_{\gamma}(T_3)$ lies on $T_1.c$ at a distance from $v$ of $a$, and $p_{\beta}(T_2)$ is a 5-valent half-vertex of type $\alpha^2\beta^2\pi$.

Continue from $T_2.c$ around $v$. Suppose that its full-edge partner $T_5$ at $v$ contributes angle $\alpha$. Then the tiles $T_2,T_5$ meet at the 5-valent endpoint $p_{\beta}(T_2)=p_{\beta}(T_5)$, where they already contribute two $\beta$ angles. The straight line runs along $T_2.a$, so the tile opposite $T_5.a$ contributes angle $\alpha$ at this endpoint and extends past $p_{\gamma}(T_5)$ with a longer edge. The vertices $v,p_{\beta}(T_5)$ already contribute $15+3=18$. Hence $p_{\gamma}(T_5)$ is a 3-valent half-vertex and $T_5$ is unsubdivided. At $p_{\gamma}(T_5)$ the other tile $T_6$ contributing a right angle matches $T_5$ along the entire $b$-side. The supporting edge of the straight-angle tile there ends at $p_{\beta}(T_5)$. Its length exceeds $2a$, so it extends past $p_{\beta}(T_6)$, making the straight line run along $T_6.a$. Thus $T_6$ is unsubdivided and $q(p_{\beta}(T_6))=5$. This recovers the configuration at $T_2$. Continue alternately across $c,b$ through the remaining fifteen tiles with central angle $\alpha$. The last tile's partner along $c$ is $T_3$. The corner degrees of $T_3$ are $5,17,3$, exhausting its neighbor count, so it is unsubdivided. At $p_1$, the tile $T_4$ contributing the other right angle must match $T_3$ along the entire $b$-side. Its $a$-side extends $T_3.a$, so on $T_1.c$, at a distance from $v$ of $2a<c$, we obtain a second subdivision vertex $p_2$ (Figure 5(b)), a contradiction. Thus in both cases $N=18,19$ we have $q\le14$.

\par\smallskip\noindent\begin{minipage}{\linewidth}
\noindent\makebox[\linewidth][c]{\sbox{\figbox}{%
\begin{tikzpicture}[x=1.00cm,y=1.00cm,font=\small,line join=round,line cap=round]
  \definecolor{tileEdge}{HTML}{354553}
  \definecolor{tileBlue}{HTML}{CFE1EB}
  \definecolor{tileBlueDark}{HTML}{ACCBD9}
  \definecolor{tileOrange}{HTML}{F1BA8C}
  \definecolor{cutMark}{HTML}{A33436}
  \pgfmathsetmacro{\blength}{1/tan(18)}
  \pgfmathsetmacro{\clength}{1/sin(18)}
  \begin{scope}[shift={(0,-.80)}]
    \coordinate (v) at (0,0);
    \coordinate (v1) at (\clength,0);
    \coordinate (v2) at (18:\blength);
    \coordinate (v3) at (36:\clength);
    \coordinate (p1) at (1,0);
    \path[draw=tileEdge,fill=tileOrange,line width=.52pt] (v)--(v1)--(v2)--cycle;
    \path[draw=tileEdge,fill=tileBlueDark,line width=.52pt] (v)--(v2)--(v3)--cycle;
    \draw[tileEdge,line width=.52pt] (v3)--++(108:.28);
    \node at (barycentric cs:v=1,v1=1,v2=1) {$T_1$};
    \node at (barycentric cs:v=1,v2=1,v3=1) {$T_2$};
    \foreach \pt in {v,v1,v2,v3} \fill[tileEdge] (\pt) circle[radius=1.25pt];
    \fill[cutMark] (p1) circle[radius=1.6pt];
    \node[left,inner sep=2pt] at (v) {$v$};
    \node[right,inner sep=2pt] at (v1) {$v_1$};
    \node[right,inner sep=2pt] at (v2) {$v_2$};
    \node[right,inner sep=2pt] at (v3) {$v_3$};
    \node[below,text=cutMark,inner sep=2pt] at (p1) {$p_1$};
  \end{scope}
  \begin{scope}[shift={(5.4,1.25)}]
    \coordinate (v) at (0,0);
    \coordinate (v1) at (\clength,0);
    \coordinate (v2) at (18:\blength);
    \coordinate (p1) at (1,0);
    \coordinate (p2) at (2,0);
    \coordinate (far) at (1,-\blength);
    \path[draw=tileEdge,fill=tileOrange,line width=.52pt] (v)--(v1)--(v2)--cycle;
    \path[draw=tileEdge,fill=tileBlueDark,line width=.52pt] (v)--(p1)--(far)--cycle;
    \path[draw=tileEdge,fill=tileBlue,line width=.52pt] (p1)--(p2)--(far)--cycle;
    \node at (barycentric cs:v=1,v1=1,v2=1) {$T_1$};
    \node at (barycentric cs:v=1,p1=1,far=1) {$T_3$};
    \node at (barycentric cs:p1=1,p2=1,far=1) {$T_4$};
    \foreach \pt in {v,v1} \fill[tileEdge] (\pt) circle[radius=1.25pt];
    \foreach \pt in {p1,p2} \fill[cutMark] (\pt) circle[radius=1.6pt];
    \node[left,inner sep=2pt] at (v) {$v$};
    \node[right,inner sep=2pt] at (v1) {$v_1$};
    \node[below left,text=cutMark,inner sep=1pt] at (p1) {$p_1$};
    \node[below right,text=cutMark,inner sep=1pt] at (p2) {$p_2$};
  \end{scope}
  \node[font=\footnotesize,align=center] at (1.55,-2.38) {\shortstack{(a) Two right triangles at the\\3-valent half-vertex $v_2$}};
  \node[font=\footnotesize,align=center] at (6.95,-2.38) {\shortstack{(b) A second subdivision point\\at the 17-valent vertex $v$}};
\end{tikzpicture}%
}\ifdim\wd\figbox>\linewidth\sbox{\interbox}{\resizebox{\linewidth}{!}{\usebox{\figbox}}}\else\sbox{\interbox}{\usebox{\figbox}}\fi\ifdim\dimexpr\ht\interbox+\dp\interbox\relax>111bp\resizebox*{!}{111bp}{\usebox{\interbox}}\else\usebox{\interbox}\fi}\par\vspace{3bp}\captiontext{Figure 5\quad Local configurations for the prototile \(R_{\pi/10}\) when \(N=19\).}
\end{minipage}\par\smallskip%
For $N=18,19$, when $m=4$ the reciprocal sum is bounded by that of $(3,3,6,14)$. For an unsubdivided tile with no 3-valent vertex it is bounded by that of $(4,6,14)$. Thus tiles of nonnegative curvature make transfers only at $\gamma^2\pi$, and their curvature is at most $M=-1/6+1/7+1/14=1/21$. If both right-angle tiles are unsubdivided, mark a pair of subdivision vertices of degrees $(3,8)$ on the straight-angle tile. If only one tile is subdivided, transfer the curvature of the unsubdivided tile to it. When the legs have unequal lengths or the receiving tile has at least two subdivision vertices, its initial curvature is less than $-M$. For a single subdivision vertex, setting $w=21-u$ in (3.3) gives strictly negative bounds at both endpoints of $u\in[7,14]$. A straight-angle tile that receives $k\ge1$ marked pairs and at most $M$ at its own right angle has adjusted curvature at most $1/3-13k/24+(2k+1)M\le-11/168$.

For $N=20$, we have $q\le17$. Every tile of nonnegative curvature is unsubdivided. It either has a 3-valent right-angle corner and curvature at most $M=1/17$, or has degree triple $(4,5,17)$ and curvature $e=3/340$. In the first case the tile supplying the other right angle must be subdivided. Otherwise the far half-vertex containing $\beta$ would have degree at least $23-17=6$ and hence degree eight. The other acute corner would then have degree fifteen, for which there is no angle type. Transfer the curvature to the tile supplying the other right angle. If the legs have unequal lengths or the receiving tile has at least two subdivision vertices, its initial curvature is less than $-M$. With a single subdivision vertex, (3.3) with $w=23-u$ gives strictly negative bounds at both endpoints of $[6,17]$. For the second case, consider a 17-valent vertex $\alpha^{16}\beta$. If the unique central $\beta$-tile $T_7$ or its partner along $c$ has curvature $e$, transfer it to the tile across $T_7.a$, the central $\alpha$-tile $T_8$. Each remaining central $\alpha$-tile transfers its curvature at its 5-valent far corner. At $\beta^5$ choose a subdivided tile, which receives at most $4e$. At $\alpha^2\beta^2\pi$ choose the straight-angle tile, which receives at most $2e$.

Write $q_\alpha,q_\beta,q_\gamma$ for the corner degrees of the receiving tile and $k$ for its number of 5-valent subdivision vertices. Apart from transfers at its right angle, it receives at most $m_e e$, where $m_e=4{\bf1}_{q_\beta=5}+2k+2{\bf1}_{q_\alpha=17}$. Among subdivided tiles with $m_e>0$, set aside $(q_\alpha,q_\beta,q_\gamma;d)=(17,5,3;3)$ for the moment. For each labeled angle, list the degrees allowed by the angle-sum equation, using the half-vertex solutions for the degrees of subdivision vertices. Arrange the subdivision degrees in nondecreasing order and retain only the degree tuples satisfying (2.1). Substitution in (2.3) gives, for $k=0,1,\ge2$, upper bounds on $\kappa+m_e e+{\bf1}_{q_\gamma=3}/17$ of $-8/255,-317/4080,-1/3$, respectively. When $m_e=0$, the preceding estimate for right-angle tiles suffices.

The remaining $(17,5,3;3)$ tile has initial curvature $-19/255$. If it receives curvature at its 17-valent corner, its unique subdivision vertex must be $p_{\gamma}(T_7)$. That vertex is 3-valent, so $T_7$ itself cannot send $e$, and this corner receives at most one transfer of $e$. If the 5-valent corner $p_\beta$ is a half-vertex, the straight-angle tile receives the transfer there. The adjusted curvature of the tile under consideration is therefore at most $-19/255+M+e=-7/1020$. If the 5-valent corner $p_\beta$ is a full vertex, then $c$ joins two full vertices and $a$ starts at a full vertex. The unique subdivision vertex must therefore lie on $b$ and be contributed by the unique side $T_7.a$ at the center. The remaining segment satisfies $a<b-a<b$, and the other right-angle tile extends along this line beyond the $\gamma$-corner of the tile under consideration. If an unsubdivided tile supplied the other right angle at $p_\gamma$, only an edge-to-edge $a/a$ match would be possible. The shared $\beta$-corner would be 5-valent and the other acute corner would have degree $23-5=18$, a contradiction. Thus no curvature enters through the right angle, and the total incoming transfer is at most $5e<19/255$.

Prototile $\mathrm{R}_{\pi/8}$. The angle-sum equation $r+3s+4t=8(2-\varepsilon)$ gives $q\le16,\ q\ne15$. The only 16-valent type is $\alpha^{16}$, the possible degrees of a half-vertex containing $\beta$ are $4,5,7$, and no 4-valent vertex contains two or more $\beta$-angles. For $m=4$ the bound obtained from $(3,3,4,N-2)$ gives $\kappa<0$, so every tile of nonnegative curvature is unsubdivided. When $N=18$, the triple $(16,4,4)$ satisfies the tile identity and has curvature $1/16>0$. However, its longest side $c$ must match an adjacent tile at the $\alpha^{16}$ center along its entire $c$-side, giving two $\beta$-angles at the 4-valent far vertex, a contradiction. Thus a tile of nonnegative curvature either has a 3-valent right-angle corner (for $N=18,19,20$ the respective curvature bounds are $M=23/240,1/16,13/336$), or, when $N=19$, has degree triple $(16,5,4)$ and curvature $1/80$.

Consider a tile with a 3-valent right-angle corner. If both right-angle tiles are unsubdivided, mark a pair of subdivision vertices of degrees $(3,d)$ on the straight-angle tile. For $N=18$ we have $d\in\{5,7\}$, and for $N=20$ we have $d=7$. The case $N=19$ is impossible because it would force an acute corner of degree fifteen. If only one tile is subdivided, (3.3) gives strictly negative bounds at both endpoints of the relevant interval, subject to the exception below. Here $N=18,u=5,w=16,d=3$ would force the other acute corner to have degree $w+2-d=15$, which has already been excluded. The sole exception occurs when $N=18$, the shared $\alpha$-corner is 16-valent, the match is $b/b$, and the single subdivision vertex is 3-valent and lies on the hypotenuse. The remaining segment $c-b<a$ then forces the original straight-angle tile to extend beyond the $\beta$-corner of the other tile, again giving a marked pair $(3,5)$. Suppose a straight-angle tile receives $k\ge1$ marked pairs and at most $M$ at its own right angle. For $N=18$, if $m=5$ we have $\kappa<-3/10$, and if $m\ge6$ we have $\kappa\le-3/10$. Both bounds suffice to absorb $3M$. For $k\ge2$ the adjusted curvature is at most $1/3-7k/15+(2k+1)M<0$. For $N=20$ the upper bound is $1/3-11k/21+(2k+1)M\le-25/336$.

When $N=19$, each $(16,5,4)$ tile transfers curvature through its 5-valent $\beta$-corner in the amount $1/80$. At $\beta^4\gamma$ choose a subdivided tile to receive it, and at $\alpha^2\beta^2\pi$ choose the straight-angle tile. At a 5-valent full vertex a receiving tile can receive at most three such transfers if it contributes $\beta$, and at most four if it contributes $\gamma$. Each 5-valent subdivision vertex receives at most two, and a tile receives at most $1/16$ at its own 3-valent right-angle corner. Retaining the notation $q_\alpha,q_\beta,q_\gamma,k$, set $m_e=3{\bf1}_{q_\beta=5}+4{\bf1}_{q_\gamma=5}+2k$. Among subdivided tiles with $m_e>0$, set aside $(16,5,3;3)$ for the moment. Applying the preceding enumeration to $r+3s+4t=8(2-\varepsilon)$ and (2.1) gives, for $k=0,1,\ge2$, upper bounds on $\kappa+m_e/80+{\bf1}_{q_\gamma=3}/16$ of $-1/10,-1/15,-3/10$, respectively. For tiles with $m_e=0$, the estimate for right-angle tiles suffices. For a tile of type $(16,5,3;3)$, if its corner $p_\beta$ is a half-vertex, it receives no curvature there. Even after adding $1/16$ its adjusted curvature is at most $-1/120$. If its corner $p_\beta$ is a full vertex, the shortest side $a$ cannot be subdivided. The 16-valent vertex contains only $\alpha$-angles, so its radial edges can have only the lengths $b,c$, and $b$ cannot be subdivided either. The unique subdivision vertex must therefore lie on $c$ with its distance from $p_\alpha$ equal to $b$. The remaining segment $c-b<a$ forces the other right-angle tile to extend beyond the full vertex $p_\beta$, a contradiction. The bounded curvature-transfer principle now proves Proposition 3.1. $\square$

\pdfbookmark[1]{4 Excluding fifteen neighbors}{chapter-4}
\section*{4\quad Excluding fifteen neighbors}
\statement{Proposition 4.1}{The common neighbor number of a convex monohedral plane tiling cannot equal $15$.}

Suppose that $N=15$. By the reduction in Section 2, the prototile is a triangle in one of the four families in Table 1. Since $15$ is odd, the boundary of every tile contains at least one vertex of odd degree.

\subsection*{4.1\quad Continuous parameters and the isosceles endpoint $\mathrm{C}_{\pi/6}$}

For parameters of families $\mathrm{A}$, $\mathrm{B}$, and $\mathrm{R}$ outside Table 2, Lemma 2.3 already rules out $N=15$. In family $\mathrm{R}$, whenever $\alpha\ge\pi/5$, inequality (2.8) gives $N\le44/3<15$. At the common isosceles endpoint $\mathrm{A}_{\pi/5}=\mathrm{B}_{\pi/5}$, combining the equal angles gives degree $q=10-2t-4\varepsilon$, which is always even. This excludes the endpoint as well.

At the isosceles endpoint of family $\mathrm{C}$, namely $\mathrm{C}_{\pi/6}$, scale the two legs to length $1$. The base then has length $\sqrt3$. The angle-sum equation shows that each full vertex has degree divisible by $3$, while each half-vertex has degree $4$ or $7$. Suppose a tile has $k$ subdivision vertices and $\ell$ corners that are half-vertices. Reducing (2.1) modulo $3$ gives $k\equiv\ell\pmod3$. An original edge with $j>0$ subdivision vertices splits into $j+1$ segments. Since every original edge has length less than $2$ and a complete edge on the opposite side has length at least $1$, at most one segment can be a complete opposite edge. On each remaining segment, an original edge on the opposite side extends beyond one endpoint of the edge under consideration. That endpoint is a half-vertex whose straight angle lies along this edge. At least $j$ such endpoints are therefore needed. At a corner that is a half-vertex, the line of the straight angle can follow at most one original edge of the tile. Counting over its edges gives $k\le\ell$. If $\ell=3,k=0$, the three half-vertices contribute at most $5+5+2=12<15$, since a half-vertex at the obtuse corner can only have degree four. Thus every tile satisfies $k=\ell$. Within each tile, pair its $\ell$ half-vertex corners with its $k$ subdivision vertices and draw a directed edge from each corner to its partner. Each half-vertex belongs to exactly one straight-angle tile and hence has in-degree $1$. It is also a corner of at least three tiles, so its out-degree is at least $3$. Each directed edge has length at most the diameter $D$. If a half-vertex existed, the directed paths of length $j$ starting there would number at least $3^j$. Tracing them backward using in-degree $1$ shows that their endpoints are pairwise distinct. All these endpoints lie in a disk of radius $jD$, contradicting the $O(j^2)$ area bound. Hence the tiling is edge-to-edge, and Bezdek's classification [2] rules out $N=15$.

\subsection*{4.2\quad Fixed parameters of families $\mathrm{A}$ and $\mathrm{B}$}

In Table 2, families $\mathrm{A}$ and $\mathrm{B}$ have sixteen remaining fixed parameters, including the $\pi/6$ endpoints. We exclude them in three groups ($5+8+3=16$).

(1) \textbf{Five exclusions by parity.} For the prototiles $\mathrm{A}_{\pi/11},\mathrm{B}_{\pi/13},\mathrm{B}_{\pi/9},\mathrm{B}_{3\pi/19}$, the entries in the reduced integer angle ratios and their sum are all odd. Hence $r+s+t\equiv h_v\pmod 2$, and every vertex has even degree. For $\mathrm{B}_{5\pi/27}$, the angle-sum equation $5r+6s+16t=27h_v$ gives just one odd-degree type, the full vertex $9\beta$. Setting $s=0$ gives $5r+16t=27h_v$, which has no nonnegative integer solution. Thus every vertex contains a $\beta$-angle. If every tile must meet a $9\beta$ vertex, the disk can contain only vertices of type $9\beta$, leaving nowhere for an $\alpha$-angle, a contradiction.

(2) \textbf{Eight exclusions using the absence of 12-valent vertices and groups at 11-valent vertices.} None of the remaining eleven prototiles admits a 3-valent vertex. Each vertex therefore contributes at least $2$, so $q\le13$. Vertices of degrees $12,13$ must be full, all their incident tiles must be unsubdivided, and the angle multiplicities at the center must have the same parity. For an angle ratio $i:j:k$, solve $(j-i)s+(k-i)t=(i+j+k)(2-\varepsilon)-i(q-\varepsilon)$ subject to $0\le s+t\le q-\varepsilon$. For $\mathrm{A}_{\pi/14},\mathrm{B}_{\pi/8},\mathrm{B}_{3\pi/17},\mathrm{A}_{2\pi/13},\mathrm{B}_{2\pi/11},\mathrm{A}_{\pi/6}$, there are no degree-five solutions and no degree-thirteen solutions with all multiplicities odd. These prototiles also admit no 12-valent vertex, since the far corners around such a vertex must have degrees four and five. For $\mathrm{B}_{\pi/15},\mathrm{B}_{\pi/11}$ there is no degree-thirteen solution with all multiplicities odd, and the only degree-five types are $5\beta$ and $4\beta+\gamma$. The first prototile admits no 12-valent full vertex. For the second, the sole degree-twelve candidate is $10\alpha+2\gamma$. Its two central $\gamma$-tiles match along $a$ at a 5-valent $\beta$-end, and the far corner of the adjacent central $\alpha$-tile is the 4-valent half-vertex $\alpha+\beta+\gamma$. The longest edge from this corner to the 5-valent vertex cannot lie along the line of the straight angle. It must therefore match a $\beta$-tile edge-to-edge, placing a forbidden $\alpha$-angle at the 5-valent vertex, a contradiction. Thus all eight prototiles satisfy $4\le q\le11$. The only positive-curvature tile is $(4,6,11)$, with curvature $1/132$, and every other unsubdivided tile has curvature at most $-1/140$. At an 11-valent full vertex with only unsubdivided incident tiles, the odd cycle forces all far corners to have degree five, excluding $(4,6,11)$. Thus we may choose a subdivided incident tile, taking the straight-angle tile itself at a half-vertex. Its other three boundary vertices all have degree four, and its curvature is $-7/44$. Grouping it with the at most ten tiles of type $(4,6,11)$ there gives a group of curvature at most $-7/44+10/132=-1/12$. These groups are disjoint, giving a contradiction.

(3) \textbf{Direct discharging for $\mathrm{A}_{\pi/8},\mathrm{B}_{\pi/7},\mathrm{B}_{\pi/6}$.} Their angle ratios are $1:2:5,1:2:4,2:3:7$, respectively. None admits a degree-thirteen solution with all multiplicities odd. The degree-twelve solutions with multiplicities of the same parity are $(8,4,0),(10,2,0),(12,0,0)$, respectively, and the additional positive-curvature tile is $(4,5,12)$, with curvature $1/30$. Around a 12-valent star, the far corners alternate between degrees four and five, the center contains no $\gamma$-angle, and radial $c$-edges alternate with shorter edges. Since $r>s$ at the center, at least one pair of central $\alpha$-tiles matches along $c$.

\noindent The two far $\beta$-angles cannot meet at a 4-valent vertex, so every radial $c$-edge terminates at a 5-valent vertex, and positive-curvature tiles occur in pairs at these ends. A 5-valent full vertex can only have type $3\beta+2\gamma$ or $2\alpha+3\gamma$. It can accommodate at most one pair, and parity of the edge ends forces at least one incident tile to be subdivided. If a 5-valent half-vertex accommodated two pairs, a single edge of its straight-angle tile would cover two complete legs ending at 4-valent full vertices, contrary to Corollary 2.4. Transfer the curvature of each pair of $(4,5,12)$ tiles, namely $1/15$, to the subdivided tile or the straight-angle tile at that 5-valent vertex. At full vertices a receiving tile receives only at its $\beta,\gamma$ corners, hence at no more than two corners. Suppose it also receives at $k$ 5-valent subdivision vertices. For $k=0$ its adjusted curvature is at most $-7/44+2/15<0$. For $k=1$ the bound is $-1/5+2/15$ or $-11/40+3/15$, depending on the number of receiving corners. For $k\ge2$ it is $1/4-3k/10+(2+k)/15<0$. Tiles of the other positive-curvature type $(4,6,11)$ still form independent negative-curvature groups at their 11-valent vertices: the recipient's three other vertices all have degree four, so there is no overlap with the transfer at 5-valent vertices. This excludes families $\mathrm{A}$ and $\mathrm{B}$ completely.

\subsection*{4.3\quad Family $\mathrm{C}$ and the remaining right-triangle prototiles}

For the generic parameters of family $\mathrm{C}$ ($0<\alpha<\pi/6,\ \alpha\ne\pi/9$), Section 3.2 gave $q\le12$ and, for $\mathrm{C}_{\pi/12}$, the stronger bound $q\le11$. Write $D=\gamma^3$ for the type of a 3-valent full vertex and $X=\alpha\beta\gamma\pi$ for the type of a 4-valent half-vertex. Among the unsubdivided tiles avoiding vertices of type $D$, only $(4,6,11)$ has positive curvature ($1/132$). Transfer its $1/132$ to the straight-angle tile at its type-$X$ corner. Each subdivision vertex receives at most $3/132=1/44$. A subdivided tile has $4\le m\le8$, and its adjusted curvature is at most%
\[
\frac{5}{6}-\frac{m}{4}+\frac{1}{20-2m}+\frac{m-3}{44}\le-\frac{2}{33}.
\]

At each vertex of type $D$, group the three incident tiles as before. If at least two are subdivided, the group curvature is at most $1/12-4/33=-5/132$. If only one is subdivided, apply (3.2) with $d\in\{6,7,8\}$. For $\ell=0$ the three values are $-1/24,-37/462,-1/20$, respectively, and each additional subdivision vertex decreases the bound by at least $1/6$. Even after an inflow of at most $(\ell+1)/44$, the group curvature is at most $-1/24+1/44=-5/264$, a contradiction.

\textbf{Direct exclusion of $\mathrm{C}_{\pi/9}$.} The angle ratio is $1:2:6$, and the two types of 5-valent vertices are $G=3\beta+2\gamma$ and $Y=[3\alpha+\gamma]$. The two 13-valent types $12\alpha+\gamma,8\alpha+5\beta$ violate the parity condition, and the 14-valent type $10\alpha+4\beta$ violates $r\le s$. The angle equation has no solution for a 12-valent half-vertex, so $q\le12$. A tile with $k\ge1$ subdivision vertices has curvature at most $-k/12$. At each vertex of type $D$, the three incident tiles, with $K$ subdivision vertices in total, have raw curvature sum at most $-K/24$. Outside these groups, the positive-curvature tiles have types $(4,5,12)$ and $(4,6,11)$. Fix a 12-valent vertex $v$ and denote its type by $H$. If a tile through $v$ is subdivided, the contribution remaining after that of $v$ is deducted is $5$. Its two far corners have types $X,D$, and its unique subdivision vertex has type $X$. Checking each edge using Corollary 2.4 and $b/a=2\cos(\pi/9)<2$ shows that the subdivision vertex can only lie opposite $v$, on side $b$ (at $v$ the tile contributes angle $\beta$). Thus all radial edges match edge-to-edge, ruling out $10\alpha+\beta+\gamma$ and leaving only $H=6\alpha+6\beta$. For a tile of type $(4,5,12)$ incident with this center, ruling out repeated angles at endpoints of type $X$ or $Y$ leaves only $XHG,HXG$ (in $\alpha,\beta,\gamma$ order).

Each $(4,5,12)$ tile transfers its positive curvature $1/30$ in one of two ways. First, pair each $XHG$ tile $T_1$ along its $c$-side with the matching $HXG$ tile $T_2$, and transfer their combined curvature $2/30=1/15$ from $T_1$ across its $b$-side to the opposite tile $T_3$ (Figure 6). Here $v,w,p_1$ are vertices of types $H,G,X$, respectively. Tile $T_3$ must contribute at $w$ the angle $\beta$; its $c$-side extends past $p_1$ to a half-vertex $v_1$. On $T_3$, the 5-valent $\beta$-corner and the first subdivision vertex along its $c$-side uniquely determine $T_1$, so $T_3$ receives at most one transfer of $1/15$. Second, each unpaired $HXG$ tile transfers $1/30$ across its $c$-side to the opposite tile $T_4=(X,H,D;X)$. At the 12-valent vertex $v$, this tile contributes angle $\beta$, and the unique subdivision vertex on its $b$-side has type $X$. We now bound the adjusted curvature in each case.

\textbf{The receiving tile $T_3$.} Suppose $T_3$ has $k$ subdivision vertices ($1\le k\le4$). Let $q_\gamma$ denote the degree of the corner of $T_3$ with angle $\gamma$. If $q_\gamma=3$ (type $D$) and $k=1$, then the corners of $T_3$ with angles $\beta,\gamma$ and the subdivision vertex $p_1$ have respective degrees $5,3,4$. Equation (2.1) forces $v_1$ to be an 11-valent half-vertex, but the sum of ten non-straight angles, even if all equal $\alpha=\pi/9$, exceeds $\pi$. Hence if $q_\gamma=3$, then $k\ge2$. After the transfer of $1/15$, if $q_\gamma=3$ ($2\le k\le4$), the tile has curvature at most $1/10-k/4+1/(13-2k)\le-k/12$; if $q_\gamma\ne3$ ($1\le k\le4$), the bound is $1/60-k/4+1/(12-2k)\le-k/24$. If $q_\gamma=3$, consider the three tiles incident with its $\gamma$-corner. Since $T_3$ has at its $\beta$-corner a vertex $w$ of degree five and type $G$, this group is disjoint from the three-tile group containing $T_4$ below. If $T_3$ is the only subdivided tile in its group, then $K=k\in\{2,3,4\}$, and each of the other two tiles has raw curvature at most $1/12$. After the transfer of $1/15$, the group has curvature sum at most $1/10-k/4+1/(13-2k)+2/12$, which for $k=2,3,4$ takes the respective values $-11/90,-143/420,-8/15$, all less than $-K/24$. If at least two tiles in the group are subdivided, then $K\ge3$, and the group contains at most one unsubdivided tile, of raw curvature at most $1/12$. A tile with $k_i$ subdivision vertices receives at most one transfer of $1/15$ and has adjusted curvature at most $-k_i/12$. Hence the curvature sum of the group is at most $1/12-K/12\le-K/24$.

\textbf{Transfer of $1/30$ to the three tiles at a vertex of type $D$.} Denote the three-tile group containing $T_4=(X,H,D;X)$ by $\{T_4,T_5,T_6\}$. In $T_4$, denote the vertex at the $\gamma$-corner by $u$; it is a 3-valent full vertex of type $D$. Tile $T_4$ has an unsubdivided $a$-side joining $u$ to the 12-valent full vertex $v$. By Corollary 2.4 it matches $T_5$ edge-to-edge along the latter's $a$-side, so $T_5$ contributes at $u$ the angle $\gamma$ and at $v$ the angle $\beta$. The radial edge of $T_6$ along $T_4.b$ must end at the unique subdivision vertex of $T_4.b$, of type $X$. Hence this edge is $T_6.a$, and the subdivision vertex is where $T_6$ has its 4-valent $\beta$-corner. It follows that $T_6.b$ coincides along its full length with $T_5.b$, so $T_5.b$ is unsubdivided. As shown above, the unique subdivision vertex of any $(X,H,D;X)$ tile lies on its $b$-side, so $T_5$ is unsubdivided. By (2.1), $T_5=(6,12,3;\varnothing)$, with raw curvature $1/12$. Within the group, only $T_4$ is an $(X,H,D;X)$ tile, and it has only one $c$-side. Thus the entire group receives at most one transfer of $1/30$. The $\beta$-corners of its three tiles have degrees $12,12,4$, respectively, so none is a 5-valent vertex of type $G$, and the group is disjoint from the group containing $T_3$ above. Since $T_6.b$ matches $T_5.b$ edge-to-edge, the tile $T_6$ has an $\alpha$-corner of degree $6$, giving corner degrees $(6,4,3)$. By (2.1), $C_{T_6}=8$. Suppose $T_6$ has $k_6$ subdivision vertices of degrees $d_i$. Then $1\le k_6\le4$, and the group has $K=1+k_6$ subdivision vertices in total. Since $\kappa(T_4)+\kappa(T_5)=-1/12+1/12=0$, the raw curvature sum of the group is $\kappa(T_6)=1/4-k_6/2+\sum_{i=1}^{k_6}1/d_i$, where $d_i\ge4$ and $\sum_i(d_i-2)=8$. For $k_6=1,2,3,4$, the maxima occur at $(10),(4,8),(4,4,6),(4,4,4,4)$ and are $-3/20,-3/8,-7/12,-3/4$, respectively. After at most one transfer of $1/30$, the respective upper bounds are $-7/60,-41/120,-11/20,-43/60$, all less than $-K/24$.

Thus the subdivided tiles and the three-tile groups to which they belong at vertices of type $D$ retain, after the transfers from $(4,5,12)$ tiles, a curvature deficit of at least $1/24$ per subdivision vertex. Next, each $(4,6,11)$ tile transfers its curvature $1/132$ to the straight-angle tile at its 4-valent corner of type $X$. Each subdivision vertex receives at most $3/132=1/44$, leaving a net deficit of at least $1/24-1/44=5/264$ per subdivision vertex. Moreover, the number of $(4,6,11)$ tiles is at most $3s_R+O(R)$, and the number of $(4,5,12)$ tiles is at most $2s_R+O(R)$. Among the remaining tiles in the disk, count those that avoid vertices of type $D$, have no subdivision vertices, and are of neither type $(4,5,12)$ nor type $(4,6,11)$. Denote their number by $M_R$ (each has curvature at most $-1/140$). Summing gives $\sum_{T\in F_R}\kappa(T)\le-5s_R/264-M_R/140+O(R)$ and $f_R\le8s_R+M_R+O(R)$, a contradiction.

\par\smallskip\noindent\begin{minipage}{\linewidth}
\noindent\makebox[\linewidth][c]{\sbox{\figbox}{%
\begin{tikzpicture}[
  x=2.1cm,y=2.1cm,
  line join=round,line cap=round,
  border/.style={draw=tileEdge,line width=.65pt},
  tile/.style={font=\small,inner sep=1pt},
  pointlabel/.style={font=\footnotesize,inner sep=1.5pt}]
  \definecolor{tileEdge}{HTML}{354553}
  \definecolor{tileBlue}{HTML}{CFE1EB}
  \definecolor{tileBlueDark}{HTML}{ACCBD9}
  \definecolor{tileOrange}{HTML}{F1BA8C}
  \definecolor{cutMark}{HTML}{A33436}
  \coordinate (g) at (0,0);
  \coordinate (h) at ({cos(120)},{sin(120)});
  \coordinate (x) at ({2*cos(20)},0);
  \coordinate (far) at ({2*cos(20)+cos(120)},{sin(120)});
  \coordinate (y) at ({sin(120)/sin(20)},0);
  \coordinate (tip) at ({cos(40)},{-sin(40)});
  \fill[tileBlueDark] (g)--(h)--(x)--cycle;
  \fill[tileBlue] (h)--(far)--(x)--cycle;
  \fill[tileOrange] (g)--(y)--(tip)--cycle;
  \draw[border] (g)--(h)--(far)--(x)--(y)--(tip)--cycle;
  \draw[border] (h)--(x) (g)--(x);
  \node[tile] at (.39,.23) {$T_1$};
  \node[tile] at (.98,.61) {$T_2$};
  \node[tile] at (1.02,-.27) {$T_3$};
  \path (h)--(x) node[pos=.36,above right=1pt,pointlabel] {$c$};
  \path (g)--(x) node[pos=.47,above,pointlabel] {$b$};
  \draw[->,tileEdge,line width=.7pt] (1.33,.14)--(1.33,-.18);
  \foreach \point in {g,h,y}{\fill[tileEdge] (\point) circle[radius=1.45pt];}
  \fill[cutMark] (x) circle[radius=1.6pt];
  \node[pointlabel,anchor=east] at (g) {$w$};
  \node[pointlabel,anchor=south east] at (h) {$v$};
  \node[pointlabel,anchor=south west,text=cutMark] at (x) {$p_1$};
  \node[pointlabel,anchor=west] at (y) {$v_1$};
\end{tikzpicture}%
}\ifdim\wd\figbox>\linewidth\sbox{\interbox}{\resizebox{\linewidth}{!}{\usebox{\figbox}}}\else\sbox{\interbox}{\usebox{\figbox}}\fi\ifdim\dimexpr\ht\interbox+\dp\interbox\relax>96bp\resizebox*{!}{96bp}{\usebox{\interbox}}\else\usebox{\interbox}\fi}\par\vspace{3bp}\captiontext{Figure 6\quad Curvature transfer at $N=15$ for the prototile $\mathrm{C}_{\pi/9}$.}
\end{minipage}\par\smallskip%
Only three right-triangle prototiles remain in the fifteen-neighbor case: $\mathrm{R}_{\pi/10},\mathrm{R}_{\pi/8},\mathrm{R}_{\pi/6}$. By Lemma 2.6, with the orientation-class condition of Lemma 2.5 and, for $\mathrm{R}_{\pi/6}$, the allowance $c=a+a$, the candidate sets become empty after $4,3,2$ rounds of compatibility filtering, respectively (see Table 5). This proves Proposition 4.1. $\square$

\pdfbookmark[1]{5 Excluding thirteen neighbors}{chapter-5}
\section*{5\quad Excluding thirteen neighbors}
\noindent\textbf{Proposition 5.1.} The common neighbor number of a convex monohedral plane tiling cannot equal $13$.

When $N=13$, the bound $N\le8$ excludes pentagonal and hexagonal prototiles. It remains to exclude quadrilaterals as well as triangles.
\subsection*{5.1\quad Quadrilateral prototiles}
For a quadrilateral prototile, corners have degree at most $12$ and subdivision vertices have degree at most $11$. By (2.5), every subdivided tile satisfies $\kappa(T)\le-5/66$. The degrees of the four corners of an unsubdivided tile sum to $21$. Only $(12,3,3,3)$ and $(11,4,3,3)$ have positive curvature ($1/12$ and $1/132$, respectively), and all other types have curvature at most $-1/30$. The tiling must therefore contain an 11- or 12-valent vertex. Every 12-valent vertex must be a full vertex, since the only other vertices of each incident tile are three 3-valent corners.

\textbf{Frequency of 3-valent full vertices and three families of angles.} Let $p_R$ denote the number of 3-valent full vertices in $B_R$. Counting tile corners, sums of nonstraight angles, and neighbor contributions in the disk gives $\sum_v(q+\varepsilon-4)=O(R)$ and $\sum_v[q(q-4)+2\varepsilon]=5f_R+O(R)$. To isolate the 3-valent vertices, subtract the summand of the second identity from $12(q+\varepsilon-4)$. The result, $(12-q)(q-4)+10\varepsilon$, is nonnegative for $q\ge4$ and takes the values $-9$ and $1$ at 3-valent full and half-vertices, respectively. Hence
\begin{equation}
p_R\ge\frac{5}{9}f_R-O(R).\tag{5.1}
\end{equation}
Any three distinct corners of the quadrilateral have angle sum less than $2\pi$, so at every 3-valent full vertex at least one angle label occurs twice or more. If the same label were repeated at every such vertex, then $2p_R\le f_R+O(R)$, contradicting (5.1). Draw a directed edge $U\to V$ whenever the relation $2U+V=2\pi$ occurs, allowing a loop when $U=V$. Consider two directed edges with distinct initial vertices. If they involve four distinct angle labels, the four angles would sum to more than $2\pi$. If two nonloop edges have the same terminal vertex, three distinct angles would already sum to $2\pi$. Thus the two edges must meet head to tail, one must be a loop, or they must form a directed 2-cycle. Since the four interior angles sum to $2\pi$ and each is strictly less than $\pi$, they belong to one of the following three one-parameter families ($x,y>0$):
\[
\begin{gathered}
(x,2\pi/3-2x,2\pi/3,2\pi/3+x),\\
(x,2\pi/3-x/3,2\pi/3+2x/3,2\pi/3-4x/3),\\
(y,2\pi/3-y,2\pi/3,2\pi/3),\qquad y\le\pi/3.
\end{gathered}
\]
\textbf{Exclusion of small-angle intervals and reduction to finitely many angle spectra.} In the first family when $x<2\pi/33$ and in the second when $x<2\pi/31$, the small angle cannot occur at a 3-valent vertex. An 11-valent half-vertex or a 12-valent full vertex containing any other angle would then exceed the neighbor count allowed for an individual tile, while twelve small angles sum to less than $2\pi$. At an 11-valent full vertex, all three large angles exceed $\pi/2$, and exactly three large angles must occur. Substitution into the angle-sum equation bounds the multiplicity of the small angle by $6$ and $4$, respectively, contradicting degree eleven. In the third family, except when $y\in\{\pi/6,\pi/3\}$, neither small angle can occur at a 3-valent vertex. The neighbor count per tile leaves only an 11-valent full vertex consisting entirely of small angles. Solving the angle-sum equation gives $y\in\{2\pi/21,4\pi/27,2\pi/11\}$.

To list all fixed angle spectra that admit a vertex of high degree, divide the three family parameters by $2\pi/3,2\pi,2\pi/3$, respectively, and denote the resulting parameter by $z$. In units of $2\pi/3$ the four angles are then $(z,1-2z,1,1+z)$, $(3z,1-z,1+2z,1-4z)$, and $(z,1-z,1,1)$, respectively. For a vertex of high degree take $(m,b)\in\{(12,3),(11,3),(10,3/2)\}$ and write the sum of the nonstraight angles of total multiplicity $m$ as $j+sz=b$. In the three families the slope $s$ lies in $[m-3j,m]\setminus\{m-3j+1\}$, $3m-7j+3\{0,\ldots,2j\}$, and $[m-2j,m-j]$, respectively. None of the three families permits the simultaneous conditions $j=b,s=0$, so only the rational values $z=(b-j)/s$ need be considered. Discard the nonconvex spectra, the intervals already excluded, and the spectra for which $z$ has odd denominator. The last of these admit no half-vertex and are excluded by the edge-to-edge classification [2]. This leaves $27$ reduced rational angle spectra, which we exclude in three groups.

\textbf{(1) Exclusion of sixteen spectra by angle multiplicities and modular arithmetic.} For each of the nine spectra in the left column of Table~3, let $L$ be the sum of the four angle-ratio coefficients. For the indicated coefficient $u$, $L-u$ is not the sum of two coefficients and $L/2-u$ is not any of the coefficients. Hence the corresponding angle cannot occur at a 3-valent vertex. This rules out 11-valent half-vertices and 12-valent full vertices. Denote the multiplicities of the three larger angles $\beta,\gamma,\delta$ by $b,c,d$, respectively. The multiplicity of the smallest angle $\alpha$ is $11-b-c-d$. Reducing the equation for an 11-valent full vertex modulo the coefficient of $b$ gives the residues in the last column of Table~3 and rules out every nonnegative integer solution. For the other seven spectra, $(2,17,36,53)$, $(2,17,19,36)$, $(4,15,34,49)$, $(6,17,40,57)$, $(4,17,21,38)$, $(3,14,20,23)$, and $(3,16,19,22)$, the second-smallest angle in the first five and the smallest angle in the last two cannot occur at a 3-valent vertex. The four corners of a straight-angle tile therefore contribute at least $5$, and the total multiplicity of nonstraight angles at a half-vertex is at most $9$. However, let $u_2$ denote the second-smallest angle-ratio coefficient and $n_2,n_3,n_4$ the multiplicities of the last three angle labels. Direct inspection using $n_2+n_3+n_4\le\lfloor(L/2)/u_2\rfloor\le3$ shows that the least possible total multiplicity of nonstraight angles at a half-vertex is $10$ in all seven spectra. Thus none admits a half-vertex, and [2] excludes all seven.

\begin{paperTable}
\paperTableCaption{Table 3}{Equations for 11-valent full vertices and modular exclusions for nine quadrilateral angle spectra}
\begin{tabular}{cccc}
\hline\noalign{\vskip 2bp}
\paperTableHead{\shortstack{Reduced angle ratio\\$\alpha:\beta:\gamma:\delta$}} & \paperTableHead{\shortstack{Forbidden angle\\coefficient $u$}} & \paperTableHead{\shortstack{Equation for an\\11-valent full vertex}} & \paperTableHead{\shortstack{Residues of the rearranged right-hand\\side modulo the coefficient of $b$}}\\\noalign{\vskip 2bp}
\hline
$(2,13,28,41)$ & $13$ & $11b+26c+39d=62$ & $7,3,10,1$\\
$(2,15,17,32)$ & $15$ & $13b+15c+30d=44$ & $5,3,1$\\
$(2,9,20,29)$ & $9$ & $7b+18c+27d=38$ & $3,6,2,4$\\
$(2,9,11,20)$ & $9$ & $7b+9c+18d=20$ & $6,4,2$\\
$(2,5,12,17)$ & $5$ & $3b+10c+15d=14$ & $2,1$\\
$(1,4,6,7)$ & $1$ & $3b+5c+6d=7$ & $1,2$\\
$(4,9,22,31)$ & $9$ & $5b+18c+27d=22$ & $2,4$\\
$(4,7,18,25)$ & $7$ & $3b+14c+21d=10$ & $1$\\
$(4,9,13,22)$ & $9$ & $5b+9c+18d=4$ & $4$\\
\hline
\end{tabular}
\end{paperTable}

\textbf{(2) Exclusion of six spectra by radial chains of small angles.} For the six spectra in Table~4, label the angles in increasing order as $\alpha,\beta,\gamma,\delta$. None of the six admits a 3-valent half-vertex, an 11-valent half-vertex, or a 12-valent vertex. Indeed, at a 12-valent center the three far corners of every incident tile must all be 3-valent, whereas every candidate 12-valent type in the six spectra has a central tile with a far angle forbidden at a 3-valent vertex. For instance, for the angle ratio $(2,3,8,11)$ and the candidate type $\alpha^{12}$, the far angle $\beta$ cannot occur at a 3-valent vertex. Thus only 11-valent full vertices remain. Every candidate type contains nine copies of $\alpha$, so there must be at least five consecutive $\alpha$-tiles around the center. Each central tile is unsubdivided, and its three far-corner degrees are a permutation of $3,3,4$. For a fixed cyclic angle order, reading the three far angles and their degrees clockwise or counterclockwise gives at most six records. For two records to be adjacent, the radial edges they share must agree in length, and the two angles they contribute at the far end must belong to a single admissible vertex type. If the far end is a 3-valent vertex $p$, the outer tile $T_3$ must match the two outer edges of the inner tiles $T_1,T_2$ in a single orientation (Figure~7(a)). Write $e_{\alpha\beta}=e_{\beta\alpha}$ for the side or diagonal joining the corners labeled $\alpha,\beta$, and use the analogous notation for the other pairs. In the cyclic order $(\alpha,\beta,\gamma,\delta)$, since $\alpha<(\pi-\beta)/2$, the diagonal $e_{\alpha\gamma}$ gives $|e_{\alpha\beta}|\ne |e_{\beta\gamma}|$. Assign distinct length labels to these two sides and leave the others unrestricted. In the other two cyclic orders allow all four sides to have equal length. Extend runs of consecutive central $\alpha$-tiles one step at a time in the directed graph of admissible transitions (Table~4). For each of the six spectra, the upper bound in every cyclic order is less than $5$, excluding all six.

\par\smallskip\noindent\begin{minipage}{\linewidth}
\noindent\makebox[\linewidth][c]{\sbox{\figbox}{%
\begin{tikzpicture}[
  x=1.12cm,y=1.12cm,line join=round,line cap=round,
  border/.style={draw=tileEdge,line width=.65pt},
  tile/.style={font=\small,inner sep=1pt},
  pointlabel/.style={font=\footnotesize,inner sep=1.5pt},
  subcaption/.style={font=\footnotesize,inner sep=0pt,anchor=north}]
  \definecolor{tileEdge}{HTML}{354553}
  \definecolor{tileBlue}{HTML}{CFE1EB}
  \definecolor{tileBlueDark}{HTML}{ACCBD9}
  \definecolor{tileOrange}{HTML}{F1BA8C}
  \begin{scope}
    \coordinate (vleft) at (0,0);
    \coordinate (remote) at (2.35,0);
    \coordinate (up) at (2.92,.95);
    \coordinate (down) at (2.92,-.95);
    \fill[tileBlueDark] (vleft)--(1.43,1.13)--(up)--(remote)--cycle;
    \fill[tileBlue] (vleft)--(1.43,-1.13)--(down)--(remote)--cycle;
    \fill[tileOrange] (remote)--(up).. controls (3.83,.62) and (3.83,-.62) ..(down)--cycle;
    \draw[border] (remote)--(vleft)--(1.43,1.13)--(up)--(remote)--(down)--(1.43,-1.13)--(vleft);
    \draw[border,dashed] (up).. controls (3.83,.62) and (3.83,-.62) ..(down);
    \node[tile] at (1.72,.55) {$T_1$};
    \node[tile] at (1.72,-.55) {$T_2$};
    \node[tile] at (3.00,0) {$T_3$};
    \node[pointlabel] at (.64,.24) {$\alpha$};
    \node[pointlabel] at (.64,-.24) {$\alpha$};
    \fill[tileEdge] (vleft) circle[radius=1.5pt] (remote) circle[radius=1.5pt];
    \node[pointlabel,anchor=east] at (vleft) {$v$};
    \node[pointlabel,anchor=north east] at (remote) {$p$};
    \node[subcaption] at (1.75,-1.66) {\shortstack{(a) Inner and outer tiles\\at the 3-valent far endpoint $p$}};
  \end{scope}
  \begin{scope}[shift={(6,0)}]
    \coordinate (vright) at (0,-1.18);
    \coordinate (radial) at (0,.52);
    \coordinate (lefttip) at (-.71,.89);
    \coordinate (righttip) at (.71,.89);
    \coordinate (previous) at (-1.18,.46);
    \coordinate (next) at (1.18,.46);
    \coordinate (outertip) at (0,1.30);
    \fill[tileBlueDark] (vright)--(previous)--(lefttip)--(radial)--cycle;
    \fill[tileBlue] (vright)--(radial)--(righttip)--(next)--cycle;
    \fill[tileOrange] (radial)--(lefttip)--(outertip)--(righttip)--cycle;
    \draw[border] (vright)--(previous)--(lefttip)--(outertip)--(righttip)--(next)--cycle;
    \draw[border] (vright)--(radial) (lefttip)--(radial)--(righttip);
    \node[tile] at (-.44,-.02) {$T_{i-1}$};
    \node[tile] at (.43,-.02) {$T_i$};
    \node[tile] at (0,.95) {$T'_i$};
    \foreach \point in {vright,radial,lefttip,righttip}{\fill[tileEdge] (\point) circle[radius=1.5pt];}
    \node[pointlabel,anchor=north] at (vright) {$v$};
    \node[pointlabel,anchor=north west] at (radial) {$p_i$};
    \node[pointlabel,anchor=south east] at (lefttip) {$w_{i-1}$};
    \node[pointlabel,anchor=south west] at (righttip) {$w_i$};
    \node[subcaption] at (0,-1.66) {\shortstack{(b) Adjacent inner tiles and outer tiles\\around the center $v$}};
  \end{scope}
\end{tikzpicture}%
}\ifdim\wd\figbox>\linewidth\sbox{\interbox}{\resizebox{\linewidth}{!}{\usebox{\figbox}}}\else\sbox{\interbox}{\usebox{\figbox}}\fi\ifdim\dimexpr\ht\interbox+\dp\interbox\relax>119bp\resizebox*{!}{119bp}{\usebox{\interbox}}\else\usebox{\interbox}\fi}\par\vspace{3bp}\captiontext{Figure 7\quad Local configurations in a quadrilateral tiling.}
\end{minipage}\par\smallskip%
\begin{paperTable}
\paperTableCaption{Table 4}{Upper bounds on the maximum length of a run of consecutive small angles $\alpha$ around an 11-valent center for six quadrilateral angle spectra}
\begin{tabular}{ccccc}
\hline\noalign{\vskip 2bp}
\paperTableHead{\shortstack{Reduced angle ratio\\$\alpha:\beta:\gamma:\delta$}} & \paperTableHead{\shortstack{Angle multiplicities at\\an 11-valent full vertex}} & \paperTableHead{$(\alpha,\beta,\gamma,\delta)$} & \paperTableHead{$(\alpha,\beta,\delta,\gamma)$} & \paperTableHead{$(\alpha,\gamma,\beta,\delta)$}\\\noalign{\vskip 2bp}
\hline
$(1,8,10,11)$ & $9\alpha+\gamma+\delta$ & $2$ & $3$ & $3$\\
$(1,8,9,10)$ & $9\alpha+\gamma+\delta$ & $2$ & $4$ & $4$\\
$(2,7,16,23)$ & $9\alpha+\beta+\delta$ & $1$ & $2$ & $2$\\
$(1,6,7,8)$ & $9\alpha+\beta+\gamma$ & $2$ & $4$ & $4$\\
$(2,7,9,16)$ & $9\alpha+\beta+\gamma$ & $1$ & $1$ & $2$\\
$(2,3,8,11)$ & $9\alpha+2\beta$ & $1$ & $2$ & $2$\\
\hline
\end{tabular}
\end{paperTable}

\begingroup\emergencystretch=3em\relax\textbf{(3) Direct exclusion of the final five spectra.} In units of $\pi$, the remaining five spectra are $(1/12,1/2,2/3,3/4)$, $(1/6,1/3,2/3,5/6)$, $(1/8,1/2,5/8,3/4)$, $(1/6,1/2,2/3,2/3)$, and $(1/6,4/9,11/18,7/9)$.\par\endgroup

\textbullet\quad \textbf{First two spectra.} In the first spectrum, $\alpha=\pi/12$ cannot occur at a 3-valent vertex, so there is no 12-valent vertex. In the second spectrum a 12-valent center must consist entirely of $\alpha=\pi/6$. If $\alpha$ is adjacent to $\beta=\pi/3$, the radial edge leading to $\beta$ must have the same length as the other adjacent edge. The resulting isosceles triangle has base angle $5\pi/12>\pi/3$, a contradiction. If $\alpha$ is opposite $\beta$, the far ends alternate between $(\gamma,\gamma)$ and $(\delta,\delta)$. The outer tile at a $(\gamma,\gamma)$ end must extend past the $\beta$ endpoints on both sides, contributing straight angles there. This forces the outer tile at the adjacent $(\delta,\delta)$ end to contribute its unique $\gamma$ angle twice, a contradiction. Thus $q\le11$ in both spectra. Replacing the coefficient $12$ by $11$ in the derivation of (5.1) gives $p_R\ge5f_R/8-O(R)$. The only 3-valent full vertices are $\gamma^3$ and $\beta\delta^2$, with respective counts bounded by $f_R/3,f_R/2$. If $\gamma$ is adjacent to $\alpha$, every $\gamma^3$ vertex is incident with a subdivided tile, since otherwise a base angle $\pi/6$ would have to fit strictly inside $\alpha\le\pi/6$. If $\gamma$ is opposite $\alpha$, every $\beta\delta^2$ vertex is incident with a subdivided tile. Thus the number of subdivided tiles is at least $f_R/8-O(R)$ or $7f_R/48-O(R)$, respectively. Even if all other tiles have curvature $1/132$, the average curvature is strictly negative.

\textbullet\quad \textbf{Third spectrum, $(1/8,1/2,5/8,3/4)$.} Since $\alpha=\pi/8$ cannot occur at a 3-valent vertex, there is no 12-valent vertex. The only 11-valent vertex is the full vertex $\alpha^{10}\delta$. Let $S$ count these vertices and $Z$ the subdivided tiles incident with them. Let $M,H$ count the unsubdivided and subdivided tiles, respectively, that are not incident with an 11-valent vertex. Every tile counted by $Z$ has curvature at most $-5/66$, so
\[
f_R=11S+M+H+O(R),\qquad \sum_{T\in F_R}\kappa(T)\le\frac{S-Z}{12}-\frac{M}{30}-\frac{3H}{20}+O(R)
\]

(using $\frac{11S-Z}{132}-\frac{5Z}{66}=\frac{S-Z}{12}$). Let $u,v$ count the 3-valent vertices of types $\gamma^2\delta,\beta\delta^2$, respectively. At 4-valent vertices, $\gamma$ occurs at most $3$ times as often as $\alpha$, and $\delta$ occurs at most as often as $\alpha$. If $\delta$ is adjacent to $\alpha$, every $\gamma^2\delta$ vertex is incident with a subdivided tile, so $u\le2(Z+H)+O(R)$. On the $11S-Z$ unsubdivided tiles incident with 11-valent vertices, counting $\gamma$ angles gives $2u\ge8S-Z-3M-3H-O(R)$. Combining the two bounds yields $8S\le5Z+3M+7H+O(R)$, and substitution into the curvature bound gives $\sum\kappa\le-f_R/2460+O(R)$. If $\delta$ is opposite $\alpha$, put $x=|e_{\alpha\beta}|$ and $y=|e_{\beta\delta}|$. Then $y/x<\tan(\pi/8)<1/2$. Every $\beta\delta^2$ vertex is incident with a subdivided tile, and a tile counted by $Z$ cannot contribute the $\beta$ angle there. Otherwise the first tile across the long edge $x$, contributing a $\delta$ angle, would end at the unique subdivision vertex. Both nonstraight angles there would be right angles, so the next tile would either create a second subdivision vertex or cross the 11-valent full vertex. Thus $v\le Z+2H+O(R)$. Split $M$ into the tiles whose $\alpha$ corner is 4-valent, counted by $M_\alpha$ (curvature at most $-1/15$), and the remaining tiles, counted by $M_0$. On the $11S-Z$ tiles, count the $\delta$ angles and use $2u\le f_R+O(R)$ to obtain $7S\le6Z+3M_\alpha+M_0+11H+O(R)$. Substitution into the curvature bound gives $\sum\kappa\le-f_R/960+O(R)$.

\noindent\textbullet\quad\textbf{Last two spectra.} The differences between the smallest angle and the other angles immediately exclude 11-valent vertices. Positive-curvature tiles occur only in an inner ring around a 12-valent center $v$, consisting of unsubdivided tiles of type $(12,3,3,3)$ with $T_i=(v,p_i,w_i,p_{i+1})$. In Figure~7(b), the inner tiles $T_{i-1},T_i$ share the radial edge from $v$ to $p_i$, and the outer tile $T'_i$ passes through $w_{i-1},p_i,w_i$. By the double-ring argument [14], if $T'_i$ were unsubdivided, its fourth corner would have to be another 12-valent vertex. Continuing in both directions would force all the outer tiles to share that vertex. The inner and outer rings would then be glued along their entire boundary to form a sphere, contradicting the planar embedding. Thus every $T'_i$ is subdivided. Transfer the curvature of each $T_i$, namely $1/12$, to the corresponding $T'_i$. The three-vertex paths along which a single outer tile receives curvature are pairwise disjoint. An outer tile with $m$ boundary vertices therefore receives at most $\lfloor m/3\rfloor$ transfers. In the absence of 11-valent vertices, if $m=5$ the original curvature is at most $-3/20$ (and $\le-1/15$ after the transfers). For $6\le m\le13$, (2.5) bounds the adjusted curvature above by $(4-m)/6+1/(16-m)+m/36\le-1/15$. Since every outer tile receives at most four transfers, the total curvature is at most $-f_R/150+O(R)$, a contradiction.

\subsection*{5.2\quad Triangles outside the four families in Table~1}
Suppose the triangular prototile belongs to none of the four families in Table~1. There are no 3-valent vertices and no 4-valent full vertices. Corners have degree at most $11$ and subdivision vertices have degree at most $9$. At each 4-valent half-vertex let each of the three corner tiles transfer curvature $1/48$ to the straight-angle tile. Consider a tile whose boundary vertices all have degree at most $8$. If the tile is unsubdivided and has a 4-valent vertex, its only possible type is $(4,7,8)$, with adjusted curvature at most $1/56-1/48=-1/336$. If it has no 4-valent vertex, its curvature is at most $-1/120$. If it has $h\in\{1,2,3\}$ subdivision vertices, let $k$ be the number of its 4-valent subdivision vertices and $j$ the number of its 4-valent corners. Under the constraints $4\le q_i\le8$ and $\sum q_i=19+2h$, include the net gain $(3k-j)/48$ from transfers at 4-valent half-vertices and maximize the adjusted curvature in each case. The maxima are $-2/15,-23/84,-97/240$, respectively. It remains to exclude vertices of degrees $9,10,11$.

By Lemma~2.2, the tiling must have a 5-valent full vertex. Such a vertex has at most two angle labels, since multiplicities $(2,2,1)$ give an angle sum less than $2\pi$, while $(3,1,1)$ would force one angle to equal $\pi/2$.

\textbf{Excluding 10- and 11-valent vertices.} Such a vertex must be a full vertex. All its incident tiles are unsubdivided and match edge-to-edge along their radial edges. For a scalene prototile, a 4-valent far end must have type $[\alpha\beta\gamma]$. Indeed, the type $[3\beta]$ would give $\beta=\pi/3$, and a 5-valent full vertex would then give $(t-r)(\pi/3-\alpha)=\pi/3$. Together with $\alpha\le\pi/5$ this implies $t-r=2,\ \alpha=\pi/6$, making the prototile a right triangle, a contradiction. Thus two tiles matched along an edge with a 4-valent far end must have distinct angle labels at the center. At an 11-valent vertex all far ends are 4-valent. Pairing the three side lengths gives $r=s=t$, contradicting $q=11$. At a 10-valent vertex the far ends alternate between degrees four and five. Each of the five 4-valent far ends pairs two distinct central angle labels, so each label occurs at most five times. Matching the radial edges forces the three central angle multiplicities to have the same parity. Their sum is ten, so they are all even and must be a permutation of $(4,4,2)$. If $\theta$ denotes the angle of multiplicity two, the ten angles sum to $4\pi-2\theta>2\pi$, a contradiction. For an isosceles prototile with base angle $x$, the 5-valent full-vertex equation $(5-3j)x=(2-j)\pi$ leaves only $(\pi/5,2\pi/5,2\pi/5)$ as a triangle admitting a vertex of degree nine or more. Among degrees ten and eleven, only a 10-valent full vertex is possible. It has ten apex angles, and its far ends alternate between degrees four and five. At a 4-valent half-vertex, the tile contributing the remaining angle $\pi/5$ must have a leg on the line of the straight angle, immediately next to the base of an inner tile. The leg is longer than the base and must extend past the next 5-valent full vertex, a contradiction.

\textbf{Excluding 9-valent vertices.} A corner tile incident with a 9-valent center has only three possible configurations, $(9,4,6),(9,5,5),(9,4,4;4)$. If $(9,5,5)$ occurs, the radial neighbor cannot have a shorter side, since this would subdivide the original tile. Nor can it have a longer side, since the neighbor contributions to the opposite tile would then total at least $7+3+2+2>13$. Hence $(9,5,5)$ propagates around the entire star. If the 9-valent center is a half-vertex, the straight-angle tile must have type $(4,4,4;9)$, and the 5-valent ends of the chain of angles cannot match the 4-valent endpoints of the edge carrying the straight angle. Now suppose the center is a full vertex. In the isosceles case it contains eight apex angles and one base angle, giving $17$ leg ends, which cannot be paired. In the scalene case $r,s,t$ are all odd, forcing both the $\alpha\beta$ and $\beta\gamma$ pairs to occur at 5-valent vertices. A 5-valent full vertex cannot contain $\alpha\beta$, since $\alpha+4\beta<2\pi$. Hence $\alpha\beta$ occurs at a 5-valent half-vertex whose other two angles sum to $\gamma$. At the center, removing one occurrence of each angle and halving the remaining multiplicities leaves three angles with sum $\pi/2$. Together these relations force $\gamma=2\beta$ and $\beta\in\{5\pi/18,3\pi/10\}$. Neither value permits a 5-valent full vertex containing $\beta\gamma$, which would require $2\pi/\beta\in\mathbb{Z}$. This excludes $(9,5,5)$.

At least one tile incident with a 9-valent full vertex must be subdivided, since otherwise the nine far ends would have to alternate between degrees four and six. After the transfer of $1/48$ at 4-valent half-vertices, the curvatures of $(9,4,6),(9,4,4;4),(4,4,4;9)$ are $1/144,-17/144,-29/144$, respectively. Thus the total curvature of the star of a 9-valent full vertex is at most $-1/16$, and that of a 9-valent half-vertex is at most $-21/144$. The stars of distinct 9-valent vertices are disjoint because no tile can contain two such vertices. Combining these estimates with the bound $-1/336$ outside the stars gives $\sum\kappa\le-f_R/336+O(R)$, a contradiction.

\subsection*{5.3\quad Zero-balance neighborhoods and exceptional angle ratios in the four families}

Outside the 35 exceptional prototiles of Table~2, discarding $O(R)$ exceptional tiles leaves only zero-balance neighborhoods to consider. The parity conclusion of Lemma~2.3 already shows that the families $\mathrm{A}$ and $\mathrm{B}$ cannot have $N=13$ in this range. We also treat the two isosceles endpoints below. At $\mathrm{R}_{\pi/4}$ and $\mathrm{C}_{\pi/6}$ the angle-sum equations are $r+s+2t=4h_v$ and $r+s+4t=6h_v$, respectively. Thus the total multiplicity $r+s$ of the two acute angles is even at both endpoints. Set $j=(r+s)/2$ and use $(j,j,t)$ at these endpoints to record $2j$ equal acute angles and $t$ right or obtuse angles. The degree classification below then applies case by case without having to specify the multiplicities of the two acute-angle labels separately.

\textbf{Zero-balance neighborhoods in the right-triangle family $\mathrm{R}$ (including $\mathrm{R}_{\pi/4}$).} The zero-balance vertices are the full vertices $(j,j,4-j)$ and the half-vertices $(j,j,2-j)$. The only unsubdivided tiles of positive curvature are $(3,8,8)$ (curvature $1/12$) and $(4,7,8)$ (curvature $1/56$). Every subdivided tile has curvature at most $-1/8$, with one exception. In that case the right-angle corner and the unique subdivision vertex are both 3-valent, and the two acute corners have degrees seven and eight (curvature $-11/168$). At the 3-valent right-angle corner of $(3,8,8)$, the other tile with a right angle there matches along an entire leg. If this tile is unsubdivided, the hypotenuse of the straight-angle tile must cover $2a$ or $2b$. The former is possible only for $\mathrm{R}_{\pi/6}$, and the latter violates the triangle inequality. If the other tile has the exceptional curvature $-11/168$, its unique subdivision vertex must lie on side $b$ and the two tiles must match along the whole of side $a$. The edge carrying the straight angle would then be longer than $b$ despite having a right angle at its endpoint, a contradiction. Hence this neighbor has curvature at most $-1/8$ and after receiving $1/12$ once it still has curvature at most $-1/24$. At the 7-valent full vertex of $(4,7,8)$, there must be $j\ge1$ incident subdivided tiles, since otherwise all the far ends would be 6-valent. If $j=1$, the far ends of the other six tiles alternate between degrees four and eight. The two far ends of the subdivided tile thus both have degree four or both have degree eight. This excludes the exceptional type of curvature $-11/168$ and tiles with two 7-valent corners. The tile receives at most $6/56$ and its curvature remains $\le-1/56$. If $j\ge2$, each subdivided tile receives at most $(7-j)/(56j)\le5/112$. The resulting curvature is at most $-11/168+5/112=-1/48$ for a recipient with one 7-valent corner and at most $-11/84+10/112=-1/24$ for a recipient with two. Neither kind is among the tiles that receive curvature from $(3,8,8)$. The total curvature is therefore at most $-f_R/840+O(R)$. At the isosceles endpoint $\mathrm{R}_{\pi/4}$ the exceptional type of curvature $-11/168$ cannot occur because $\sqrt2<2$, and the same argument applies.

\textbf{Zero-balance neighborhoods in the obtuse-triangle family $\mathrm{C}$ (including $\mathrm{C}_{\pi/6}$).} The six zero-balance types are the full vertices $(6,6,0),(4,4,1),(2,2,2),(0,0,3)$ and the half-vertices $(3,3,0),(1,1,1)$. Every tile incident with a 12-valent vertex is unsubdivided. Its other two corners are a 4-valent half-vertex $x$ and a 3-valent full vertex $w$, of types $X$ and $D$, respectively. In the scalene case, two central $\alpha$-tiles match along the whole of side $b$, leaving at their common endpoint $w$ two sides of length $a$. Matching the third tile, which contributes a $\gamma$ angle, along its side $a$ forces the far end $x$ to have two copies of $\beta$, a contradiction. In the isosceles case $\mathrm{C}_{\pi/6}$, both legs of the third tile match, but its base of length $\sqrt3$ cannot supply the remaining contribution $8$, again a contradiction. If an unsubdivided tile passed through a vertex of type $D$, its two acute corners would have degrees seven and nine. Continuing along the $a/b$ and $c$ edges on either side of the 9-valent vertex forces all nine central angles to be acute, contradicting $(4,4,1)$. Hence at every vertex of type $D$ all three incident tiles are subdivided. The only remaining unsubdivided tiles are $(4,6,9)$ (curvature $1/36$) and $(6,6,7)$ (curvature $-1/42$), while every subdivided tile has curvature at most $-11/84$. Denote the numbers of vertices of type $D$, of 9-valent full vertices, and of 7-valent half-vertices by $d,n_9,p$, respectively. Subtracting twice the total number of obtuse angles from the total number of acute angles gives $d=n_9+p+O(R)$. Thus the number of subdivided tiles satisfies $H\ge3d-O(R)$, and the number of positive-curvature tiles of type $(4,6,9)$ satisfies $L\le9n_9+O(R)\le3H+O(R)$. Denote the number of unsubdivided tiles of type $(6,6,7)$ by $M$. Then $\sum\kappa\le L/36-11H/84-M/42+O(R)\le-f_R/84+O(R)$, a contradiction.

\textbf{The twenty-seven remaining prototiles with fixed rational angles.} From the $35$ exceptional prototiles in Table~2, remove the two cases $\mathrm{R}_{\pi/4},\mathrm{C}_{\pi/6}$ already settled, the five cases excluded in Section~4.2 for every odd $N$ ($\mathrm{A}_{\pi/11},\mathrm{B}_{\pi/13},\mathrm{B}_{\pi/9},\mathrm{B}_{3\pi/19},\mathrm{B}_{5\pi/27}$), and $\mathrm{A}_{\pi/5}=\mathrm{B}_{\pi/5}$, which admits only even degrees. This leaves $27$ rational-angle triangles. We applied the two-endpoint local compatibility test of Lemma~2.6 to each of them using exact arithmetic, with the additional restriction on orientation classes from Lemma~2.5 for right triangles. Table~5 lists the results for all $27$ cases together with the $5$ remaining right-triangle cases from Sections~3 and~4. In every case, after finitely many rounds the candidate set is empty or the curvatures of all remaining configurations have a common strictly negative upper bound. For example, with $N=13$ the prototile $\mathrm{A}_{\pi/8}$ is reduced in $8$ rounds to just $4$ configurations. The maximum curvature is attained by $(6,6,7)$ and equals $-1/2+1/6+1/6+1/7=-1/42$. This proves Proposition~5.1.$\ \square$

\begin{paperTable}
\paperTableCaption{Table 5}{Results of the two-endpoint local compatibility test for triangles with fixed rational angles ($N$ is listed only when it differs from the default $N=13$; a dash denotes an empty candidate set)}
\setlength{\tabcolsep}{2.2bp}
\begin{tabular}{@{}lrrrr@{\hspace{8bp}}lrrrr@{}}
\hline\noalign{\vskip 2bp}
\paperTableHead{Prototile $(N)$} & \paperTableHead{\shortstack{Initial\\configurations}} & \paperTableHead{Rounds} & \paperTableHead{Remaining} & \paperTableHead{\shortstack{Maximum\\curvature}} & \paperTableHead{Prototile $(N)$} & \paperTableHead{\shortstack{Initial\\configurations}} & \paperTableHead{Rounds} & \paperTableHead{Remaining} & \paperTableHead{\shortstack{Maximum\\curvature}}\\\noalign{\vskip 2bp}
\hline
$\mathrm{C}_{\pi/12}$ & $27\,578$ & $6$ & $0$ & — & $\mathrm{R}_{\pi/10}$ & $86\,938$ & $6$ & $0$ & —\\
$\mathrm{A}_{\pi/14}$ & $15\,133$ & $5$ & $146$ & $-5/36$ & $\mathrm{R}_{\pi/8}$ & $119\,593$ & $11$ & $0$ & —\\
$\mathrm{A}_{\pi/8}$ & $75\,880$ & $8$ & $4$ & $-1/42$ & $\mathrm{R}_{\pi/6}$ & $137\,754$ & $9$ & $0$ & —\\
$\mathrm{A}_{2\pi/13}$ & $11\,509$ & $3$ & $0$ & — & $\mathrm{R}_{\pi/5}$ & $0$ & $0$ & $0$ & —\\
$\mathrm{B}_{\pi/15}$ & $611$ & $1$ & $191$ & $-5/36$ & $\mathrm{R}_{3\pi/14}$ & $0$ & $0$ & $0$ & —\\
$\mathrm{B}_{\pi/11}$ & $17\,109$ & $7$ & $16$ & $-5/36$ & $\mathrm{B}_{2\pi/11},\,\mathrm{B}_{\pi/8}$ & $0,\,0$ & $0,\,0$ & $0,\,0$ & —\\
$\mathrm{B}_{\pi/7}$ & $104\,091$ & $5$ & $0$ & — & $\mathrm{B}_{3\pi/17},\,\mathrm{A}_{\pi/6}$ & $0,\,0$ & $0,\,0$ & $0,\,0$ & —\\
$\mathrm{B}_{\pi/6}$ & $8\,575$ & $3$ & $7$ & $-1/42$ & $\mathrm{C}_{\pi/21},\,\mathrm{C}_{\pi/15}$ & $10\,956,\,16\,167$ & $5,\,5$ & $0,\,0$ & —\\
$\mathrm{C}_{\pi/9}$ & $54\,040$ & $7$ & $0$ & — & $\mathrm{C}_{\pi/8},\,\mathrm{C}_{\pi/18}$ & $9\,849,\,9\,895$ & $4,\,4$ & $0,\,0$ & —\\
$\mathrm{C}_{2\pi/15}$ & $10\,800$ & $4$ & $0$ & — & $\mathrm{C}_{4\pi/27},\,\mathrm{C}_{5\pi/33}$ & $3\,901,\,3\,901$ & $4,\,4$ & $0,\,0$ & —\\
$\mathrm{R}_{\pi/10}\,( 15 )$ & $166\,441$ & $4$ & $0$ & — & $\mathrm{C}_{\pi/7},\,\mathrm{C}_{2\pi/21}$ & $3\,901,\,10\,164$ & $4,\,4$ & $0,\,0$ & —\\
$\mathrm{R}_{\pi/8}\,( 15 )$ & $168\,385$ & $3$ & $0$ & — & $\mathrm{R}_{\pi/10}\,( 17 )$ & $247\,238$ & $3$ & $0$ & —\\
$\mathrm{R}_{\pi/6}\,( 15 )$ & $20$ & $2$ & $0$ & — & $\mathrm{R}_{\pi/8}\,( 17 )$ & $47\,272$ & $2$ & $0$ & —\\
\hline
\end{tabular}
\end{paperTable}

\pdfbookmark[1]{6 Prototile reduction for eleven neighbors}{chapter-6}
\section*{6\quad Prototile reduction for eleven neighbors}
Suppose that the common neighbor number is $N=11$. Since pentagonal and hexagonal prototiles satisfy $N\le8$ [14], it remains to exclude convex quadrilateral prototiles and to reduce the triangular case to the two similarity classes of right triangles whose smallest angles are $\pi/6$ and $\pi/8$.
\subsection*{6.1\quad Exclusion of convex quadrilateral prototiles}
\statement{Proposition 6.1}{There is no convex quadrilateral monohedral tiling of the plane with common neighbor number $11$.}
\noindent\textit{Proof.}\ By (2.1), the four corner degrees of an unsubdivided quadrilateral tile sum to $19$. Only $(3,3,3,10)$ and $(3,3,4,9)$ have positive curvature ($1/10$ and $1/36$, respectively). Every other unsubdivided tile has curvature at most $-1/120$. A subdivided tile has $m(T)\ge5$, so (2.5) bounds its curvature by $-1/18$. If it has no vertex of degree nine or ten and exactly one subdivision vertex, the sum of the reciprocals of the degrees is maximized at $(3,3,3,4,8)$, giving $\kappa\le-1/8$. With at least two subdivision vertices, (2.5) gives $\kappa\le-5/24$. Every 10-valent vertex is a full vertex, and all its incident tiles are unsubdivided.
\par\textbf{Step 1. Positive lower bounds for the frequencies of 3- and 9-valent vertices.} Let $p,h,z$ be the limiting frequencies of 3-valent full vertices, 3-valent half-vertices, and 10-valent full vertices, respectively, normalized by the tile count along a common sequence of disks. Counting tile corners, summing the non-straight angles, and counting neighbor contributions in a disk give
\[
\sum_v(q-\varepsilon)=4f_R+O(R),\qquad
\sum_v(2-\varepsilon)=2f_R+O(R),\qquad
\sum_v q(q-2)=11f_R+O(R).
\]
To make the contribution of each full vertex of degree four through nine nonnegative and confine the negative contributions to full vertices of degrees three and ten, take the quadratic expression $(9-q)(q-4)+7\varepsilon=-q(q-2)+11(q-\varepsilon)-18(2-\varepsilon)$. Its sum over the disk is $-3f_R+O(R)$. It is negative only at 3- and 10-valent full vertices, where it equals $-6$, and has value $+1$ at 3-valent half-vertices. Each tile incident with a 10-valent vertex has three 3-valent corners. Each 3-valent
full vertex supplies $3$ such corners and each 3-valent half-vertex supplies $2$. Hence
\begin{equation}
3\le6p-h+6z,\qquad 30z\le3p+2h,\tag{6.1}
\end{equation}
Eliminating $h$ and $z$ gives the following lower bound for the frequency of 3-valent full vertices:
\begin{equation}
p\ge\frac{5}{11}.\tag{6.2}
\end{equation}
We next show that 9-valent vertices must also occur with positive frequency. This avoids a lengthy separate analysis of the case in which all high-degree vertices are 10-valent. At each 10-valent full vertex, the ten unsubdivided inner tiles form a double ring with the outer tiles [14] (see Figure 7(b)). Each outer tile covers two outer edges belonging to consecutive inner tiles and therefore contains three consecutive 3-valent vertices. If an outer tile were unsubdivided, its fourth corner would be another 10-valent vertex. Continuing along the outer edges would force all the outer tiles to share that vertex. The two rings would then be glued along their common closed boundary to form a sphere, contrary to the Jordan curve theorem. Thus every outer tile is subdivided. Transfer the curvature $1/10$ of each tile of the inner ring to the corresponding outer tile. Since the three tiles incident with each 3-valent vertex are fixed, the three-vertex paths along which a given outer tile receives transfers are pairwise disjoint. An outer tile with $m$ boundary vertices therefore receives at most $\lfloor m/3\rfloor$ transfers, and hence at most $3$. After the transfer the tiles incident with a 10-valent vertex have curvature $0$. Tiles with no 9- or 10-valent vertex retain the upper curvature bound $-1/120$, by the preceding degree sequences for $m=4,5$ and by adding $m/30$ to the right-hand side of (2.5) for $m\ge6$. A subdivided tile with a 9-valent vertex necessarily has degree sequence $(3,3,3,3,9)$, with a unique subdivision vertex and initial curvature $-1/18$. It receives $1/10$ at most once, leaving curvature at most $2/45$. An unsubdivided tile with a 9-valent vertex has curvature at most $1/36$. Since each receiving tile takes the curvature of at most three tiles incident with a 10-valent vertex, at least $f_R/4-O(R)$ tiles in the disk have no 10-valent vertex. Let $F_9$ be the number of tiles with a 9-valent vertex. Equation (2.4) gives $-(f_R/4-F_9)/120+2F_9/45\ge-O(R)$, so
$F_9\ge 3f_R/76-O(R)$. Thus the limiting frequency of 9-valent vertices is at least $1/228$.
\par\textbf{Step 2. Angle types at 3-valent full vertices and the angle spectra.} The three angles at a 3-valent full vertex cannot come from three distinct positions, since their sum would then be less than the sum $2\pi$ of the four interior angles. If there were only one angle type and all three angles came from the same position, we would have $p\le1/3$, contrary to (6.2). Suppose there is only one type using two angle positions. For this argument denote the repeated angle by $\alpha$ and the other angle by $\beta$. Then $2\alpha+\beta=2\pi$ and $p\le1/2$. If $z=0$, (6.1) forces $p=1/2$ and $h=0$, and $(9-q)(q-4)+7\varepsilon$ is positive at only $o(f_R)$ vertices. Thus all but $o(f_R)$ tiles are unsubdivided and have four corner degrees drawn from $3,4,9$. These degrees sum to $19$, so the degree sequence is $(3,3,4,9)$. These tiles require at least $2f_R-o(f_R)$ genuine corners at 3-valent vertices, whereas the 3-valent full vertices and half-vertices together supply only $(3p+2h+o(1))f_R=(3/2+o(1))f_R$. If $z>0$, all three noncentral corners of each tile incident with a 10-valent vertex are 3-valent. At least one comes from the two positions other than $\alpha,\beta$. These two angles sum to $\alpha<\pi$. If neither is a right angle, each 3-valent half-vertex can supply at most one of them, so $h\ge10z$, contradicting $3\le6p-h+6z\le3-4z$. If one is a right angle, write $\delta=\alpha-\pi/2$ for the other. If $\delta$ occurs at a 3-valent half-vertex, the supplementary-angle condition gives $\alpha=3\pi/4$, and the smallest angle $\pi/4$ already precludes a 9-valent vertex. Otherwise none of the three noncentral corners of a tile incident with a 10-valent vertex can supply $\delta$. Each such tile must supply $\delta$ at the center, so $10\delta=2\pi$. The resulting spectrum $(\pi/5,\pi/2,3\pi/5,7\pi/10)$ also precludes a 9-valent vertex. Thus two distinct angle-multiplicity vectors $u,v$ occur at 3-valent full vertices. An edge-to-edge quadrilateral tiling can have only $8,9,10$ as its common neighbor number [2], so a half-vertex exists as well. Let $w$ be its vector of genuine-angle multiplicities. The vector $\theta$ of the four angles satisfies
\begin{equation}
(\mathbf 1;u;v;w)\theta=\pi(2,2,2,1)^\top,\qquad 0<\theta_i<\pi,\qquad |u|=|v|=3,\ 2\le|w|\le8.\tag{6.3}
\end{equation}
If the first three rows were linearly dependent, we could write $v=au+b\mathbf 1$. The right-hand side and the row sums would give $a+b=1$ and $3a+4b=3$, implying $v=u$, a contradiction. An exact rational-arithmetic program checks the determinants for all $\binom{16}{2}\cdot490=58\,800$ triples $(u,v,w)$. Each of the $5\,820$ singular systems has a nonzero determinant after replacing at least one column by the right-hand side, so all are inconsistent. Retaining the solutions with $0<\theta_i<\pi$, sorting the angles, and removing duplicates gives $73$ rational angle spectra. For each spectrum, the program iteratively checks the neighbor budget (2.1) and requires support for a 9-valent vertex and a half-vertex. This leaves $26$ spectra. Among these $26$ spectra, the angle equation for a 9-valent half-vertex has only the four solutions in Table 6. All four violate the budget (2.1), so every 9-valent vertex is full. We then balance the incidences between tiles and vertices at each corner position and subdivision vertex, imposing $p\ge5/11$ and a 9-valent vertex frequency $\ge1/228$. Integer dual weights obtained by linear programming exclude the four spectra $\frac{\pi}{11}(1,6,7,8)$, $\frac{\pi}{10}(1,6,6,7)$, $\frac{\pi}{13}(2,5,7,12)$, and $\frac{\pi}{9}(2,3,5,8)$ by direct verification in exact integer arithmetic. The remaining $22$ spectra give $65$ cyclic angle orders up to rotation and reflection.
\begin{paperTable}
\paperTableCaption{Table 6}{All 9-valent half-vertex types excluded by the local quadrilateral budget}
\begin{tabular}{@{}cccc@{}}
\hline\noalign{\vskip 2bp}
\paperTableHead{\shortstack{Angle spectrum\\(in units of $\pi$)}} & \paperTableHead{\shortstack{Genuine-angle\\multiplicities}} & \paperTableHead{\shortstack{Angle spectrum\\(in units of $\pi$)}} & \paperTableHead{\shortstack{Genuine-angle\\multiplicities}}\\\noalign{\vskip 2bp}
\hline
$(1/21,4/7,2/3,5/7)$ & $(7,0,1,0)$ & $(1/15,8/15,2/3,11/15)$ & $(7,1,0,0)$\\
$(1/15,3/10,2/3,29/30)$ & $(6,2,0,0)$ & $(1/8,1/2,5/8,3/4)$ & $(8,0,0,0)$\\
\hline
\end{tabular}
\end{paperTable}
A 9-valent full vertex together with its nine incident tiles is called a \textbf{star}. Each tile in the star is either an unsubdivided tile of type $Q^+=(3,3,4,9)$ (curvature $1/36$) or a tile of type $Q^-$ with one 3-valent subdivision vertex (corner degrees $3,3,3,9$, one additional 3-valent subdivision vertex, curvature $-1/18$). No tile can contain two 9-valent vertices, so distinct stars have no tiles in common. If a star contains $k$ tiles of type $Q^-$, its total curvature is $\frac14-\frac{k}{12}$. Thus for $k\ge4$ its curvature is strictly negative, at most $-1/12$.
Fix a cyclic angle order and normalize the perimeter to $1$. The closure equation for the unit vectors in the side directions expresses the first three side lengths as affine functions of the fourth. A rational interval-arithmetic program recursively tests over the admissible parameter interval whether a 9-valent star can close and, in the absence of 10-valent vertices, contain at most $3$ tiles of type $Q^-$. The program uses at most four levels of bisection and rational upper and lower bounds, retaining equality cases whenever an interval contains zero. Of the $65$ cyclic angle orders, $57$ are excluded directly. Only eight orders remain, from the three spectra in Table 7.
In the table, $\alpha,\beta,\gamma,\delta$ denote the four angle positions in nondecreasing order of angle size. Equal angles retain distinct labels. The corresponding corners are $p_{\alpha},p_{\beta},p_{\gamma},p_{\delta}$. The subscripts of an edge specify its endpoints, as in $e_{\alpha\gamma}=p_{\alpha}p_{\gamma}$. Edges are unoriented, so $e_{\alpha\gamma}=e_{\gamma\alpha}$. In equations an edge name also denotes its length. Set $\rho=\sqrt3$ and $\varphi=(1+\sqrt5)/2$, normalize the second side to length $1$, and denote the length of the third by $t>0$.

\begin{paperTable}
\paperTableCaption{Table 7}{The eight remaining cyclic angle orders for quadrilaterals with eleven neighbors and their parametrized side lengths}
\setlength{\tabcolsep}{3bp}
\begin{tabular}{@{}ccc@{\hspace{8bp}}ccc@{}}

\hline\noalign{\vskip 2bp}
\paperTableHead{\shortstack{Angle spectrum\\(in units of $\pi$)}} & \paperTableHead{Order} & \paperTableHead{\shortstack{Four side lengths\\in boundary order}} & \paperTableHead{\shortstack{Angle spectrum\\(in units of $\pi$)}} & \paperTableHead{Order} & \paperTableHead{\shortstack{Four side lengths\\in boundary order}}\\
\noalign{\vskip 2bp}
\hline
$(1/6,1/2,2/3,2/3)$&$(\alpha,\beta,\gamma,\delta)$&$\rho(1+t),1,t,t+2$&$(1/5,2/5,3/5,4/5)$&$(\alpha,\gamma,\beta,\delta)$&$1+t,1,t,\varphi$\\
$(1/6,1/2,2/3,2/3)$&$(\alpha,\gamma,\beta,\delta)$&$1+\rho t,1,t,\rho+t$&$(1/6,1/3,2/3,5/6)$&$(\alpha,\beta,\gamma,\delta)$&$2+t,1,t,\rho$\\
$(1/5,2/5,3/5,4/5)$&$(\alpha,\beta,\gamma,\delta)$&$t+\varphi,1,t,\varphi$&$(1/6,1/3,2/3,5/6)$&$(\alpha,\beta,\delta,\gamma)$&$2+\rho t,1,t,\rho+t$\\
$(1/5,2/5,3/5,4/5)$&$(\alpha,\beta,\delta,\gamma)$&$\varphi(1+t),1,t,\varphi+t$&$(1/6,1/3,2/3,5/6)$&$(\alpha,\gamma,\beta,\delta)$&$1+t,1,t,\rho$\\
\hline
\end{tabular}
\end{paperTable}

\textbf{Step 3. Direct exclusion of the eight cyclic angle orders.}

(1) Angle ratio $1:3:4:4$. A 3-valent full vertex contains only angles of size $2\pi/3$. A 3-valent half-vertex contains two right angles and one straight angle. The only possible 10-valent type is $\alpha^9\beta$, but the central $\beta$-tile cannot have a 3-valent vertex at position $\alpha$. Thus there is no 10-valent star. The 9-valent types are $\alpha^8\gamma$ and $\alpha^8\delta$, and the unique tile with central angle $2\pi/3$ is unsubdivided. In order $(\alpha,\beta,\gamma,\delta)$, its edge $e_{\gamma\delta}$ is shorter than either radial edge of a central $\alpha$-tile. Its far $2\pi/3$-corner would then be a 3-valent half-vertex, which is impossible. In order $(\alpha,\gamma,\beta,\delta)$, we may interchange $\gamma,\delta$ and apply the substitution $t\mapsto1/t$ to assume that the central angle of the unique tile is $\gamma$. The radial side lengths $x=1+\rho t$ and $\rho+t$ of a central $\alpha$-tile both exceed $e_{\beta\gamma}=1$, so $k\ge1$. At the far end of $e_{\beta\gamma}$, the tile supplying the supplementary right angle must cover a remainder longer than $t$ along the line of the straight angle. It must therefore use its unit side, giving $t\le1/\rho$. Hence $x\ne\rho+t$. All remaining radial edges must match in full. By parity, $e_{\beta\gamma}$ meets a side of length $x$, and the other four pairs of sides of length $\rho+t$ match in full. For $1\le k\le3$, at least $5-k$ matched pairs have both outer edges of length $e_{\beta\delta}=t$ intact. At a 3-valent outer end, both sides of an outer $\gamma$-tile extend beyond the outer edges, leaving two subdivision vertices. An outer $\delta$-tile has a subdivision vertex on $e_{\alpha\delta}$, and if its central angle were $\delta$ it would require $1/t\le1/\rho$, contrary to $t\le1/\rho$. A 4-valent outer end has type $\delta^2\alpha\beta$. A side of the outer $\alpha$-tile extends beyond the outer edge of length $t$, and its $\alpha$-corner is already at a 4-valent vertex. None of these receiving tiles contains a high-degree vertex. Transfer $1/20$ from each pair to its corresponding outer tile. A tile with one subdivision receives only at positions $\alpha,\delta$, hence at most $1/10<1/8$. A tile with more than one subdivision receives at most $3/20<5/24$. The source star is left with curvature at most $1/4-k/12-(5-k)/20=-k/30<0$.

(2) Angle ratio $1:2:3:4$. The 3-valent full-vertex types are $\beta\delta^2,\gamma^2\delta$, and the genuine-angle combinations at 3-valent half-vertices are $\alpha\delta,\beta\gamma$. The 9-valent type is $\alpha^8\beta$ and the 10-valent type is $\alpha^{10}$. In orders $(\alpha,\beta,\gamma,\delta)$ and $(\alpha,\beta,\delta,\gamma)$, each central tile has exactly one radial edge of maximum length. Matching two longest edges puts either two $\beta$ angles or the two angles $\alpha,\beta$ at their far end, which cannot be 3-valent. Hence there is no 10-valent star. In a 9-valent star only unmatched longest radial edges are subdivided, and the short edges remain intact. For order $(\alpha,\beta,\gamma,\delta)$, the unit edge of the central $\beta$-tile meets a longest edge of length $t+\varphi$. The $\beta$-tile that completes the angle at the far $\gamma$-end forces $t\le1$. The remaining $(9-k)/2$ pairs of matched edges of length $\varphi$ have far ends $\delta,\delta$ completed by outer $\beta$-tiles. When $t<1$, both sides of each such outer tile are subdivided.
When $t=1$, its edge $e_{\alpha\beta}$ has a subdivision vertex at distance $1$ from its corner $p_{\beta}$. If its corner $p_{\alpha}$ were the center of another star, the radial edge from $p_{\alpha}$ to this subdivision vertex would have length $\varphi$. Its end angle would be supplementary to the $\gamma$ angle of the inner tile and would therefore be $\beta$. However, the sides adjacent to $\beta$ have lengths $1,\varphi^2$. Thus the receiving tile has no high-degree $\alpha$-corner. Transferring $1/8$ per pair leaves the source star with curvature at most $1/4-k/12-(9-k)/16<0$. For order $(\alpha,\beta,\delta,\gamma)$, the unit side of the central $\beta$-tile meets an edge of length $\varphi(1+t)$. At the far $\delta$-end, both sides of the supplementary $\alpha$-tile exceed the outer edge of length $t$, and the tile must also cover a remainder of length $\varphi(1+t)-1$. Except when $t=\varphi$, it has two subdivision vertices. Transferring $1/6$ leaves the source star with nonpositive curvature and the receiving tile with strictly negative curvature. When $t=\varphi$, the second-longest sides cannot match, since the unit side of the outer $\delta$-tile could not cover the outer edge of length $t>1$. Thus all nine tiles are subdivided. For order $(\alpha,\gamma,\beta,\delta)$, set $x=1+t$. In a 10-valent star with $x\ne\varphi$, radial edges of each of the two lengths must match edges of the same length in full. At a $\gamma,\gamma$-end, the sides of lengths $\varphi,t$ of the outer $\delta$-tile must cover two unit edges, so $t\ge1$. At a $\delta,\delta$-end, the sides of lengths $1,t$ of the outer $\beta$-tile must cover two edges of length $t$, so $t\le1$. If $t=1$, then at a $\gamma,\gamma$-end the edge $e_{\beta\delta}$ of the outer tile matches the edge $e_{\beta\gamma}$ of the inner tile in full. At the endpoint the two $\beta$ angles sum to $4\pi/5$. Since this vertex is 3-valent, the third angle would have to be $6\pi/5$, which is impossible. It remains to consider $x=\varphi$, or equivalently $t=\varphi-1$. Here $t<1$ rules out $\gamma,\gamma$-ends. Since the two types of ends occur in equal numbers, every junction is of type $\gamma,\delta$. If the unit side of an outer $\gamma$-tile matched the inner edge $e_{\beta\gamma}$ in full, two $\beta$ angles would again meet. Its two sides must therefore extend beyond the outer edges of lengths $t,1$, leaving two subdivision vertices. The tile retains strictly negative curvature after receiving $1/10$. In a 9-valent star the edge $e_{\beta\gamma}=1$ of the central $\beta$-tile $T_0$ subdivides the adjacent $\alpha$-tile $T_1$. The supplementary $\beta$-tile in turn subdivides $T_0.e_{\alpha\gamma}$, so $T_0$ is of type $Q^-$, its $e_{\beta\delta}$ is intact, and all three far corners are 3-valent. Consider the edge $T_0.e_{\beta\delta}$. It is either unmatched, in which case it subdivides the other adjacent $\alpha$-tile $T_2$, or matched, in which case $t=\varphi$ and
$T_0.e_{\beta\delta}=T_2.e_{\alpha\delta}=\varphi$. In the matched case, at the far $\delta^2\beta$-end the outer $\beta$-tile $E$ must use $E.e_{\beta\delta}=\varphi$ to match $T_0.e_{\alpha\delta}$ in full and $E.e_{\beta\gamma}=1$ to subdivide $T_2.e_{\beta\delta}=\varphi$. In both cases $k\ge3$. If $k=3$, assign the zero-curvature star $S$ to a tile within bounded distance: the outer $\alpha$-tile $W_2$ at the far $\delta$-corner in the unmatched case, or the outer $\beta$-tile $E$ in the matched case. In the unmatched case, suppose $W_2$ belongs to a 9-valent star $S'$. Since its $\alpha$-corner is already 3-valent, it must be the central $\beta$-tile of $S'$. If $W_2.e_{\alpha\delta}=\varphi$ runs along the remainder of $T_2$ (of length $1$ or $\varphi-t<\varphi$), it creates a second subdivision vertex. If it matches $T_0.e_{\alpha\delta}=\varphi$ in full, the end corner of $T_2$ lies on $W_2.e_{\alpha\gamma}$. The supplementary tile must then supply $\alpha$ or a second $\beta$, although the supplementary tile in $S'$ supplies only $\beta$. Thus $W_2$ lies outside every star. In the matched case $t=\varphi$. Suppose $E$ belongs to another 9-valent star $S'$. Since $p_{\beta}(E)$ is already 3-valent, it is a central $\alpha$-tile of $S'$. Write $v'=p_{\alpha}(E)$ for the center of this star. The point $s_0=p_{\delta}(E)=p_{\alpha}(T_0)$ is a 3-valent half-vertex of type $[\alpha\delta]$, where $E.e_{\alpha\delta}=\varphi$ and $T_0.e_{\alpha\gamma}=\varphi^2$ form the line of the straight angle. Suppose that in $S'$ the radial edge immediately adjacent to $E.e_{\alpha\delta}$ ends first, at a point $s_1$ in the interior of $E.e_{\alpha\delta}$. The shorter edge could only be $e_{\beta\gamma}=1$ of the central $\beta$-tile, leaving a remainder $|s_1s_0|=\varphi-1$. The supplementary $\beta$-tile at $s_1$ has an edge of length $\ell\in\{1,\varphi\}$ along $s_1s_0$, which must extend beyond $s_0$. The supplementary $\beta$-tile issuing from $p_{\gamma}(T_0)$ along $T_0.e_{\alpha\gamma}$ likewise has an edge of length $\ell_0\in\{1,\varphi\}$. The two edges meet at
the unique subdivision vertex of $T_0.e_{\alpha\gamma}$, so $\ell+\ell_0=\varphi^2+(\varphi-1)=2\varphi$. Both edges must be $e_{\beta\delta}$. This places two angles $\delta=4\pi/5$ side by side on the same side of a straight line, although their sum exceeds $\pi$. Thus the tile $F$ supplying the straight angle at $s_0$ must extend along $E.e_{\alpha\delta}$ all the way to $v'$. It is the central $\alpha$-tile of $S'$ immediately adjacent to $E.e_{\alpha\delta}$, and its radial edge $F.e_{\alpha\gamma}=\varphi^2$ extends past $s_0$, its unique subdivision vertex. In $S'$ the central $\beta$-tile $T'_0$ and its two neighboring tiles $T'_1,T'_2$ already give three tiles of type $Q^-$. The subdivision vertex of $T'_1$ lies on the radial edge adjoining $T'_0.e_{\beta\gamma}$, and that of $T'_2$ lies on the radial edge adjoining $T'_0.e_{\beta\delta}$ or on the outer edge $e_{\beta\delta}$. The unique subdivision vertex of $F$, however, lies on its radial edge $F.e_{\alpha\gamma}$ immediately adjacent to the central $\alpha$-tile $E$. Thus $F\notin\{T'_0,T'_1,T'_2\}$. It follows that $S'$ contains at least four tiles of type $Q^-$ and has strictly negative curvature. The bounded curvature-transfer principle now gives a contradiction.

(3) Angle ratio $1:2:4:5$. The 3-valent full-vertex types are $\gamma^3,\beta\delta^2$, and the genuine-angle combinations at 3-valent half-vertices are $\alpha\delta,\beta\gamma$. The 4-valent full-vertex types are $\beta^2\gamma^2,\alpha^2\delta^2,\alpha\beta\gamma\delta$, and the genuine-angle combinations at 4-valent half-vertices are $\beta^3,\alpha^2\gamma$. The only possible central types are the 9-valent types $\alpha^6\beta^3,\alpha^8\gamma$ and the 10-valent type $\alpha^8\beta^2$. In both orders $(\alpha,\beta,\gamma,\delta),(\alpha,\beta,\delta,\gamma)$ the longest edge is $e_{\alpha\beta}$. The far end of a matched pair of longest edges cannot be 3-valent, so there is no 10-valent star. Consider order $(\alpha,\beta,\gamma,\delta)$. In a star of type $\alpha^6\beta^3$, if $t>1$ and the short radial edges match, the supplementary tile's unit edge cannot cover the outer edge of length $t$. Thus all nine tiles are subdivided. If $t<1$, the unit edge of at least one central $\beta$-tile falls short against an edge of length $2+t$. The supplementary $\beta$-tile has two subdivision vertices and retains strictly negative curvature after receiving $1/6$. If $t=1$, the far end of the second matched pair is 4-valent. The central $\beta$-tile is therefore unsubdivided, but then its longest edge must also match, producing a second 4-valent vertex, which is impossible. In a star of type $\alpha^8\gamma$, the unit edge of the central $\gamma$-tile falls short against $e_{\alpha\beta}$, but no side of the supplementary $\gamma$-tile reaches length $1+t$. This is a contradiction. In order $(\alpha,\beta,\delta,\gamma)$ put $u=2+\rho t,v=\rho+t$. For a star of type $\alpha^6\beta^3$, the unit edge of at least one central $\beta$-tile falls short against an edge of length $u$. When $t\ne1$, the supplementary $\alpha$-tile has two subdivision vertices and can receive $1/6$. When $t=1$, this tile lies outside every star. No two unit edges can match, so each of the three unit radial edges subdivides a tile. The source star then has curvature at most zero, and transferring $1/24$ to this outer tile leaves both with strictly negative curvature. For a star of type $\alpha^8\gamma$, if $t\ne1$ we likewise transfer $1/6$. If $t=1$, then $e_{\alpha\gamma}=v$ also falls short against an edge of length $u$, giving $k\ge3$ in the source star. Assign a zero-curvature star to the supplementary tile previously matched along the edge of length $v$. This tile lies either outside every star or in a star of type $\alpha^6\beta^3$ whose adjusted curvature is already negative.

It remains to treat order $(\alpha,\gamma,\beta,\delta)$. Set $x=1+t$. In a 10-valent star the unit edge $e_{\beta\gamma}$ of a central $\beta$-tile must match an edge of the same type. Even if $t=1$, a match between different edge types would put $\gamma,\delta$ at the same 3-valent far end, which is impossible. But at a $\gamma,\gamma$-end the outer $\gamma$-tile has a unit edge, so it cannot cover both outer edges of length $x$. Thus there is no 10-valent star. Consider a 9-valent star of type $\alpha^6\beta^3$. Suppose that two edges $e_{\beta\gamma}$ match. If their $\gamma,\gamma$-end were 4-valent, the remaining two angles would both be $\beta$. Their adjacent sides of lengths $1,t$ would be too short to cover $e_{\alpha\gamma}=x$ of an unsubdivided inner tile. Thus the end is 3-valent, and the unit edge of the outer $\gamma$-tile subdivides an edge $e_{\alpha\gamma}$. If two edges $e_{\beta\delta}$ match and their far end is 3-valent, the unit edge of the outer $\beta$-tile subdivides an edge $e_{\alpha\delta}=\rho$. When $t=1$, a mixed match between $e_{\beta\gamma}$ and $e_{\beta\delta}$ would give $\gamma+\delta=3\pi/2$ at the far end. Only the two angles $\alpha,\beta$ could supply the remaining $\pi/2$. Thus the far end would be 4-valent and both inner tiles unsubdivided. But the outer $\beta$-tile would have to cover $e_{\alpha\gamma}=2$ or $e_{\alpha\delta}=\rho$ with a unit edge, which is impossible.
\par If $t\ne\rho$, the radial side-length sets $\{1,t\}$ and $\{x,\rho\}$ of central $\beta$- and $\alpha$-tiles, respectively, are disjoint. If the three central $\beta$-tiles form at least two runs, their run ends already give at least four radial mismatches. If the three are consecutive, the ends of their run give two mismatches. Consider the two joins within the run. Each unmatched join contributes one radial subdivision vertex. Each $e_{\beta\gamma}/e_{\beta\gamma}$ match and each $e_{\beta\delta}/e_{\beta\delta}$ match with a 3-valent end contributes one nonradial subdivision vertex. If the far end of an $e_{\beta\delta}/e_{\beta\delta}$ match were 4-valent, the $\beta$-tile at the end of the run participating in the match would be unsubdivided. But its unit edge $e_{\beta\gamma}$ falls short against the neighboring $\alpha$-tile, and both sides of the outer $\beta$-tile completing the angle at $\gamma$ are shorter than $e_{\alpha\gamma}=x$. The tile at the end of the run would therefore be subdivided, a contradiction. The nonradial subdivision vertices counted above lie on $e_{\alpha\gamma}$ or $e_{\alpha\delta}$ and are distinct from the radial ones. Each $Q^-$ tile has only one subdivision vertex, so $k\ge4$. If $t=\rho$ and no unit edges match, there are at least $3+3$ subdivisions. If a pair of unit edges matches, then $k\ge3$. A zero-curvature star can be assigned to the third tile at the matched end, which lies outside every star and has strictly negative curvature. Its $p_{\gamma}$ is a full vertex and its $p_{\alpha}$ is 4-valent, so this assignment does not overlap the $\alpha^8\gamma$ case below. In a star of type $\alpha^8\gamma$ the edge $e_{\beta\gamma}=1$ of the central $\gamma$-tile $T$ must end in the interior of a long radial edge of a neighboring central $\alpha$-tile. The outer supplementary $\gamma$-tile $W$ completes $[\beta\gamma]$ with its adjacent sides of lengths $1,x$. If $t<1$, the outer edge $T.e_{\beta\delta}=t$ and the remainder of the neighbor's radial edge
(of length $x-1=t$ or $\rho-1<1$) are both strictly shorter than $1$. In either orientation, both sides of $W$ extend beyond these segments, leaving two subdivision vertices. If $t>1$, we first show that $T.e_{\beta\delta}=t$ is intact. If the unit edge of $W$ subdivided $T.e_{\beta\delta}$, then $T$ would be of type $Q^-$, with no other subdivision vertex and all three far corners 3-valent. Its other radial edge $T.e_{\alpha\gamma}=1+t>2>\rho$ could neither be subdivided by an edge of length $\rho$ nor match a neighboring $e_{\alpha\gamma}=x$ in full, since the latter would put $\alpha+\gamma$ at a 3-valent far end. This contradiction rules out $e_{\beta\gamma}=1$ meeting an edge of length $x$: the unit edge of $W$ cannot subdivide $T.e_{\beta\delta}$, and if it lies along the remainder $x-1=t>1$ it creates a second subdivision vertex on the neighbor's radial edge. Thus $e_{\beta\gamma}=1$ must meet an edge of length $\rho$, and $W$ must use its long side $x=1+t$ to extend beyond $T.e_{\beta\delta}=t$ and its unit side to extend beyond the remainder $\rho-1<1$. For every $t\ne1$, therefore, $W$ has at least two subdivision vertices and retains strictly negative curvature after receiving $1/6$.

There remains the critical case of ratio $1:2:4:5$, order $(\alpha,\gamma,\beta,\delta)$, a star of type $\alpha^8\gamma$, and $t=1$ (with side lengths $x=2,\rho=\sqrt3$). There is no 10-valent star in this case. All nonnegative stars of type $\alpha^6\beta^3$ at these parameter values have already been excluded, so a tile outside the stars has curvature at most $-1/120$ (with one subdivision, $\le-1/8$, and with more than one, $\le-5/24$). Let $b=9-k$ be the number of $Q^+$ tiles in this $\alpha^8\gamma$ star. The unique central $\gamma$-tile has a unit radial edge, whereas the radial edges of the other eight tiles have lengths $2,\rho$ only. Hence $b\le8$. Call a join of two central $\alpha$-tiles an $XX$ pair if they match along $x=2$ and both supply $\gamma=2\pi/3$ at a 3-valent far end. Its outer $\gamma$-tile $G$ covers two unit inner edges with its sides of lengths $1,2$. Its unit side matches a whole edge and ends at a 4-valent vertex. At the other end there is a designated 3- or 4-valent subdivision vertex on its long side. The tile $G$ contains no 9-valent vertex, and its unique $\gamma$-corner determines the source star. Call a join of two tiles a $PP$ pair if they match along $\rho$ and both supply $\delta=5\pi/6$ at a 3-valent far end. The two unit sides of its outer $\beta$-tile end exactly at the two inner $\beta$-corners. Consider the end at which the outer tile supplies $\gamma$. Only if the corresponding inner tile is of type $Q^+$ and the opposite corner of that inner tile is 3-valent do we select the tile $K$ supplying the straight angle there. Following the intact unit edge to its other, 4-valent end shows that $K$ contains no 9-valent vertex. Each of its 3-valent subdivision vertices can be selected at most once.

For a star of type $\alpha^8\gamma$, let $d$ be the number of fully matched radial pairs with a 4-valent outer end, $u$ the number of $XX$ pairs, and $a$ the number of the $u$ corresponding outer tiles $G$ whose designated subdivision vertex is 4-valent. Each $Q^+$ tile has exactly one 4-valent vertex, and each 4-valent radial end accounts for two such tiles. Thus the number of 4-valent inner corners opposite the center is $b-2d$. Conversely, if the corner of an inner tile opposite the center is 4-valent, then the tile is unsubdivided and both far radial ends are 3-valent. It cannot be the central $\gamma$-tile, since a full match of its edge of length $x$
would put $\alpha,\gamma$ together at a 3-valent end. Hence it belongs to an $XX$ pair. Each $XX$ pair accounts for one 4-valent opposite corner at the end where the whole edge matches, and for another if the designated vertex is 4-valent. This gives the exact identity
\begin{equation}
b-2d=u+a,\qquad 0\le a\le u.\tag{6.4}
\end{equation}
We distribute the positive curvature according to $b$.
\begin{itemize}
\item $b=8$ (star curvature $1/6$). The unique $Q^-$ tile accounts for the short unit side meeting a longer side. The other eight pairs match in full. Let $v$ be the number of $PP$ pairs. Then $d+u+v=8$, and (6.4) gives $b-2d=2(u+v-4)$, an even number. If $u=0$, then $b-2d=0,v=4$, so at least three $PP$ pairs can each transfer $1/18$ to their $K$ tile. If $u=1$, then $a=1$, and we transfer $1/6$ to that $G$. If $u\ge2$, choose two tiles $G$ and transfer $1/12$ to each.
\item $b=7$ (star curvature $1/12$). By (6.4), $b-2d=7-2d$ is a positive odd integer. Hence $u\ge1$. Choose one $XX$ pair and transfer $1/12$ to its tile $G$.
\end{itemize}
We check how much curvature a tile can receive. Suppose $G$ has $r$ subdivision vertices. Keeping its known 4-valent corner and maximizing subject to the neighbor count gives $\kappa(G)\le-1/12-r/6+1/(9-r)$ for $1\le r\le6$ if the designated vertex is 3-valent, and $\kappa(G)\le-(r+1)/6+1/(8-r)$ for $1\le r\le5$ if it is 4-valent. The designated vertex cannot also be used
to select $K$: a 4-valent vertex fails the condition, whereas at a 3-valent vertex the unique $\beta$-tile leads back to the source star that selected $XX$ and did not select $K$. Each of the remaining at most $r-1$ subdivision vertices of $G$
can receive an additional $1/18$. Including at most $1/6$ for a 4-valent designated vertex or $1/12$ for a 3-valent one, the adjusted curvature of either kind of $G$ is at most $-1/42$. For a tile serving only as $K$,
the adjusted curvature is at most $-1/8+1/18=-5/72$ when $r=1$ and at most $-r/9+1/(10-r)\le-7/72$ when $r\ge2$. It remains to consider the zero-curvature stars with $b=6$, for which $k=3$. We first show that in each of the three tiles of type $Q^-$ the unique 3-valent subdivision vertex lies on a radial edge. Consider the tile $T_1$ with central angle $\alpha$ in Figure 8(a). Suppose it is of type $Q^-$ and its radial edges $e_{\alpha\gamma},e_{\alpha\delta}$ are both unsubdivided. Its longest edge $e_{\alpha\gamma}$ (of length $2$) must then match the adjacent central $\alpha$-tile in full to form an $XX$ pair. A match with the central $\gamma$-tile would give $\alpha+\gamma=5\pi/6$ at a 3-valent far end, which is impossible. The outer $\gamma$-tile $G$ of this $XX$ pair covers the entire nonradial unit edge $e_{\beta\gamma}$ with a side of length $1$ or $2$. The other radial edge $e_{\alpha\delta}$, of length $\sqrt3$, either matches in full at the 3-valent far end $p_{\delta}$ to form a $PP$ pair, or ends inside a neighboring radial edge of length $2$. In the first case the two unit edges of the outer $\beta$-tile cover the edges $e_{\beta\delta}$ of the two inner tiles. In the second case the third tile supplies $\alpha=\pi/6$ at $p_{\delta}$, and its adjacent side of length $2$ or $\sqrt3$ extends beyond the entire edge $e_{\beta\delta}$. Both nonradial edges of $T_1$ are thus unsubdivided, a contradiction. If the unique tile $T_2$ with central angle $\gamma$ in Figure 8(b) were of type $Q^-$ with no radial subdivision, its longest radial edge $e_{\alpha\gamma}$ would have to match in full, again placing the angles $\alpha,\gamma$ together at a 3-valent vertex.

All three tiles of type $Q^-$ therefore have their subdivision vertices on radial edges. After subtracting the mismatch caused by the short unit edge $e_{\beta\gamma}$ of $T_2$, two mismatches remain within the star, each between radial edges of lengths $2$ and $\sqrt3$. Choose one, as in Figure 8(c). Write $v$ for the center of the star. The edge $e_1=[v,w]$ of length $\sqrt3$ ends in the interior of the edge $e_2=[v,p_2]$ of length $2$. The point $w$ is a 3-valent half-vertex, where the outer tile $T_4$ supplies $\alpha=\pi/6$. Let $p_1$ be the other end of the unit edge $[w,p_1]$ of the inner tile $T_1$. The two adjacent sides of $T_4$ extend along $[w,p_1]$ and $[w,p_2]$, respectively. Their lengths $2,\sqrt3$ both exceed $|wp_1|=1$ and $|wp_2|=2-\sqrt3$. Thus $p_1,p_2$ are subdivision vertices of $T_4$. The tile $T_4$ has no 9-valent vertex and its curvature is at most $-5/24$. The location $w$ of its unique $\alpha$ angle and the remaining segment $[w,p_2]$ of the long side uniquely determine the star center $v$. Each tile $W$ outside the stars satisfies $m(W)\le11$, so it has at most $11-4=7$ subdivision vertices. It can serve at most once at each
3-valent subdivision vertex as $K$ (at most $7$ times). It can also be designated at most once at its unique $\gamma$-corner (as $G$) and once at its unique $\alpha$-corner (as the outer tile of a star with $b=6$),
for a total of at most $7+1+1=9$ assignments. Let $H,J$ denote the respective numbers of stars in the two ranges $b\ge6,b\le5$, and let $n_{\mathrm{out}}$ be the total number of tiles outside the stars. Then $H\le9n_{\mathrm{out}}+O(R)$ and $f_R=9H+9J+n_{\mathrm{out}}+O(R)$. It follows that $\sum\kappa\le-J/12-n_{\mathrm{out}}/120+O(R)\le-f_R/9840+O(R)$, a contradiction. This excludes all eight cyclic angle orders for quadrilaterals and proves Proposition 6.1.\hfill$\square$

\par\smallskip\noindent\begin{minipage}{\linewidth}
\noindent\makebox[\linewidth][c]{\sbox{\figbox}{%
\begin{tikzpicture}[color=paperEdge,x=1.03cm,y=1.03cm,font=\small,line join=round,
  tile/.style={draw=paperEdge,thick},
  corner/.style={inner sep=1.1pt,font=\small},
  guide/.style={thin,draw=black!65},
  subcap/.style={font=\small,inner sep=1pt}]
\begin{scope}
  \coordinate (aA) at (0,0);
  \coordinate (aC) at (2,0);
  \coordinate (aB) at (2.5,{sqrt(3)/2});
  \coordinate (aD) at (1.5,{sqrt(3)/2});
  \path[tile,fill=paperLight] (aA)--(aC)--(aB)--(aD)--cycle;
  \node at (1.51,.41) {$T_1$};
  \node[corner,below left] at (aA) {$p_{\alpha}$};
  \node[corner,below right] at (aC) {$p_{\gamma}$};
  \node[corner,above right] at (aB) {$p_{\beta}$};
  \node[corner,above left] at (aD) {$p_{\delta}$};
  \fill (aA) circle (1.5pt);
  \path (aA)--node[below] {$2$} (aC)
        (aC)--node[right] {$1$} (aB)
        (aB)--node[above] {$1$} (aD)
        (aD)--node[above left,inner sep=1pt] {$\sqrt3$} (aA);
  \node[subcap] at (1.25,-1.50) {(a) Central angle $\alpha$};
\end{scope}
\begin{scope}[xshift=4.15cm]
  \coordinate (bB) at (0,{sqrt(3)/2});
  \coordinate (bD) at (1,{sqrt(3)/2});
  \coordinate (bA) at (2.5,0);
  \coordinate (bC) at (.5,0);
  \path[tile,fill=paperLight] (bC)--(bB)--(bD)--(bA)--cycle;
  \node at (1.06,.41) {$T_2$};
  \node[corner,below left] at (bC) {$p_{\gamma}$};
  \node[corner,below right] at (bA) {$p_{\alpha}$};
  \node[corner,above left] at (bB) {$p_{\beta}$};
  \node[corner,above right] at (bD) {$p_{\delta}$};
  \fill (bC) circle (1.5pt);
  \path (bB)--node[left] {$1$} (bC)
        (bB)--node[above] {$1$} (bD)
        (bD)--node[above right,inner sep=1pt] {$\sqrt3$} (bA)
        (bC)--node[below] {$2$} (bA);
  \node[subcap] at (1.25,-1.50) {(b) Central angle $\gamma$};
\end{scope}
\begin{scope}[xshift=8.18cm]
  \coordinate (v) at (0,0);
  \coordinate (w) at ({sqrt(3)},0);
  \coordinate (pOne) at ({1.5*sqrt(3)},.5);
  \coordinate (pTwo) at (2,0);
  \coordinate (upperC) at ({sqrt(3)},1);
  \coordinate (lowerD) at (1.5,{-sqrt(3)/2});
  \coordinate (lowerB) at (2.5,{-sqrt(3)/2});
  \coordinate (outerC) at ({sqrt(3)+2},0);
  \coordinate (outerB) at ({sqrt(3)+2.5},{sqrt(3)/2});
  \coordinate (outerD) at ({sqrt(3)+1.5},{sqrt(3)/2});
  \path[tile,fill=paperLight] (v)--(upperC)--(pOne)--(w)--cycle;
  \path[tile,fill=paperDark] (v)--(pTwo)--(lowerB)--(lowerD)--cycle;
  \path[tile,fill=paperWarm] (w)--(outerC)--(outerB)--(outerD)--cycle;
  \node at (1.48,.56) {$T_1$};
  \node at (1.85,-.53) {$T_3$};
  \node at (3.25,.38) {$T_4$};
  \node[corner,left] at (v) {$v$};
  \node[corner] at (.82,.20) {$e_1$};
  \node[corner] at (.82,-.20) {$e_2$};
  \node[corner,above left=1pt] at (w) {$w$};
  \node[corner,above=2.5pt] at (pOne) {$p_1$};
  \node[corner,below right=0.5pt and 5pt] at (pTwo) {$p_2$};
  \draw[guide] ({sqrt(3)+1.23},{1.23/sqrt(3)})--(3.06,.98)
    node[corner,above=0.5pt] {$f_1=\sqrt3$};
  \node[corner,below] at (3.31,-.04) {$f_2=2$};
  \fill (v) circle (1.5pt) (w) circle (1.5pt);
  \fill[paperCut] (pOne) circle (2pt) (pTwo) circle (2pt);
  \node[subcap] at (2.13,-1.50) {\shortstack{(c) Radial mismatch:\\$2$ and $\sqrt3$}};
\end{scope}
\end{tikzpicture}%
}\ifdim\wd\figbox>\linewidth\sbox{\interbox}{\resizebox{\linewidth}{!}{\usebox{\figbox}}}\else\sbox{\interbox}{\usebox{\figbox}}\fi\ifdim\dimexpr\ht\interbox+\dp\interbox\relax>120bp\resizebox*{!}{120bp}{\usebox{\interbox}}\else\usebox{\interbox}\fi}\par\vspace{3bp}\captiontext{Figure 8\quad Local configurations of a 9-valent star with angle ratio \(1:2:4:5\).}
\end{minipage}\par\smallskip

\subsection*{6.2\quad Reduction of the angle spectra for triangular prototiles}
\statement{Proposition 6.2}{If a monohedral plane tiling by convex triangles has common neighbor number $11$, then its prototile is similar to the triangle with angles $(\pi/6,\pi/3,\pi/2)$ or $(\pi/8,3\pi/8,\pi/2)$.}

Substituting $N=11$ in (2.1) gives, for each triangular tile,
\[
q_\alpha(T)+q_\beta(T)+q_\gamma(T)+C_T=17.\tag{6.5}
\]
At a full vertex of degree three the only possibility is $3\gamma=2\pi$, and at a half-vertex of degree three it is $2\gamma+\pi=2\pi$. Thus at most one angle position of the prototile can occur at a vertex of degree three. By (6.5), a corner has degree at most 10 and a subdivision vertex has degree at most 8. If the prototile has neither a right angle nor a $2\pi/3$ angle, every vertex has degree at least four. The upper bounds for corners and subdivision vertices then drop to 9 and 7, respectively, and each tile has at most two subdivision vertices.

\textbf{Classification by the rank of the angle-incidence vectors.} Consider the angle-deviation vectors $w(\tau)\in\mathbb Z^3$ of Lemma 2.1 for types of positive limiting frequency $x_\tau>0$. Since $w(\tau)\cdot(\alpha,\beta,\gamma)=0$, their span over the rationals has dimension (rank) at most two. (1) In \textit{rank zero}, the only possible types are $(2,2,2;0)$ and $(1,1,1;1)$, both of even degree. This contradicts Lemma 2.1, since odd $N$ requires an odd-degree type of positive frequency. (2) In \textit{rank one}, let $u$ be a primitive integer vector on the line spanned by these vectors. Since $\sum x_\tau w(\tau)=0$, positive integer multiples of both $u$ and $-u$ occur with positive frequency. Each component of $w(\tau)$ is at least $-2$, so $|u_i|\le2$, and the identity $q-2=2h_v+\sum w_i$ forces $\sum u_i$ to be odd. Up to permuting the angle labels and reversing the sign, enumeration gives precisely the primitive vectors $(-2,0,1),(-1,1,1),(-1,2,2),(-2,1,2)$. They give the following four one-parameter families, allowing relabeling of the angle positions:
\[
\gamma=2\alpha,\qquad \gamma=\frac\pi2,\qquad \gamma=\frac{2\pi}3,\qquad 2\alpha=\beta+2\gamma.\tag{6.6}
\]

(3) In \textit{rank two}, the cross product of two linearly independent angle-deviation vectors $w(\tau)=(r,s,t)-h_v(1,1,1)$ determines the angle ratio. Outside the four families in (6.6), full vertices satisfy $4\le q\le9$ and half-vertices satisfy $4\le q\le7$. Enumerate the angle-deviation vectors of these vertex types and take the cross products of all linearly independent pairs. Retain only products whose three components are strictly of the same sign. Choose the sign to make the entries positive, divide out their greatest common divisor, sort them, and discard angle ratios satisfying (6.6). This gives $242$ discrete rational angle ratios. Table 8 gives the order in which we treat the cases of Proposition 6.2.

\begin{paperTable}
\paperTableCaption{Table 8}{Reduction of the cases in Proposition 6.2 (triangular prototiles with eleven neighbors)}
\begin{tabular}{@{}>{\raggedright\arraybackslash}p{.33\linewidth}>{\raggedright\arraybackslash}p{.39\linewidth}>{\raggedright\arraybackslash}p{.23\linewidth}@{}}

\hline\noalign{\vskip 2bp}
\paperTableHead{Case and parameters} & \paperTableHead{Reduction result} & \paperTableHead{Location}\\ 
\hline
Rank zero & Excluded. & Start of Section 6.2\\
Rank two, outside the four families & All 242 angle ratios are excluded. & Part 1, Table 9\\
Family (1)\quad $2\alpha=\beta+2\gamma$ & Excluded or reduced to other families. & Part 2 (1)\\
Family (2)\quad $\gamma=2\alpha$ & Excluded or reduced to other families. & Part 2 (2), Table 10\\
Family (3)\quad $\gamma=2\pi/3$ & All cases are excluded. & Part 2 (3), Table 10\\
Family (4)\quad $\gamma=\pi/2$ & Only \(\alpha=\pi/6\) and \(\alpha=\pi/8\) remain. & Part 2 (4), Table 10, Section 7\\ 
\hline
\end{tabular}
\end{paperTable}

To exclude acute prototiles, we first establish a radial edge-matching lemma.

\statement{Lemma 6.3 (Full vertices of degree five and radial edge matching for acute prototiles)}{Suppose that $N=11$ and the triangular prototile is acute. If its longest side satisfies $c<2a$, all full vertices have degree at most 7, and all half-vertices have degree 4, then the radial edges issuing from each full vertex of degree five match pairwise along their entire lengths. In particular, this excludes every scalene acute prototile satisfying these conditions, including every scalene acute triangle with $\alpha>\pi/4$.}

\noindent\textbf{Proof.} Call an endpoint of an original edge a \textbf{free end} of that edge if the opposite original edge continues past the endpoint along the same line. Each corner is a free end of at most one original edge of its tile. Suppose that an original edge contains $k\ge1$ subdivision vertices. Each of the $k-1$ segments between consecutive subdivision vertices, and the segment from each non-free endpoint to its nearest subdivision vertex, is a whole edge of an opposite tile. Since $c<2a$, there is room for at most one such whole edge. Hence the original edge must have at least $k$ free ends. By Lemma 2.2 the tiling has a full vertex $v$ of degree five. Suppose that a shorter radial edge $e_1=[v,w]$ issuing from $v$ ends in the interior of the opposite original edge $e_2=[v,p_1]$ (Figure 9). Then $w$ is a subdivision vertex of degree four. Write $T_1$ for the tile with the shorter edge and $T_2$ for the opposite tile. The edge $[v,w]$ of $T_1$ is unsubdivided but uses the only free end available at $w$. Let $q(z)$ be the degree of the third corner $z$, and let $k$ count the subdivision vertices on the other two edges. By (6.5), $q(z)=8-2k$. If $q(z)=6$, then $z$ is a full vertex and the other two edges require one free end, but none is available. If $q(z)=4$, they require two free ends, but $z$ can supply at most one. Both cases are impossible. Thus all radial edges match along their entire lengths. If the three sides have distinct lengths, the three angle multiplicities at the center of degree five have the same parity. They must therefore be a permutation of $(3,1,1)$, and the angle sum forces the repeated angle to be a right angle, contradicting acuteness.\hfill$\square$

\par\smallskip\noindent\begin{minipage}{\linewidth}
\noindent\makebox[\linewidth][c]{\sbox{\figbox}{%
\begin{tikzpicture}[color=paperEdge,x=.63cm,y=.63cm,font=\small,line join=round,
  tile/.style={draw=paperEdge,thick},corner/.style={inner sep=1.4pt}]
\pgfmathsetmacro{\upperx}{(4.2*4.2+5*5-3.3*3.3)/(2*4.2)}
\pgfmathsetmacro{\uppery}{sqrt(5*5-\upperx*\upperx)}
\pgfmathsetmacro{\lowerx}{(5*5+4.2*4.2-3.3*3.3)/(2*5)}
\pgfmathsetmacro{\lowery}{sqrt(4.2*4.2-\lowerx*\lowerx)}
\coordinate (v) at (0,0);
\coordinate (w) at (4.2,0);
\coordinate (z) at (\upperx,\uppery);
\coordinate (pOne) at (5,0);
\coordinate (pTwo) at (\lowerx,-\lowery);
\path[tile,fill=paperTeal] (v)--(pOne)--(pTwo)--cycle;
\path[tile,fill=paperWarm] (v)--(w)--(z)--cycle;
\node at (2.75,1.26) {$T_1$};
\node at (2.65,-1.13) {$T_2$};
\node[corner,above] at (1.57,0) {$e_1$};
\node[corner,below] at (1.57,0) {$e_2$};
\draw[thin] (4.50,0) arc[start angle=0,end angle=-180,radius=.189cm];
\node[corner,below] at (4.2,-.30) {$\pi$};
\node[corner,left] at (v) {$v$};
\node[corner,above right] at (w) {$w$};
\node[corner,above] at (z) {$z$};
\node[corner,right] at (pOne) {$p_1$};
\node[corner,below] at (pTwo) {$p_2$};
\fill (v) circle (1.4pt) (z) circle (1.4pt);
\fill[paperCut] (w) circle (1.9pt);
\end{tikzpicture}%
}\ifdim\wd\figbox>\linewidth\sbox{\interbox}{\resizebox{\linewidth}{!}{\usebox{\figbox}}}\else\sbox{\interbox}{\usebox{\figbox}}\fi\ifdim\dimexpr\ht\interbox+\dp\interbox\relax>106bp\resizebox*{!}{106bp}{\usebox{\interbox}}\else\usebox{\interbox}\fi}\par\vspace{3bp}\captiontext{Figure 9\quad Two radial edges at a full vertex $v$ of degree five for an acute prototile.}
\end{minipage}\par\smallskip%
\textbf{Part 1. Exclusion of the 242 discrete angle ratios outside the four families.} An exact-integer computation tests each of the 242 ratios against the local budget (6.5) and the two-dimensional zero-sum condition. For a scalene triangle, the local test requires the three angle multiplicities at a full vertex of degree eight or nine to have the same parity. For the zero-sum test, projection onto the first two coordinates is injective on the orthogonal complement $\theta^\perp$ of the angle vector $\theta=(\alpha,\beta,\gamma)$. A nonnegative representation with the fewest terms in two dimensions uses at most two vectors. Thus for each odd-degree column $u$ it suffices to test whether $u=0$ or $-u$ is a nonnegative combination of one or two other columns. Only six angle ratios survive: $1:4:9,2:3:7,2:3:8,4:5:6,5:7:8,7:8:10$.

\noindent\hspace{1em}\textbullet\quad $4:5:6$ and $7:8:10$. The smallest angle exceeds $\pi/4$, full vertices have degree at most seven, all half-vertices have degree four, and $c<2a$. Lemma 6.3 excludes both ratios.

$5:7:8$. In units of $\pi/20$, the full vertex types are $\gamma^5,\alpha\beta^5,\alpha^2\beta^2\gamma^2,\alpha^5\beta\gamma,\alpha^8$, and the true angles at a half-vertex form either $Q=\alpha\beta\gamma$ or $H=\alpha^4$. At an $\alpha^8$ vertex the budget forces every incident tile to be unsubdivided, with degrees four and five at its far $\beta$- and $\gamma$-corners, respectively. Matching the two longest edges repeats $\beta$ at the $Q$ end. Thus no vertex of degree eight occurs. Take a full vertex $v$ of degree five. Its type is $\gamma^5$. The five $a$-edges and the five $b$-edges cannot pair off separately. Thus the short $a$-edge of some tile $T$ meets a longer $b$-edge. Its far $\beta$-corner is of type $Q$, and the unsubdivided $a$-edge already uses the only free end there. If the $\alpha$-corner of $T$ is of type $H$, its unique subdivision vertex of type $H$ must lie on $c$. At the $H$-corner, $c$ runs along the line of the straight angle and $b$ is an interior radial edge. The adjacent $\alpha$-tile across $b$ matches that edge along its entire length, and the ends of the common edge are again of types $H,\gamma^5$, respectively. If such a tile is unsubdivided, its $\beta$-corner lies at a vertex of type $\alpha^5\beta\gamma$, so its partner along $c$ must supply $\beta$ at $H$. Consequently both tiles have a subdivision vertex of type $H$ and both $c$-edges bound the half-fan, but the angle between them is only $2\alpha=\pi/2$, a contradiction. The remaining budget allows only a corner of degree six and one subdivision vertex of type $Q$, or a corner of degree four and two subdivision vertices of type $Q$. Both violate the free-end count, excluding $5:7:8$.

\noindent\hspace{1em}\textbullet\quad $2:3:7,2:3:8,1:4:9$. For these three ratios the program applies the side-length compatibility test of Lemma 2.6 using rational arithmetic. Table 9 gives the numbers of configurations left after successive rounds. For $1:4:9$, the last remaining configuration supplies $\beta$ only at full vertices but requires $\beta$ at one of its own half-vertices, so it too is removed. All three lists are empty.

\begin{paperTable}
\paperTableCaption{Table 9}{Successive rounds of local compatibility screening for the three remaining triangle ratios outside the four families}
\begin{tabular}{@{}cc@{}}
\hline
\paperTableHead{Angle ratio outside the four families} & \paperTableHead{Surviving configurations by round}\\
\noalign{\vskip 2bp}
\hline
$2:3:7$ & $648\to196\to68\to14\to0$\\
$2:3:8$ & $236\to49\to12\to0$\\
$1:4:9$ & $174\to41\to24\to14\to1\to0$\\
\hline
\end{tabular}
\end{paperTable}

\textbf{Part 2. The four one-parameter families in (6.6).} The angle equations that hold for every parameter give the generic vertex types. Each extra vertex type determines at most one parameter. For a branch that retains configurations after local screening, record an incidence of a tile with the corresponding vertex type at each of its corners and subdivision vertices, and assign an integer weight to each incidence type. Suppose that the sum of the weights on each surviving tile type is at least $d>0$, while the total weight of each admissible full fan or half-fan is at most zero. Summing the incidences in a disk first by tiles and then by vertices gives $d f_R\le O(R)$. Only $O(R)$ incidences lie near the disk boundary. For fixed right triangles to which Lemma 2.5 is applied, we must also discard the exceptional vertices in the disk and their neighborhoods of a fixed number of tile layers. This still affects only $O(R)$ incidences. The weights are bounded, so the estimate contradicts the quadratic growth of $f_R$.

For $\alpha=\pi/10$, the original fan enumeration also assigns antisymmetric integer weights to $418$ ways in which the endpoints of a matched whole edge can meet the surrounding tiles. The two additional contributions from each interior edge cancel. The first row of Table 10 uses the eight generic types, the strict ordering $a<b<c$, the absence of whole-edge subdivision, (6.5), and local gluing conditions throughout the family. One contact can also be excluded directly. Suppose the right angle of a tile lies at $P_0=4\gamma$ and one of its acute angles at $P_1=\alpha+\beta+3\gamma$. The leg joining these corners must be matched along its entire length. At $P_0$ the opposite tile can contribute only a right angle, so it repeats the same acute angle at $P_1$, a contradiction. This branch does not require Lemma 2.5. The table retains the configuration counts and weight bounds reported by the original fan enumeration; $D_0$ is the positive common denominator used to clear the rational weights in its first row. Independent exclusion certificates for the prototiles in the table, together with their hypotheses, are given in Section 7.6 and the \hyperlink{appendix-computations}{Appendix}.

\begin{paperTable}
\paperTableCaption{Table 10}{Parameters of the fan-incidence weight certificates in the angle-spectrum reduction for triangles with eleven neighbors}
\begin{tabular}{@{}cccc@{}}
\hline
\paperTableHead{Parameter range or angle spectrum} & \paperTableHead{\shortstack{Tile\\configurations $|\mathcal U|$}} & \paperTableHead{Incidence types $|\mathcal I|$} & \paperTableHead{\shortstack{Lower bound $d$ on the\\weight sum per tile}}\\
\noalign{\vskip 2bp}
\hline
\shortstack{Eight generic right-triangle types\\(no whole-edge subdivision; no Lemma 2.5)} & $112$ & $410$ & $D_0$\\
Right triangle with leg ratio $1:2$ & $337$ & $1\,426$ & $3\,548\,712$\\
Angle ratio $1:2:4$ (double-angle family) & $208$ & $762$ & $385\,098$\\
Right triangle with smallest angle $\pi/5$ & $128$ & $473$ & $41\,453$\\
Right triangle with smallest angle $3\pi/14$ & $112$ & $417$ & $41\,453$\\
Isosceles right triangle ($\alpha=\pi/4$) & $63$ & $226$ & $83\,329$\\
Angle ratio $1:3:8$ ($2\pi/3$ family, $\alpha=\pi/12$) & $18$ & $8$ (explicit vertex weights) & $6$\\
Right triangle with smallest angle $\pi/10$ & $135$ & \shortstack{$519$ (plus $418$ shared-edge\\endpoint weights)} & $60\,744$\\
\hline
\end{tabular}
\end{paperTable}

(1) The family $2\alpha=\beta+2\gamma$. Write $\alpha=x,\ \beta=2\pi-4x,\ \gamma=3x-\pi$, where $\pi/3<x<\pi/2$. In this family and in the double-angle family below, multiplicities are recorded in the indicated order $(\alpha,\beta,\gamma)$, and $a,b,c$ denote the respective opposite sides. We first assign all parameters that can admit a 10-valent vertex to the branches with a right angle or an angle of $2\pi/3$. The only such parameter in the present family is $x=3\pi/8$; those in the double-angle family are $x=\pi/9,\pi/6,\pi/4$. For the remaining parameters, the enumeration uses the bounds $3\le q\le9$ for full vertices and $3\le q\le8$ for half-vertices. Our counts of ordered parameters use this common range, so the intersection parameters just listed also appear in the enumeration. In the present family each angle equation that is not an identity gives $x/\pi=(h_v-2s+t)/(r-4s+3t)$, with nonzero denominator and with the solution restricted to the specified interval. Of the $32$ ordered parameters obtained, $19$ have the property that $r+2s-3h_v$ has the same strict sign on all additional types and vanishes on the generic types. By Lemma 2.1, the additional vertices and any fixed number of layers of tiles around them involve only $O(R)$ tiles. We may absorb these tiles into the boundary error in the following counts. The generic types are %
$S=(4,1,0;0),R_0=(2,2,2;0),P=(0,3,4;0),Q=(1,1,1;1)$, and every subdivision vertex has type $Q$. At a vertex of type $S$, the unique $\beta$-tile places its $a$-side against a neighboring $\alpha$-tile. The two possible sides of the neighbor, of lengths $b,c$, both differ in length from the contacting side. The unsubdivided types $(S,S,P),(R_0,S,R_0)$ and $(S,R_0,R_0)$ cannot realize this contact, since their far endpoints are all full vertices. Hence each $S$ is incident with at least two subdivided tiles. At a vertex of type $P$ the three radial side lengths occur with multiplicities $7,4,3$. If only one tile were subdivided, both its far corners would have type $Q$. The only possible unequal contact would be of type $a/c$, and matching the other radial side edge-to-edge would give the far vertex of type $Q$ two copies of $\alpha$. Thus each $P$ is also incident with at least two subdivided tiles. Denote the numbers of vertices of types $Q,S,P$ in the disk by $v_4,v_5,v_7$, respectively. After the unsubdivided types above have been excluded, each tile has at most one corner of type $S$ or $P$, whence $v_4\ge2(v_5+v_7)-O(R)$. On the other hand, counting angle incidences and applying (2.8) gives $v_5=v_7+O(R),v_4=7v_7/2+O(R),f_R=12v_7+O(R)$. This implies $f_R=O(R)$, a contradiction. The remaining 13 ordered parameters give 12 unordered spectra. Lemma 6.3 excludes $5:6:8$ directly. The spectrum $4:6:7$ also admits an 8-valent full vertex, since seven copies of the smallest angle and one of the middle angle sum to $2\pi$. At this vertex both other corners of each incident tile have degree at least four and each subdivision vertex contributes at least two, so (6.5) forces every incident tile to be unsubdivided. The radial side lengths occur $1,7,8$ times, respectively, and cannot all be paired. Once the 8-valent type is removed, Lemma 6.3 applies again. The isosceles spectrum $2:2:3$ also satisfies the edge-matching condition of Lemma 6.3, but the degree-five angle equation has no solution with even base-angle multiplicity. For the seven spectra $1:4:6,2:3:4,2:4:5,2:5:6,2:6:7,3:4:5,4:5:7$, the screening of Lemma 2.6 leaves no configurations. The spectra $1:2:2,1:3:4$ belong to the double-angle and right-triangle families, respectively.

(2) The double-angle family $\gamma=2\alpha$. Put $\alpha=x,\ \beta=\pi-3x,\ \gamma=2x$, where $0<x<\pi/3$. The angle equation is $(r-3s+2t)x=\pi(h_v-s)$. In the range used for family (1), the solutions with nonzero denominator give $31$ ordered parameters. For $22$ of them, $s-h_v$ has the same strict sign on all additional types. By Lemma 2.1, omitting the $O(R)$ exceptional vertices and their neighborhoods of any fixed number of layers leaves only the generic types. We treat the other nine ordered parameters below.

The generic types on the three open intervals. At an 8-valent full vertex of type $(6,2,0;0)$, every incident tile is unsubdivided. Two tiles matched along $a$ or $b$ both contribute $\gamma$ at the far endpoint, which has degree five. The other far endpoint has degree four and contains just one $\alpha$ and one $\beta$. Each radial $c$-side must therefore pair a central $\alpha$-tile with a central $\beta$-tile, contrary to the multiplicities $(6,2)$. For the five remaining generic types, the orders of the side lengths on the intervals $(0,\pi/5),(\pi/5,\pi/4),(\pi/4,\pi/3)$ are, respectively, $a<c<b,\ a<b<c,\ b<a<c$. In the absence of whole-edge subdivision, we use these five vertex types on each interval, together with the side-length order on that interval, the condition excluding whole-edge subdivision, equation (6.5), and the local matching conditions of Lemma 2.6. Whenever these common conditions leave a comparison undetermined, we retain all possibilities. For example, on the first interval the ratio $b/a=1+2\cos(2x)$ crosses a threshold: at $x=\pi/6$ it passes through $2$. The initial list for each interval thus covers every real parameter in that interval. The screening does not use Lemma 2.5. The successive configuration counts for the three intervals are $336\to117\to38\to0$, $322\to80\to30\to0$, and $326\to111\to43\to17\to0$, respectively.

\noindent\hspace{1em}\textbullet\quad \textit{Discrete side-length ratios admitting whole-edge subdivision for the generic types.} A whole-edge subdivision can consist only of two or three copies of the shortest side. On the first interval this occurs only for $x=\pi/6$, which belongs to the right-triangle family. On the second interval $c<2a$ rules out whole-edge subdivision. On the third interval the sine rule gives $(c/b)^2=\ell^2+\ell$, where $\ell=a/b$. The resulting side-length triples are $(1,2,\sqrt6),(1,(\sqrt{17}-1)/2,2),(1,3,\sqrt{12}),(1,(\sqrt{37}-1)/2,3)$, and Lemma 2.6 leaves $0,125,0,0$ configurations, respectively. With the labeling $(\alpha,\beta,\gamma)=(x,\pi-3x,2x)$ fixed at the start of this family, the configurations surviving for the second triple use only the four types $(4,2,1;0),(2,2,2;0),(3,1,0;1),(1,1,1;1)$. The values of $s-t$ on these types are $1,0,1,0$, respectively. Since $\sum(s-t)=O(R)$ by Lemma 2.1, there are only $O(R)$ odd-degree vertices, contrary to $N=11$.

The nine ordered parameters for which both signs occur are given by $x/\pi\in\{1/9,\allowbreak 1/8,\allowbreak 1/7,\allowbreak 1/6,\allowbreak 2/11,\allowbreak 1/5,\allowbreak 2/9,\allowbreak 1/4,\allowbreak 2/7\}$. The values $x=\pi/6,\pi/4$ give the right-triangle spectra $1:2:3,1:1:2$, while $x=\pi/9$ gives the spectrum $1:2:6$ in the obtuse family. We treat these parameters with their respective families. The spectra for $x=2\pi/11,2\pi/9$, namely $2:4:5,2:3:4$, were already excluded by the independent compatibility screening for family (1). For $x=\pi/7,2\pi/7$ the ordered angle ratios are $1:4:2,2:1:4$. Relabeling the angles gives the same prototile in both cases, which the third row of Table 10 excludes.

The isosceles parameter $x=\pi/5$ gives the spectrum $1:2:2$ carried over from family (1). Write $U=\pi/5,\ V=2\pi/5$. In applying Lemma 2.6 we keep the two equal-angle positions distinct and allow equal sides with different labels to match. The successive configuration counts are $19862\to6050\to2468\to1272\to1272$. After the multiplicities of equal angles are combined, the remaining full-vertex types are $4U+3V,\ 2U+4V$ and the remaining half-vertex types are $3U+V+\pi,\ U+2V+\pi$. The multiplicity of $U$ minus $h_v$ equals $2$ on the two odd-degree types and zero on the two even-degree types. Lemma 2.1 therefore gives only $O(R)$ odd-degree vertices, contrary to $N=11$.

The exceptional angle ratio $1:2:5$. At $x=\pi/8$ we have $(\alpha,\beta,\gamma)=(\pi/8,5\pi/8,\pi/4)$. The spectrum contains neither a right angle nor an angle of $2\pi/3$, so $4\le q\le9$ at full vertices and $4\le q\le7$ at half-vertices. Among the additional types, $8\gamma=2\pi$ gives $s-h_v=-2$, whereas $\alpha+3\beta=2\pi$ gives $s-h_v=1$. Corollary 2.4 rules out whole-edge subdivision. Since $\sin(\pi/8)<\sin(\pi/4)<\sin(5\pi/8)$, we have $a<c<b$, with $c<2a,\ b<a+c$. We apply the rational side-length matching and two-ended contact-segment compatibility tests of Lemma 2.6 to all single-tile configurations satisfying (6.5) and $r+5s+2t=8(2-\varepsilon)$. The program entry point is listed in Table 13. The successive configuration counts are $1946\to609\to390\to214\to121\to63\to35\to12\to0$. This excludes all double-angle prototiles apart from the intersections already assigned to the obtuse and right-triangle families.

(3) The obtuse family $\gamma=2\pi/3$. Here $\alpha+\beta=\pi/3$, and we take $\alpha\le\beta$. At a 10-valent full vertex the incident tiles would be unsubdivided, with a 4-valent acute corner and a 3-valent obtuse corner at their far ends. Their longest sides match in pairs, and all five 4-valent far endpoints are half-vertices containing $\gamma$. Thus the ten central angles sum to five pairs of acute angles, with total $5\pi/3<2\pi$, a contradiction. At a 9-valent full vertex the sum of the degrees of the two far corners is at least $3+4$, and a subdivision vertex contributes at least $2$. By (6.5) each incident tile is unsubdivided, so all radial edges match edge-to-edge. Write $d_i$ for the degrees of the far endpoints of the nine rays in cyclic order. Equation (2.10) gives $d_i+d_{i+1}=8$ (indices modulo $9$), so $d_i=4$ for every ray. In the scalene case $r,s,t$ are all odd, forcing $t=1$. The angle sum then gives $(r-4)(\alpha-\beta)=0$, contrary to the parity of $r$. In the isosceles case at least two of the eight tiles contributing an acute angle match along a leg, putting two obtuse angles at a 4-valent far endpoint, which is also impossible. Thus $q\le8$. The generic types are $P=(0,0,3;0),Q=(1,1,1;1),R_0=(2,2,2;0),S_0=(3,3,0;1)$, and additional types occur only for $\alpha\in\{\pi/21,\pi/18,\pi/15,\pi/12,\pi/9,2\pi/15,\pi/7,\pi/6\}$. For a vertex or tile type $X$, let $n_X$ denote its count in the current disk. In each tile-type tuple below, the first two entries are the unordered pair of degrees of the acute corners, the third is the degree of the obtuse corner, and the entries after the semicolon are the types of the subdivision vertices.

For the generic types, (6.5) gives exactly eight degree distributions: $T_0=(7,7,3;\varnothing)$, $T_1=(6,6,3;Q)$, $T_2=(4,6,3;Q,Q)$, $T_3=(4,4,3;Q,Q,Q)$, $U_0=(7,6,4;\varnothing)$, $U_1=(7,4,4;Q)$, $U_7=(4,4,4;S_0)$, and $W=(7,4,6;\varnothing)$. Put $Y=n_{T_1}+n_{T_2}+n_{T_3}$. Counting obtuse angles, acute angles, neighbor contributions, corners of degree seven, and subdivision vertices of type $Q$, respectively, gives, up to $O(R)$ errors, $n_{S_0}=n_P$, $3n_Q=5n_P+2n_{R_0}$, and
\[
3Y=n_P+4n_{R_0},\qquad n_Q=Y+n_{T_2}+2n_{T_3}+n_{U_1}.\tag{6.7}
\]
Suppose $a<b<c$. At each $P$ the three $a$-sides and three $b$-sides force a contact between unequal sides. The tile with the shorter side must have type $T_2$ or $T_3$, so $n_{T_2}+n_{T_3}\ge n_P$. In the open chain at each $S_0$, any internal contact between unequal sides has a tile of type $U_1$ on the longer side. If all internal contacts match edge-to-edge, the outer sides at the two ends have lengths $a,b$. Since $a+b>c$, one of them must extend past an endpoint of the straight-angle tile, and the tile that does so again has type $U_1$. Thus $n_{U_1}\ge n_{S_0}=n_P$. Substitution in (6.7) gives $n_Q\ge Y+2n_P$. Combining this with $3n_Q=5n_P+2n_{R_0}$ gives $n_P+n_{R_0}=O(R)$ and hence $f_R=O(R)$, a contradiction. If $\alpha=\beta=\pi/6$, normalize the legs to length 1, so that the base has length $\sqrt3$. The base of each of the types $T_1,T_2,T_3$ would have to contain at least two complete original edges, of total length $\ge2>\sqrt3$. None of these types occurs, so $Y=0$ and (6.7) again gives $f_R=O(R)$.

Of the eight exceptional parameters, the isosceles endpoint $\alpha=\pi/6$ was treated above. For $\alpha=\pi/21$ the only additional type is the full vertex $7\beta$. For $\alpha=\pi/7$ the additional types are the full vertex $7\beta+\gamma$ and the half-vertex $7\alpha+\pi$. In the former, the tile contributing $\gamma$ has two acute corners of degree at least four. Since the spectrum contains no vertex of degree five, the remaining contribution in (6.5) cannot equal $1$, so this full-vertex type cannot occur. For the two parameters, $r-s$ is constant on the remaining additional types, taking the values $-7$ and $7$, respectively, and vanishes on the generic types. By Lemma 2.1 the additional vertices in the disk and their neighborhoods of any fixed number of layers involve only $O(R)$ tiles. The counting contradiction for the generic types therefore still applies. For $\alpha=\pi/18$ the 8-valent full vertex $(1,7,0;0)$ forces all incident tiles to be unsubdivided and their obtuse corners to have degree three. An opposite original edge cannot extend past such a full 3-valent endpoint, so all radial edges must match edge-to-edge. This contradicts the counts $7,1,8$ of ends of the three side lengths. The other additional type is the 8-valent half-vertex $6\alpha+\gamma+\pi$. The tile contributing $\gamma$ has two acute far corners. If both have degree four, then $8+4+4=16$ and any subdivision vertex contributes at least $2$. If one has degree greater than four, the sum of the three degrees is at least $18$ because this spectrum has no 5-valent vertex. Both cases violate (6.5).

For $\alpha=\pi/15$ the additional types are $R_1=(0,5,1;0)$ and $S_1=(5,0,1;1)$. Taking the difference of the two acute-angle incidence counts gives $n_{R_1}-n_{S_1}=O(R)$. Include both types in the count and put $\rho=n_{R_0}+n_{R_1}$. In addition to the preceding degree distributions we must count $V_0=(4,6,7;\varnothing)$ and $V_1=(4,4,7;Q)$. Counting angles, neighbor contributions, and subdivision vertices gives $n_P=n_{S_0}+n_{S_1}$, $3n_Q=5n_P+2\rho$, $3Y=n_P+4\rho$, and $n_Q=Y+n_{T_2}+2n_{T_3}+n_{U_1}+n_{V_1}$, each up to an $O(R)$ error. The assignment at $P$ still gives $n_{T_2}+n_{T_3}\ge n_P-O(R)$. In the half-fans of types $S_0,S_1$, the radial side lengths of odd multiplicity are $a,b$ and $a,c$, respectively. The preceding open-chain argument gives $n_{U_1}+n_{V_1}\ge n_{S_0}+n_{S_1}-O(R)$. Hence $n_Q\ge Y+2n_P-O(R)$. Substitution in the preceding identities gives $n_P+\rho=O(R)$, contradicting area growth.

For $\alpha=\pi/9$ the screening of Lemma 2.6 leaves no configurations, with successive counts $1386\to365\to219\to112\to69\to37\to0$. For $\alpha=\pi/12$ we start with the larger list that includes candidate types of degrees nine and ten. Three rounds of compatibility screening give the counts $807\to239\to100\to19$. In the last round no configuration at $R_0$ supplies the angle $\gamma$, whereas $R_0$ requires two copies of $\gamma$. Removing the only configuration containing $R_0$ leaves $18$ configurations, involving only $Q$ and $S_0$. In the order $(\alpha,\beta,\gamma,\pi)$, give $Q$ the weights $(-7,-7,14,0)$ and $S_0$ the weights $(-1,-1,0,6)$. The weights sum to zero at both types of vertex. Since $S_0$ contains no $\gamma$, if $j$ of the two acute corners are at $S_0$, then (6.5) gives $C_T=5-3j$. A subdivision vertex can contribute only $2$ or $5$. When $j=0$ there is exactly one subdivision vertex of type $S_0$, and when $j=1$ there is exactly one of type $Q$. The two tile weight sums are $-7-7+14+6=6$ and $-1-7+14=6$, respectively, contradicting the total vertex weight (penultimate row of Table 10).

For $\alpha=2\pi/15$ ($\beta=\pi/5$), the additional types are the 7-valent full vertex $H=5\alpha+2\gamma$, the 6-valent half-vertex $K=5\beta+\pi$, and the 8-valent half-vertex $L=6\alpha+\beta+\pi$. The other 8-valent full vertex, $\alpha+6\beta+\gamma$, is excluded because the tile contributing $\gamma$ would have $C_T=1$. We first exclude $L$. There are no 5-valent vertices, and any subdivision vertex contributes at least $2$. For the seven tiles with a corner at $L$, (6.5) thus allows only the degree distributions $(8,6,3;\varnothing)$ and $(8,4,3;Q)$. On each of these seven tiles the $\gamma$-corner lies at a 3-valent full vertex of type $P=\gamma^3$. A radial edge leading to such a vertex (on a $\beta$-tile, side $a$; on an $\alpha$-tile, side $b$) cannot end in the interior of a longer radial edge of an adjacent tile. All six internal contacts must therefore match edge-to-edge. The unique $\beta$-tile $F_0$ must be at an end of the fan, with $F_0.a$ along the straight line. Denote the other six $\alpha$-tiles in order along the fan by $F_1,\ldots,F_6$. Their internal contacts alternate as $c,b,c,b,c,b$. The tiles $F_0,F_1$ share a side of length $c$, the tiles $F_1,F_2$ one of length $b$, and the tiles $F_2,F_3$ one of length $c$. Denote the respective far endpoints by $z_1,z_0,z_2$, where $z_0$ is a 3-valent full vertex of type $P$. The last tile $F_6$ has side $c$ along the straight line.

Both radial edges of each of the five interior tiles $F_1,\ldots,F_5$ are matched edge-to-edge. The third edge is a shortest side $a$ with a full vertex at one end. It cannot contain a subdivision vertex, since the segment from that endpoint to the first subdivision vertex would already cover a whole edge. Thus all five tiles are unsubdivided and $z_1,z_2$ both have degree six. Since $z_1$ receives the two angles $\alpha,\beta$, it is a full vertex of type $R_0=(2,2,2;0)$. Equation (6.5) now shows that $F_0$ is also unsubdivided. The edge $F_0.b$ joins the obtuse corner of that tile to $z_1$, and both endpoints are full vertices. The opposite tile $E_0$ matches the whole edge of length $b$ and supplies at $z_1$ another angle $\alpha$. At $z_0$ the outer edges of $F_1,F_2$ both have length $a$. The third obtuse tile $E$ must use side $a$ to match $z_0z_1$, since the longer side $E.b$ cannot extend past the full vertex $z_1$. Thus $E$ contributes at $z_1$ a second angle $\beta$, and its side $E.b$ extends past $z_2$, forcing $z_2$ to have type $K$. The known corners and subdivision vertex of $E$ contribute $1+4+4=9$ in all, so $E.c$ is unsubdivided. At $z_1$ both copies of $\alpha$ and both copies of $\beta$ are already supplied by $F_0,E_0,F_1,E$. The other two tiles must contribute $\gamma$ and have only sides of lengths $a,b$ at that corner. Neither can match the whole of $E.c$. This contradiction excludes $L$.

For the remaining types $H,K$, the difference of the acute-angle counts gives $n_H=n_K+O(R)$. At a half-vertex of type $K=5\beta+\pi$, (6.5) restricts the five $\beta$-tiles in the fan to the types $T_1=(6,6,3;Q)$, $T_2=(4,6,3;Q,Q)$, $T_K=(4,6,3;K)$, $U_0=(7,6,4;\varnothing)$, and $V_0=(4,6,7;\varnothing)$. A tile of type $V_0$ is unsubdivided and has its $\alpha$-corner at a 4-valent vertex of type $Q$. Its $c$-side can belong to neither a $c/c$ contact nor an $a/c$ contact, so it must lie along the straight line. Its $a$-side must match edge-to-edge at a 7-valent full vertex of type $H$. Its neighbor would then also have type $V_0$, with its $c$-side along the straight line, leaving only two tiles in the fan. This contradiction excludes $V_0$.

For a tile of type $T_1$, the $b$-side joins full vertices of types $P$ and $R_0$ and is unsubdivided since $b<2a$. The shortest side $a$ has a full vertex of type $P$ at one end and is also unsubdivided. The unique subdivision vertex of type $Q$ must therefore lie on the $c$-side, so $T_1$ cannot occur at an internal $c/c$ contact. Both types $T_2,T_K$ have their $\alpha$-corner at a vertex of type $Q$. Thus both tiles at an internal $c/c$ contact have type $U_0$. At an internal $a/c$ contact, the tile on the $a$-side has a far endpoint that contains $\gamma$ and is a half-vertex of type $Q$, so that tile must also have type $U_0$. At least three of the five radial $c$-sides lie on the four internal contacts. An internal $c/c$ contact gives two distinct tiles of type $U_0$. If there is no such contact, at least three internal $c$-sides form $a/c$ contacts, giving at least three distinct tiles of type $U_0$. Each tile of type $U_0$ has only one 6-valent $\beta$-corner and no subdivision, so it belongs to at most one half-vertex of type $K$. Hence $n_{U_0}\ge2n_K$.

An internal $c/c$ contact forces the $\gamma$-corner to have 4-valent type $Q$, while an internal $a/a$ contact forces the $\gamma$-corner to have 3-valent type $P$. The two contacts therefore cannot be consecutive. At least one of the four internal contacts must be of type $a/c$. On the tile on its $c$-side, the length remaining beyond the subdivision vertex of type $Q$ satisfies $c-a\ne a$. Indeed, $c=2a$ is equivalent to $2\cos(4\pi/15)=5/4$, which is impossible since the left-hand side of the latter equality is an algebraic integer. Moreover, $c-a<b<c$ by the triangle inequality, so a single original edge ending at a full vertex of type $R_0$ cannot cover that remaining segment. This rules out $T_1$, forcing the tile on the $c$-side to be $T_2=(4,6,3;Q,Q)$. Each tile of type $T_2$ has only one 6-valent $\beta$-corner and no subdivision vertex of type $K$. It cannot be counted at two different half-vertices of type $K$, whence $n_{T_2}\ge n_K$.

Let $Y$ count all tiles in the disk that have a subdivision vertex of type $Q$ or $K$ and whose obtuse corner lies at a full vertex of type $P$ (this includes tiles of type $T_K$, with $n_{T_K}\le n_K$). We still have $n_P=n_{S_0}+n_H+O(R)$, $3n_Q=5n_P+2(n_{R_0}+n_H)+O(R)$, and $3Y=n_P+4(n_{R_0}+n_H)+O(R)$. The argument at vertices of types $S_0,H$ gives $n_{U_1}\ge n_{S_0}+n_H$. Count the vertices of type $Q$ first by their obtuse-angle incidences and then as subdivision vertices of straight-angle tiles. Tiles of type $T_K$ are counted in $Y$ but supply no subdivision of type $Q$, so we must subtract $n_{T_K}$. Tiles of type $V_1=(4,4,7;Q)$ have their obtuse corner at a 7-valent full vertex of type $H$. We obtain
\[
n_Q=n_{U_0}+n_{U_1}+n_{S_0}+O(R),\qquad n_Q=Y+n_{T_2}+2n_{T_3}-n_{T_K}+n_{U_1}+n_{V_1}+O(R).
\]

Substituting $n_{U_0}\ge2n_H-O(R)$ and $n_{U_1}\ge n_{S_0}+n_H-O(R)$ in the first identity gives $n_Q\ge2n_P+n_H-O(R)$. Together with $3n_Q=5n_P+2(n_{R_0}+n_H)+O(R)$, this yields $2(n_{R_0}+n_H)\ge n_P+3n_H-O(R)$. In the second identity, $n_{T_2}\ge n_K-O(R)$, $n_{T_K}\le n_K+O(R)$, and $n_{U_1}\ge n_P-O(R)$ imply $n_Q\ge Y+n_P-O(R)$. Combining this with $3Y=n_P+4(n_{R_0}+n_H)+O(R)$ gives $2(n_{R_0}+n_H)\le n_P+O(R)$. Thus $n_H,n_K=O(R)$. Absorbing the tiles at these two types of vertices and in any fixed number of surrounding layers into the $O(R)$ error, and applying the generic count to the remaining tiles, again gives $f_R=O(R)$, a contradiction.

\noindent\textbf{(4) The right-triangle family} $\gamma=\pi/2$. The angle equation is $(r-s)\alpha=(4-s-t-2\varepsilon)\pi/2$. The generic types are $P_j=(j,j,4-j;0)$ ($0\le j\le4$) and $F_j=(j,j,2-j;1)$ ($0\le j\le2$). Enumerating the nongeneric solutions of the angle-sum equation for full vertices with $3\le q\le10$ and half-vertices with $3\le q\le8$ gives $11$ possible values of the smallest angle. For $\alpha=\pi/14$ ($\beta=3\pi/7$) the only additional type is a 10-valent full vertex with $7\alpha+3\gamma=2\pi$. The tile contributing $\gamma$ at this vertex has two acute far corners, each of degree at least $4$, so $10+4+4=18>17$ contradicts (6.5). The other ten values of the smallest angle are
\[
\alpha\in\left\{\frac{\pi}{12},\frac{\pi}{10},\frac{\pi}{8},\frac{\pi}{7},\frac{\pi}{6},\frac{3\pi}{16},\frac{\pi}{5},\frac{3\pi}{14},\frac{2\pi}{9},\frac{\pi}{4}\right\}.
\]

We first show that, for the generic types, an original edge cannot be subdivided into three or more complete short sides $a$. If it were, choose an interior $a$-side in the subdivision and let $T$ be its tile. At its $\beta,\gamma$-corners, the whole-edge contacts with its neighbors force $T.a,T.b$ to be unsubdivided. The neighbor contributions at these endpoints are at most $3,2$, respectively. If $T.c$ is subdivided, then $c-b<a$ allows only one subdivision vertex, of degree three or four, with an $\alpha$-angle at an end of the half-fan. The total contribution is then at most $10$. If $T.c$ is unsubdivided, the budget forces the corners of $T$ at angles $\alpha,\beta,\gamma$ to have types $P_4,F_2,F_1$, respectively. At the $\gamma$-corner consider the tile meeting $T.b$, the unique $\alpha$-tile in the interior of the half-fan. If it uses side $b$, it adds a right angle at the corner of $T$ labeled $\alpha$, contrary to type $P_4$. If it uses side $c$, it extends past this full vertex. Thus it remains to consider the absence of whole-edge subdivision, $b=2a$, and $c=2a$ (that is, $\alpha=\pi/6$). The first two rows of Table 10 exclude the first two cases.

Now consider a 9-valent full vertex. Substituting $r+s+t=9$ in the angle equation gives $(r-s)\alpha=(r-5)\pi/2$, where $6\le r\le9$ and $0\le s\le9-r$. Except when $\alpha\in\{\pi/6,\pi/4\}$, every central right-angle tile exhausts its budget, with both far corners at 4-valent half-vertices of type $F_1$. A longer radial edge across either leg would give the other central tile a 4-valent subdivision vertex; a shorter one would subdivide the right-angle tile itself. A matching edge of equal length cannot repeat the same acute angle at the far vertex of type $F_1$. The short leg must therefore match the short leg of a central $\beta$-tile and the long leg the long leg of a central $\alpha$-tile. Hence $t\le\min(r,s)$.

Suppose $\pi/6<\alpha<\pi/4$ and $t=0$, so that $c<2a$. By (6.5), a central acute-angle tile with a subdivided hypotenuse has just one subdivision vertex, of type $F_0$. Its far acute corner has type $F_1$ and its far right-angle corner has type $F_0$. Denote the counts of these tiles with central angles $\alpha,\beta$ by $p_1,p_2$, respectively. All the other hypotenuses match in pairs. Of these pairs, those with both central angles equal to $\alpha$ are counted by $u$, and those with different central angles by $m$. A pair with equal central angles contributes two equal acute angles at the far endpoint, forcing it to have type $F_2$. The far right-angle corners of both tiles have type $F_0$, and both tiles are unsubdivided. In the pairs with different central angles, denote the number of $\alpha$-tiles with a subdivided short leg by $d_1$ and the number of $\beta$-tiles with a subdivided long leg by $d_2$. For each tile counted by $p_1$, only the short leg can lie along the straight line at its far right-angle corner. Its interior long leg matches the long leg of another central $\alpha$-tile. This partner must have a subdivided short leg, for otherwise the straight-angle tile would cover two complete short legs, contrary to $2a>c$. Each partner has only one long leg available for such a match, giving $p_1\le d_1$ and, by the same argument, $p_2\le d_2$. A pair with different central angles cannot count toward both totals. Otherwise the subdivided short leg would have to lie along the straight line at the far vertex of type $F_1$, and the subdivided long leg of the $\beta$-tile could meet only the unique right-angle tile. An edge-to-edge match with a leg of equal length precludes subdivision, while contact with a short leg would give the subdivision vertex of type $F_0$ an additional $\beta$-angle. Hence $d_1+d_2\le m$.

Now consider pairs with both central angles equal to $\alpha$ and count their $2u$ radial long legs. An opposite short leg would subdivide the given unsubdivided leg. A partner of equal length must itself have a subdivided short leg, since otherwise the straight-angle tile at the far vertex of type $F_0$ would again have to cover two complete short legs. Such a partner is counted by $d_1$. A longer partner can meet the leg only along a subdivided hypotenuse and is therefore counted by $p_1+p_2$. There are already $p_1$ distinct partners counted by $d_1$ whose unique long leg is used in the preceding assignment. They cannot be counted again. Thus
\[
2u\le(d_1-p_1)+(p_1+p_2)=d_1+p_2\le d_1+d_2\le m.
\]
From $r=2u+m+p_1$ and $p_1\le m\le s$ we obtain $r\le3s$. We apply this bound to the cases with $t=0$ and $\pi/6<\alpha<\pi/4$ and check the other cases using $t\le\min(r,s)$; when $\alpha=\pi/4$, nine angles already sum to more than $2\pi$. Consequently a 9-valent vertex can occur only for $\alpha\in\{\pi/6,\pi/8\}$.

We now consider the ten remaining values of the smallest angle. For $\alpha=2\pi/9$ the sole additional type is the 9-valent full vertex $\alpha^9$, already excluded. For $\alpha=3\pi/16$ the additional types are the 9-valent vertex $\alpha^8\gamma$ and the 10-valent full vertex $9\alpha+\beta=2\pi$. At the latter vertex the other acute corner of each central tile has degree at least four and the right-angle corner has degree at least three. Since $10+4+3=17$ in (6.5), all ten tiles are unsubdivided and all radial edges must match edge-to-edge. But radial edge ends of lengths $a,b,c$ occur $1,9,10$ times, respectively, and cannot all be paired by length. Both parameters thus reduce to the eight generic types.

For $\alpha=\pi/12,\pi/7$ we include the additional angle types for each parameter. Starting from $2470,2365$ configurations, respectively, the screening of Lemma 2.6 leaves in each case the $112$ configurations of the first row of Table 10. The correspondence preserves the vertex types at the three labeled corners $\alpha,\beta,\gamma$, the oriented sequence of subdivision types on each side, and the label identifying the straight-angle carrier line at each corner end. Thus the $410$ corner and subdivision incidences correspond one to one. Every angle fan allowed by either fixed prototile is among the closed cycles or the open chains carried by a single straight-angle tile tested in that row. The same weights therefore apply.

For $\alpha=\pi/4$ we first label the two equal acute angles globally. Regard the hypotenuse of each tile as an abstract edge joining its two acute corners, ignoring any subdivision vertices in its interior. When angles are measured in units of $\pi/4$, a right angle and a straight angle contribute $2,4$, respectively, so every vertex has an even number of acute-angle incidences. Pair the incident half-edges at each vertex and orient each resulting cycle or doubly infinite chain. On each tile label the acute corner at the initial endpoint of its directed edge $\alpha$ and the one at the terminal endpoint $\beta$. Each vertex has equal indegree and outdegree, so $r=s$ at every vertex and only the eight generic types occur. When comparing side lengths, allow the two equal legs to meet across labels. We may therefore use the $63$ configurations and $226$ incidences in the isosceles right-triangle row of Table 10. The corresponding rows of Table 10 exclude the remaining values $\pi/5,3\pi/14,\pi/10$. Only $\alpha\in\{\pi/6,\pi/8\}$ remain, proving Proposition 6.2.\hfill$\square$

\pdfbookmark[1]{7 Contact-segment balance for two right triangles and proof of the main theorem}{chapter-7}
\section*{7\quad Contact-segment balance for two right triangles and proof of the main theorem}
Section 6 leaves the two right triangles in Figure 10. With $a=1$, their other side lengths $(b,c)$ are $(\sqrt3,2)$ for $\alpha=\pi/6$ and $(1+\sqrt2,\sqrt{4+2\sqrt2})$ for $\alpha=\pi/8$. In the first case a hypotenuse can span two collinear short legs. In the second, the nine-valent type $6\alpha+2\beta+\gamma$ satisfies the angle equation and the multiplicity bound of Section 6.2. For both triangles the first three groups of equations in Section 7.3 admit normalized nonnegative solutions, given in the \hyperlink{appendix-terminal}{Appendix}. We also count each contact segment from both ends, since a record and its reverse must have equal limiting frequencies.

\statement{Proposition 7.1}{Neither the right triangle with smallest angle $\pi/6$ nor the one with smallest angle $\pi/8$ admits a convex monohedral plane tiling with common neighbor number $11$.}

\par\smallskip\noindent\begin{minipage}{\linewidth}
\noindent\makebox[\linewidth][c]{\sbox{\figbox}{%
\begin{tikzpicture}[color=paperEdge,x=1.65cm,y=1.65cm,line join=round,
  every node/.style={font=\small,inner sep=1.3pt},line width=.65pt]
  \begin{scope}
    \coordinate (o) at (0,0);
    \coordinate (h) at (0,1);
    \coordinate (r) at ({sqrt(3)},0);
    \fill[paperWarm] (o)--(h)--(r)--cycle;
    \draw (o)--(h)--(r)--cycle;
    \draw[line width=.4pt] (0,.13)--(.13,.13)--(.13,0);
    \node[left=2pt] at (0,.49) {$a=1$};
    \path (h)--(r) node[pos=.57,sloped,above=2pt] {$c=2$};
    \node[anchor=north west] at (.05,.78) {$\pi/3$};
    \node[anchor=south east] at (1.23,.03) {$\pi/6$};
    \node[anchor=north] at ({sqrt(3)/2},-.06) {$b=\sqrt{3}$};
    \node[anchor=north] at ({sqrt(3)/2},-.37) {(a) $(\pi/6,\;\pi/3,\;\pi/2)$};
  \end{scope}
  \begin{scope}[xshift=5.15cm]
    \coordinate (o) at (0,0);
    \coordinate (h) at (0,1);
    \coordinate (r) at ({1+sqrt(2)},0);
    \fill[paperTeal] (o)--(h)--(r)--cycle;
    \draw (o)--(h)--(r)--cycle;
    \draw[line width=.4pt] (0,.13)--(.13,.13)--(.13,0);
    \node[left=2pt] at (0,.49) {$a=1$};
    \path (h)--(r) node[pos=.53,sloped,above=2pt] {$c=\sqrt{4+2\sqrt2}$};
    \node[anchor=north west] at (.05,.77) {$3\pi/8$};
    \node[anchor=south east] at (1.68,.03) {$\pi/8$};
    \node[anchor=north] at ({(1+sqrt(2))/2},-.06) {$b=1+\sqrt{2}$};
    \node[anchor=north] at ({(1+sqrt(2))/2},-.37) {(b) $(\pi/8,\;3\pi/8,\;\pi/2)$};
  \end{scope}
\end{tikzpicture}%
}\ifdim\wd\figbox>\linewidth\sbox{\interbox}{\resizebox{\linewidth}{!}{\usebox{\figbox}}}\else\sbox{\interbox}{\usebox{\figbox}}\fi\ifdim\dimexpr\ht\interbox+\dp\interbox\relax>89bp\resizebox*{!}{89bp}{\usebox{\interbox}}\else\usebox{\interbox}\fi}\par\vspace{3bp}\captiontext{Figure 10\quad The two right-triangle prototiles remaining after the eleven-neighbor reduction.}
\end{minipage}\par\smallskip

\subsection*{7.1\quad Excluding vertices of degrees nine and ten when the smallest angle is $\pi/6$}

For the $(\pi/6,\pi/3,\pi/2)$ prototile, measure angles in units of $\pi/6$. The three corner angles are $1,2,3$, and a straight angle is $6$. Solving the angle-sum equation at a 4-valent vertex shows that one containing $\alpha$ must have type $\alpha\beta\gamma\pi$, one containing two right angles must have type $\gamma^4$, and one containing two $\beta$ angles must have type $\beta^3\pi$. By (6.5), a half-vertex has degree at most seven and a full vertex has degree at most ten. The only possible 10-valent full-vertex types are $\alpha^9\gamma$ and $\alpha^8\beta^2$. In the first case the other two corners of the tile contributing the central right angle both have degree at least four, contrary to (6.5). In the second case all incident tiles are unsubdivided and their far right-angle corners have degree three. The short leg $a$ of any tile contributing $\beta$ at the center must match a whole edge. At its far end the straight-angle tile at the 3-valent half-vertex would have to cover two entire $b$ edges extending in opposite directions, although $2\sqrt3>2$.

At a 9-valent full vertex $v$, the equations $r+s+t=9$ and $r+2s+3t=12$ give $s+2t=3$, so the only possible angle types are $\alpha^6\beta^3$ and $\alpha^7\beta\gamma$. Call a tile contributing $\beta$ at $v$ a $\beta$-tile. For any tile $T$, write $p_\alpha(T),p_\beta(T),p_\gamma(T)$ for its $\alpha,\beta,\gamma$ corners, respectively. For a tile contributing an acute angle at $v$, denote the degrees of its other acute corner and its right-angle corner by $i,j$, respectively. By (6.5),
\[
(i,j;\,\text{degrees of subdivision vertices})\in\{(4,4;\varnothing),(5,3;\varnothing),(4,3;\{3\})\}.\tag{7.1}
\]
We first rule out the third type $(4,3;\{3\})$ for a central $\beta$-tile $T$. At the 3-valent vertex $p_\gamma(T)$, if the neighboring tile contributing a right angle uses $a$ along $b(T)$, it creates a subdivision vertex of degree at least four on $T$. If it uses $b$, it repeats $\alpha$ at the 4-valent vertex $p_\alpha(T)$. The only possibility is thus a whole-edge match along $a(T)$. The $b$ edges of the two tiles extend in opposite directions from $p_\gamma(T)$, and only 3-valent subdivision vertices are allowed in their interiors. If both ends of the edge of the straight-angle tile fall in the interiors of the two $b$ edges, the same edge must have a right angle at both ends. If just one end falls in an interior, the edge must be longer than $b$ and have a right angle at one end. If neither end falls in an interior, its length is at least $2b>c$. All three possibilities are impossible.

We next exclude $\alpha^6\beta^3$. A central $\beta$-tile $T$ cannot have type $(4,4;\varnothing)$ either. Its short radial edge must match a whole edge. The 4-valent vertex at its far end contains two right angles and must have type $\gamma^4$. The neighboring tile contributing a right angle along $b(T)$ must therefore match the entire $b$ edge, repeating $\alpha$ at the 4-valent corner $p_\alpha(T)$. Thus the three central $\beta$-tiles all have type $(5,3;\varnothing)$. At the 3-valent corner $p_\gamma(T)$, the two tiles contributing right angles must meet along $b$ to form an equilateral triangle of side $2$. Otherwise a whole-edge match along $a$ would again force the straight-angle tile to cover two complete $b$ edges. The straight-angle tile $Z$ at this point contributes $\alpha$ at $v$. Its only subdivision vertex is $p_\gamma(T)$, one unit from $v$. Write $Z_b,Z_c$ according as the edge carrying the straight angle is $b,c$. The tile $Y$ matching $c(T)$ along its entire length must contribute $\alpha$ at $v$. Otherwise the two pairs of tiles, one pair on each side, matched along $b$ would each contribute two $\alpha$ angles at the 5-valent corner $p_\alpha(T)$, and the fifth tile could not complete a full turn. Hence $Y$ is unsubdivided, its corners $p_\beta(Y),p_\gamma(Y)$ have degrees five and three, respectively, and the remaining two angles at $p_\beta(Y)$ are $\beta,\pi$.

Along its two radial edges, each central $\beta$-tile determines one tile $Y$ and one tile $Z$. For either $Y$ or $Z_c$, the other radial edge at $v$ is $b$. If another central $\beta$-tile meets this edge with $a$, it cuts short an edge of $Y$ or adds a second subdivision vertex to $Z_c$. If it meets it with $c$, an edge of the $\beta$-tile itself is cut short. The other radial edge of $Z_b$ is $c$. Another central $\beta$-tile meeting it with $a$ would add a second subdivision vertex. A whole-edge match with $c$ would identify the 5-valent $\alpha$ corner of that tile with the 4-valent corner $p_\beta(Z_b)$, which is impossible. Hence the six tiles $Y,Z$ determined by the three $\beta$-tiles are distinct and account for all occurrences of $\alpha$ at the center.

Consider the tile opposite the other radial edge $b$ of any $Y$. All tiles $Y$ are unsubdivided, and the subdivision vertex of every $Z$ lies at distance $1$ from $v$. Thus the neighbor must be another $Y$ or a $Z_c$, with a whole-edge match along $b$. At the common 3-valent corner $p_\gamma(Y)$, two complete $a$ edges extend in opposite directions, so the hypotenuse $c=2a$ of the straight-angle tile $E$ must cover them exactly. The 5-valent corner $p_\beta(Y)$ already contains two $\alpha$ angles and one $\beta$ angle. The two tiles supplying these $\alpha$ angles lie on the other side of $c(Y)$ and do not contain the right-angle corner of $Y$. Both are therefore distinct from $E$. The corner angle that $E$ contributes here can only be $\beta$. If the tile on the other side is $Y$, the same argument applies. If it is $Z_c$, then at the 4-valent corner $p_\beta(Z_c)$ the tile $Z_c$ and the tile opposite $c(Z_c)$ each contribute $\beta$. Both are distinct from $E$, which meets $Z_c$ along $a$ and contains its right-angle corner. The 4-valent vertex must have type $\beta^3\pi$, so $E$ again contributes $\beta$. The two ends of the same hypotenuse $E.c$ cannot both have angle $\beta=\pi/3$. This contradiction excludes the stated type.

\textbf{Exclusion of $\alpha^7\beta\gamma$.} Let the three vertices of the unique tile $T_1$ contributing a right angle at the center be $v=(0,0),\ p_1=(1,0),\ p_2=(0,\sqrt3)$ (Figure 11). By (6.5), $q(p_1)=q(p_2)=4$, and $T_1$ is unsubdivided. The tile opposite $vp_1$ cannot extend beyond $p_1$, by (7.1). It therefore matches along the whole edge $a$ and is the unique tile $T_2$ contributing $\beta$ at $v$. Its right angle is at $p_1$ and its $\alpha$ angle at $p_3=(1,-\sqrt3)$. Moreover, $q(p_3)=4$ and $T_2$ is unsubdivided. At $p_1$, the tiles $T_1,T_2$ and the tile matching all of $c(T_1)$ fill the left half-plane. The hypotenuse of the straight-angle tile $T_4$ on the right covers $p_1p_3$ and extends beyond $p_1$. The tile $T_4$ must also extend beyond $p_3$, for otherwise $p_3$ would already contain three acute angles, contrary to $\alpha\beta\gamma\pi$. Thus the tile $T_3$ matching all of $c(T_2)$ contributes $\beta$ at $p_3$ and has its right angle at $p_4=(0,-\sqrt3)$. The fourth tile $T_5$ at $p_3$ contributes a right angle. By (6.5), $q(p_4)+C_{T_3}=4$. The tile $T_6$ opposite $vp_4$ contributes $\alpha$ at $v$, and its edge along $vp_4$ is either $b$ or $c$. If $q(p_4)=4$, then $T_5$ cannot use $b$ to the left, since a straight angle at $p_4$ would leave no possibility for $T_6$. It therefore uses $a$ and contributes $\beta$ at $p_4$. If $T_6$ now contributes a right angle, the remaining angle is $2\pi/3$, which is impossible. If its edge $c$ extends beyond $p_4$, it violates (7.1). If instead $q(p_4)=3$, then $T_5$ extends its long leg to the left and contributes a straight angle at $p_4$, while $T_6$ matches along the whole of $vp_4$ and contributes a right angle. All three edges of $T_3$ are then unsubdivided, and its neighbor count is only $(9-2)+(4-2)+(3-2)=10$, a contradiction. Thus all vertices for the $\pi/6$ prototile have degree at most $8$.

\par\smallskip\noindent\begin{minipage}{\linewidth}
\noindent\makebox[\linewidth][c]{\sbox{\figbox}{%
\begin{tikzpicture}[color=paperEdge,x=1.10cm,y=1.10cm,line join=round,
  every node/.style={font=\small,inner sep=1pt},line width=.65pt]
  \coordinate (v) at (0,0);
  \coordinate (p1) at (1,0);
  \coordinate (p2) at (0,{sqrt(3)});
  \coordinate (p3) at (1,{-sqrt(3)});
  \coordinate (p4) at (0,{-sqrt(3)});
  \fill[paperWarm] (p2)--(v)--(p1)--cycle;
  \fill[paperDark] (v)--(p1)--(p3)--cycle;
  \fill[paperLight] (v)--(p3)--(p4)--cycle;
  \draw (p2)--(v)--(p4)--(p3)--(p1)--cycle;
  \draw (v)--(p1) (v)--(p3);
  \draw[densely dashed,line width=.5pt] (p1)--(1,.56) (p3)--(1,{-sqrt(3)-.37});
  \foreach \p in {v,p1,p2,p3,p4}{\fill (\p) circle[radius=1.15pt];}
  \node[left=2pt] at (v) {$v$};
  \node[right=2pt] at (p1) {$p_1$};
  \node[left=2pt] at (p2) {$p_2$};
  \node[right=2pt] at (p3) {$p_3$};
  \node[left=2pt] at (p4) {$p_4$};
  \node at (.31,.55) {$T_1$};
  \node at (.68,-.50) {$T_2$};
  \node at (.32,-1.25) {$T_3$};
  \node at (1.57,-.85) {$T_4$};
  \node at (.56,-2.03) {$T_5$};
  \node at (-.53,-.85) {$T_6$};
\end{tikzpicture}%
}\ifdim\wd\figbox>\linewidth\sbox{\interbox}{\resizebox{\linewidth}{!}{\usebox{\figbox}}}\else\sbox{\interbox}{\usebox{\figbox}}\fi\ifdim\dimexpr\ht\interbox+\dp\interbox\relax>143bp\resizebox*{!}{143bp}{\usebox{\interbox}}\else\usebox{\interbox}\fi}\par\vspace{3bp}\captiontext{Figure 11\quad Local configuration at a 9-valent full vertex of type $\alpha^7\beta\gamma$ when the smallest angle is $\pi/6$.}
\end{minipage}\par\smallskip

\subsection*{7.2\quad Bounds on subdivision vertices of original edges and whole-edge restrictions from orientation classes}

If an original edge of length $u$ contains $k\ge1$ subdivision vertices, each segment between two consecutive subdivision vertices is a whole edge of an opposite tile. Hence $k-1<u$. If one endpoint is a full vertex, the segment from that endpoint to the first subdivision vertex is likewise a whole opposite edge. For the $\pi/6$ prototile, the edges $a,b,c$ have at most $1,2,2$ subdivision vertices, respectively. An $a$ edge with a full endpoint is unsubdivided, and a $c$ edge with a full endpoint has at most one subdivision vertex. The sum of the degrees of any two subdivision vertices on the same tile is at most $C_T+4\le10$. For the $\pi/8$ prototile, $2<b<c<3$. By (6.5) a half-vertex has degree at most eight. Degree eight would require seven integers from $\{1,3,4\}$ to sum to $8$, so its degree is at most seven. Each edge has at most three subdivision vertices. If there are three, both inner segments have length $1$, since otherwise their combined length is at least $b+1>c$. Their positions are therefore $\ell_0,\ell_0+1,\ell_0+2$, where $0<\ell_0<u-2$ (Figure 12). If consecutive subdivision vertices both had degree three, the opposite whole edge would have right angles at both ends. An $a$ edge has at most one subdivision vertex. A $b$ edge with $j$ half-vertex endpoints has at most $1+j$ subdivision vertices. By Corollary 2.4, every original edge with two full endpoints in the $\pi/8$ prototile must match a whole edge. For both prototiles an unsubdivided hypotenuse must likewise match a whole edge.

\par\smallskip\noindent\begin{minipage}{\linewidth}
\noindent\makebox[\linewidth][c]{\sbox{\figbox}{%
\begin{tikzpicture}[color=paperEdge,x=2.75cm,y=1cm,every node/.style={font=\small,inner sep=1pt}]
  \def\firstmark{.30}
  \pgfmathsetmacro{\sidelen}{sqrt(4+2*sqrt(2))}
  \draw[line width=.8pt] (0,0)--({\sidelen},0);
  \foreach \x in {0,{\sidelen}}{\draw[line width=.75pt] (\x,-.095)--(\x,.095);}
  \foreach \k in {0,1,2}{\draw[paperCut,line width=.85pt] ({\firstmark+\k},-.095)--({\firstmark+\k},.095);}
  \foreach \k in {0,1}{
    \draw[black!62,line width=.4pt] ({\firstmark+\k+.012},.235)--({\firstmark+\k+.988},.235);
    \node[anchor=south] at ({\firstmark+\k+.5},.255) {$1$};
  }
  \node[anchor=north] at (0,-.12) {$0$};
  \node[anchor=north] at (\firstmark,-.12) {$\ell_0$};
  \node[anchor=north] at ({\firstmark+1},-.12) {$\ell_0+1$};
  \node[anchor=north] at ({\firstmark+2},-.12) {$\ell_0+2$};
  \node[anchor=north] at ({\sidelen},-.12) {$u$};
\end{tikzpicture}%
}\ifdim\wd\figbox>\linewidth\sbox{\interbox}{\resizebox{\linewidth}{!}{\usebox{\figbox}}}\else\sbox{\interbox}{\usebox{\figbox}}\fi\ifdim\dimexpr\ht\interbox+\dp\interbox\relax>54bp\resizebox*{!}{54bp}{\usebox{\interbox}}\else\usebox{\interbox}\fi}\par\vspace{3bp}\captiontext{Figure 12\quad An original edge with three subdivision vertices when the smallest angle is $\pi/8$.}
\end{minipage}\par\smallskip%
Apply Lemma 2.5 with $g=\alpha$ ($\ell=3,4$) and discard $O(R)$ exceptional vertices in $B_R$ together with their neighborhoods of any fixed number of layers. The remaining full vertices have no cross-class seams, and the fan of corner angles at a remaining half-vertex has at most one cross-class seam. For the $\pi/6$ prototile, the direction index of $b$ has parity opposite to those of $a,c$. A radial $b$ edge from a nonexceptional full vertex can therefore match only an entire $b$ edge and is unsubdivided. For the $\pi/8$ prototile, the parity for $c$ is opposite to that for $a,b$. A radial $c$ edge from a nonexceptional full vertex must match a whole edge, as must an unsubdivided $b$ edge with a nonexceptional full endpoint.

\subsection*{7.3\quad Tile types, angle-fan paths, and balance equations for directed contact segments}

The labels $(q,\varepsilon)$ at the three corners of a tile, the sequences of subdivision-vertex degrees on its three original edges, and the whole-edge matching flags on its $a,b$ edges together specify its tile type $U$. An unsubdivided hypotenuse automatically matches a whole edge. For the $\pi/6$ prototile, solving $r+2s+3t+6\varepsilon=12$ for $3\le q\le8$ gives $20$ unordered vertex types. On each edge the subdivision-vertex degrees are recorded in nondecreasing order, and both directions are allowed when the record is read. For the $\pi/8$ prototile, solving $r+3s+4t+8\varepsilon=16$ for $3\le q\le10$ gives $18$ formal solutions. The only half-vertex type of degree greater than seven is $(r,s,t;\varepsilon)=(8,0,0;1)$, of degree $9$. No tile has a subdivision vertex of degree nine, so the straight-angle incidence row for 9-valent half-vertices forces this type to have frequency zero. For this prototile the subdivision-vertex degrees are recorded in the order induced by the oriented boundary. Enumerating the initial tile types by their total subdivision contribution $C_T$ in (6.5) gives $1\,959$ and $2\,091$ types for the two prototiles, respectively (Table 11).

For the $\pi/8$ prototile, the program generates the initial tile types in Table 11 using the relaxed rule that a $b$ edge with $j$ half-vertex endpoints may have up to $1+j$ subdivision vertices. It therefore retains $44$ redundant records in which both endpoints are full vertices and the $b$ edge has one subdivision vertex. The four columns $C_T=1,2,3,4$ contain $22,13,7,2$ such records, respectively. Removing them at the outset would give $2\,047$ initial types. Retaining these extra candidates preserves every actual tiling, so the nonexistence argument remains valid, and the column numbering agrees exactly with the archived matrix and Table 12.

\begin{paperTable}
\paperTableCaption{Table 11}{Initial tile-type counts for the two right-triangle prototiles, by total subdivision contribution $C_T$}
\begin{tabular}{ccccccccc}
\hline
\paperTableHead{$\alpha\setminus C_T$} & \paperTableHead{$0$} & \paperTableHead{$1$} & \paperTableHead{$2$} & \paperTableHead{$3$} & \paperTableHead{$4$} & \paperTableHead{$5$} & \paperTableHead{$6$} & \paperTableHead{Total}\\
\noalign{\vskip 2bp}
\hline
$\pi/6$ & $147$ & $206$ & $343$ & $410$ & $437$ & $294$ & $122$ & $1\,959$\\
$\pi/8$ & $184$ & $180$ & $208$ & $366$ & $438$ & $480$ & $235$ & $2\,091$\\
\hline
\end{tabular}
\end{paperTable}

At each nonexceptional vertex, read the angle fan one angle at a time as a finite-state path. At a full vertex the path starts on an admissible ray and closes after $q$ corner angles have been read. For the $\pi/6$ prototile, a full fan with $q\ge7$ contains an $\alpha$ or a $\gamma$ angle, so the path can start at its fully matched $b$ edge. For the $\pi/8$ prototile, a full fan with $q\ge5$ contains an acute angle, so the path can start at its fully matched hypotenuse. At a half-vertex, read from the side of the prescribed first endpoint of the edge carrying the straight angle (of length $u$) toward the side of its second endpoint, reading $q-1$ corner angles in all. On one side let $d$ be the distance from the subdivision vertex to the endpoint, let $s$ be the length of the edge of the corner tile abutting the carrying edge, and suppose there are $n$ further subdivision vertices on that side. If $n=0$, take the candidate range $(0,s)$ or $\{s\}$ according as $d<s$ or $d=s$. If $n\ge1$, the first segment has length $s$ and is followed by $n-1$ inner segments of length at least $1$ and a final segment of positive length. Hence $d\in(s+n-1,c)$. For the $\pi/8$ prototile, if the carrying edge has three subdivision vertices, its first segment toward the next subdivision vertex must have $s=1$. The sum of the candidate ranges on the two sides must contain $u$. The endpoints are compared exactly in $\mathbb Q(\sqrt3)$ and $\mathbb Q(\sqrt2,c)$ for the two prototiles, respectively. Working backward from the final layer, delete transitions that cannot reach a valid terminal state. For each actual angle fan, its neighboring tiles and the order of its endpoints determine a reading. Fix a path for this reading and count its transitions.

In the disk $B_R$, count the tile types $U$, unordered vertex types $\sigma$, whole-edge pairing types $\lambda$, and individual angle-fan transitions $e$. Double counting gives the following four classes of homogeneous linear balance equations. Omitting neighborhoods of any fixed number of layers around the disk boundary and the exceptional vertices introduces an error of only $O(R)$.
\begin{enumerate}
\item \textbf{Corner and subdivision-vertex incidences.} For each label $(q,\varepsilon,J)$ ($J\in\{\alpha,\beta,\gamma,\pi\}$), the number of incidences counted by tiles equals the number counted by unordered vertex types.
\item \textbf{Whole-edge pairings.} The number of fully matched original edges counted by tiles, classified by original edge type and endpoint labels, equals the sum of the contributions from the two sides of each whole-edge pairing.
\item \textbf{Flow along angle-fan paths.} The number of occurrences of an angle record counted by tiles equals the number of transitions that read that record. Along each path the inflow equals the outflow at every intermediate state. The number of subdivision vertices on edges carrying straight angles equals the number of half-fan paths starting there.
\item \textbf{Balance at the ends of a directed contact segment.} For each directed tiling edge, record the labels $(q,\varepsilon)$ at its endpoints, the types of original edge on its two sides, and the position of each endpoint on each tile (a corner or the index of a subdivision vertex; the two consecutive inner segments in Figure 12 have indices $1,2$). Include the invariants determined solely by the segment and its two tiles, concerning the portion from an endpoint to the first subdivision vertex, a complete edge abutting part of an original edge, and the third corner of an unsubdivided tile. Reading the same tiling edge in reverse interchanges the near and far endpoints, and the data from its two sides form an unordered pair independent of the way the angle fans are read at its ends. For each pair of mutually reversed directed records the difference of their counts is $O(R)$.
\end{enumerate}
Divide the counts in the disk by $f_R$. Since there are only finitely many variables, passage to a common convergent subsequence gives a nonnegative frequency vector $z=(x_U,v_\sigma,w_\lambda,p_e)$ satisfying the homogeneous system $Mz=0$ and the normalization $\omega=\sum_U x_U=1$ of the total tile-type frequency. Each tile has exactly $3$ corner angles and $3$ original edges. Each vertex uses at least $2$ corner angles, each whole-edge pairing uses $2$ original edges, and each transition uses exactly $1$ corner angle. Hence
\begin{equation}
2\sum_\sigma v_\sigma\le3\omega,\qquad 2\sum_\lambda w_\lambda\le3\omega,\qquad
\sum_e p_e=3\omega,\qquad \sum_j z_j\le7\omega.\tag{7.2}
\end{equation}

\subsection*{7.4\quad Integer dual weights and the contradiction}
The geometric enumeration and the integer verification play different roles in Algorithm 1. Steps 1--3 use exact arithmetic in algebraic number fields to construct the complete finite-state transition graph for angle fans and the sparse integer balancing matrix $M$. It follows that the limiting frequency vector $z$ of any actual tiling satisfies $z\ge0$, $Mz=0$, and (7.2). In Step 4 an independent integer verifier reads the archived matrix $M$ and integer row weights $(u_i)$ from the same release and checks the upper bound on the weighted sum in each column. This check requires only integer arithmetic.

\noindent\textbf{Algorithm 1\quad Constructing the directed contact-segment balancing matrix and verifying the integer dual weights}
\begin{enumerate}
\item \textbf{Enumerate the tile types and unordered vertex types.} Given $\alpha\in\{\pi/6,\pi/8\}$, enumerate the unordered vertex types $\sigma$ from the angle-sum equation. Generate the initial tile types $U$ using the subdivision bounds and whole-edge matching flags of Section 7.2 together with (6.5). For $\pi/8$, retain the $44$ candidates whose $b$-edge has two full-vertex endpoints and $1$ subdivision point, as allowed by the relaxed rule above. This reproduces the $2\,091$ initial types in Table 11 and preserves the column numbering of the archived matrix.
\item \textbf{Construct the finite-state transition graph for angle fans.} Extend the angle-reading transitions $e$ one layer at a time for full and half vertices. At a half-vertex, use the sets $(0,s),\{s\},(s+n-1,c)$ to check that the sum of the two sets of distances contains the carrier-edge length $u$, using exact arithmetic in $\mathbb{Q}(\sqrt{3})$ or $\mathbb{Q}(\sqrt{2},c)$. Impose the restrictions on cross-class seams from Lemma 2.5. Work backwards from the admissible terminal states, retaining only transitions that can reach one of them.
\item \textbf{Assemble the balancing matrix $M$ from the two ends of each contact segment.} Index the columns by the variables $z=(x_U,v_\sigma,w_\lambda,p_e)$. In the order used by the generator, form the four classes of homogeneous rows in Section 7.3, recording corner and subdivision-point incidences, whole-edge pairings, flow conservation along angle-fan paths, and differences between the counts of mutually reversed directed contact segments at their two ends. Output the sparse integer matrix $M$ with its row and column identifiers.
\item \textbf{Verify the column scores by integer arithmetic.} Read the archived matrix $M$ and the integer row weights $(u_i)$ obtained by linear programming, checking the row and column identifiers and SHA-256 checksums against those of the same release. If the rows have been permuted, permute $u_i$ according to the row identifiers. For each column $j$, compute in arbitrary-precision integer arithmetic
\begin{equation}
h_j=16\,\mathbf{1}_{\{j\text{ is a tile-type column}\}}+\sum_i u_i M_{ij},\tag{7.3}
\end{equation}
tabulate the values of $h_j$, and verify that $\max_j h_j\le2$.
\end{enumerate}
For example, when $\alpha=\pi/6$, the $4$-valent half-vertex with three angles $\beta=\pi/3$ and one straight angle corresponds to column $1962$. Its only nonzero coefficients are $-3$ in the $\beta$-incidence row (row $5$, with weight $553$) and $-1$ in the straight-angle incidence row (row $7$, with weight $-1660$). The column score is therefore $(-3)\cdot553+(-1)\cdot(-1660)=1$. Table 12 gives the distribution of $h_j$ obtained by summing every column of both sparse matrices in exact integer arithmetic.
\begin{paperTable}
\paperTableCaption{Table 12}{Sizes of the balancing matrices and distributions of their integer-weighted column scores for the two right triangles}
\begin{tabular}{cccccc}
\hline
\paperTableHead{Minimum angle $\alpha$} & \paperTableHead{Equations} & \paperTableHead{Columns} & \paperTableHead{$h_j\le0$} & \paperTableHead{$h_j=1$} & \paperTableHead{$h_j=2$}\\
\noalign{\vskip 2bp}
\hline
$\pi/6$ & $106\,722$ & $593\,511$ & $586\,623$ & $6\,847$ & $41$\\
$\pi/8$ & $74\,925$ & $404\,524$ & $400\,016$ & $4\,495$ & $13$\\
\hline
\end{tabular}
\end{paperTable}
For both matrices, Table 12 gives $\max_j h_j=2$. Taking the inner product of (7.3) with the nonnegative vector $z$ and using $Mz=0$ and (7.2), we obtain
\[
16\omega=\sum_j h_jz_j\le2\sum_j z_j\le14\omega,
\]
contrary to $\omega=1$. Thus neither right triangle admits an eleven-neighbor tiling. This proves Proposition 7.1. $\square$

\subsection*{7.5\quad Proof of Theorem 1 and its corollary}
\noindent\textbf{Proof of Theorem 1.} The nine convex monohedral tilings in Figure 1 realize the values $N\in\{6,\allowbreak 7,\allowbreak 8,\allowbreak 9,\allowbreak 10,\allowbreak 12,\allowbreak 14,\allowbreak 16,\allowbreak 21\}$ [7], proving sufficiency. Conversely, the planar six-neighbor theorem [9] and the upper bound in [14] give $6\le N\le21$ for every convex monohedral tiling of the plane with a common neighbor number. Of the seven integers in $[6,21]$ outside the list, Propositions 3.1, 4.1, and 5.1 exclude $\{17,18,19,20\}$, $15$, and $13$, respectively. For $N=11$, Proposition 6.1 excludes all convex quadrilateral prototiles, Proposition 6.2 reduces the triangular case to the two right triangles with minimum angles $\pi/6$ and $\pi/8$, and Proposition 7.1 excludes both. This proves both directions of Theorem 1.\hfill$\square$\par

As a direct consequence of Theorem 1, we can determine the minimum number $K(N)$ of convex polygonal prototiles in Problem C13 [4] for $N=11,13,15$.

\statement{Corollary 7.2}{$K(11)=K(13)=K(15)=2$.}
\noindent\textbf{Proof.} Theorem 1 characterizes all values for which $K(N)=1$, so $K(11),K(13),K(15)\ge2$. The eleven-neighbor tiling of G.~Fejes Tóth and the thirteen-neighbor tiling of Wegner described in [7] each use only two convex polygonal prototiles. The fifteen-neighbor construction in [8] also uses two convex prototiles. Hence $K(11),K(13),K(15)\le2$.\hfill$\square$\par

\subsection*{7.6\quad Data and code availability}
The \hyperlink{appendix-computations}{Appendix} contains the computational results and the exact certificate data. The programs and instructions are supplied in Public GitHub repository: https://github.com/wwuj/Classification-of-Common-Neighbor-Numbers-for-Convex-Monohedral-Plane-Tilings. Tables 9 and 10 retain the original angle-fan enumeration counts for comparison. The programs verify the exclusions for the corresponding prototiles using independent models. The contact-segment certificates for the three angle spectra in Table 9 and for $1:2:5$ have identifiers \texttt{coarse:831,768,309,615}, respectively, with the prefix \texttt{coarse:} understood in each case. The integer dual weights give the respective lower bounds $-366/10^9,-2358/10^9,0,-1176/10^9$ on the negative of the tile frequency. Each bound is greater than the value $-1$ required by an actual tiling.\par
For the first row of Table 10, put $\ell=b/a$. We construct a model using the eight generic types for each interval $1<\ell<\sqrt3$, $\sqrt3<\ell<2$, and $\ell>2$. We retain each local length inequality that can hold anywhere in the interval. Both full and half fans allow cross-class seams without restriction. The maximum weighted column coefficient is $H=2$ in each model, and the initial scores $D$ of the tile-type columns are $32,16,16$, respectively. By (7.2), an actual tiling would satisfy $D\omega\le 7H\omega$, contradicting $\omega=1$. The other fixed right-triangle models may use Lemma 2.5. The electronic appendix gives the weight vector for each model and its identifier.\par
\begin{paperTable}
\paperTableCaption{Table 13}{Programs for the computational checks}
\begin{tabular}{@{}>{\raggedright\arraybackslash}p{0.15\linewidth}>{\raggedright\arraybackslash}p{0.29\linewidth}>{\raggedright\arraybackslash}p{0.47\linewidth}@{}}
\hline
\paperTableHead{Location} & \paperTableHead{Program} & \paperTableHead{Reproducible result}\\
\hline
Tables 4, 5 & \texttt{reductions.jl} & Chain lengths for the three cyclic orders of each of six angle spectra. Local compatibility screening for the fixed triangles.\\
Tables 6, 7 & \texttt{reductions.jl} & $73\to26\to22$ angle spectra. Of $65$ cyclic orders, $8$ survive.\\
Table 9, $1:2:5$ & \texttt{triangle\_branches.jl} & Exclusion of the four specified angle spectra by contact-segment balancing.\\
Table 10 & \texttt{triangle\_branches.jl}, \texttt{reductions.jl} & Balancing certificates for the right-triangle branches, two-ended screening for $1:2:4$, and the integer certificate for $1:3:8$.\\
Tables 11, 12 & \texttt{terminal\_triangles.jl} & Counts in each tile-type column, all column scores of both matrices, and their maximum value $2$.\\
\hline
\end{tabular}
\end{paperTable}

\section*{Declaration of AI Use}

In this work, GPT (OpenAI) was used primarily to assist in optimizing the code for searching for and constructing tiling
patches. The authors take full responsibility for the code, computational
results, figures, and mathematical content of this paper.

\pdfbookmark[1]{References}{chapter-refs}
\section*{References}
\begingroup\fontsize{9bp}{10.6bp}\selectfont\setlength{\parskip}{0pt}
\par\hangindent=2em\hangafter=1\noindent [1] C. Adams. \emph{The Tiling Book: An Introduction to the Mathematical Theory of Tilings}. American Mathematical Society, Providence, 2022.\par
\par\hangindent=2em\hangafter=1\noindent [2] K. Bezdek. Mozaikok, amelyekben minden lapnak ugyanannyi szomszédja van. \emph{Matematikai Lapok}, 28 (1980), 297–303.\par
\par\hangindent=2em\hangafter=1\noindent [3] K. Bezdek. On planar tilings with finitely many sorts of tiles. In R. Bodendiek and R. Henn (eds.), \emph{Topics in Combinatorics and Graph Theory}, 79–85. Physica-Verlag, 1990.\par
\par\hangindent=2em\hangafter=1\noindent [4] H. T. Croft, K. J. Falconer, and R. K. Guy. \emph{Unsolved Problems in Geometry}. Springer, New York, 1991.\par
\par\hangindent=2em\hangafter=1\noindent [5] G. Fejes Tóth. Über Parkettierungen konstanter Nachbarnzahl. \emph{Studia Scientiarum Mathematicarum Hungarica}, 6 (1971), 133–135.\par
\par\hangindent=2em\hangafter=1\noindent [6] L. Fejes Tóth. Scheibenpackungen konstanter Nachbarnzahl. \emph{Acta Mathematica Academiae Scientiarum Hungaricae}, 20 (1969), 375–381.\par
\par\hangindent=2em\hangafter=1\noindent [7] L. Fejes Tóth. Tessellation of the plane with convex polygons having a constant number of neighbors. \emph{American Mathematical Monthly}, 82(3) (1975), 273–276.\par
\par\hangindent=2em\hangafter=1\noindent [8] E. Friedman and B. J. van der Zwaag. Constant neighbor dihedral tilings with 15, 32, and 43 neighbors. \emph{Geombinatorics}, 11(3) (2002), 74–77.\par
\par\hangindent=2em\hangafter=1\noindent [9] L. Huang, B. Sun, M. Wang, T. Wang, W. Zhang, and Y. Zhang. On a planar six-neighbor theorem and its application. \emph{Journal of Mathematical Analysis and Applications}, 523(2) (2023), 127020.\par
\par\hangindent=2em\hangafter=1\noindent [10] J. Liang, W. Chen, and E. Wang. Non-side-to-side tilings of the sphere by congruent triangles with an irrational angle. \emph{Journal of Algebra}, 693 (2026), 587–610.\par
\par\hangindent=2em\hangafter=1\noindent [11] J. Linhart. Scheibenpackungen mit nach unten beschränkter Nachbarnzahl. \emph{Studia Scientiarum Mathematicarum Hungarica}, 12 (1977), 281–293.\par
\par\hangindent=2em\hangafter=1\noindent [12] C. T. McMullen. Teichmüller curves in genus two: Torsion divisors and ratios of sines. \emph{Inventiones Mathematicae}, 165 (2006), 651–672.\par
\par\hangindent=2em\hangafter=1\noindent [13] M. Rao. Exhaustive search of convex pentagons which tile the plane. arXiv:1708.00274v1, 2017.\par
\par\hangindent=2em\hangafter=1\noindent [14] Y. Yang and E. Wang. Convex monohedral tilings: a sharp neighbor bound and rigidity in the equality case. \mbox{\href{https://arxiv.org/abs/2611.13664}{arXiv:2611.13664}, 2026.}\par
\par\hangindent=2em\hangafter=1\noindent [15] C. Zong. Can you pave the plane with identical tiles? \emph{Notices of the American Mathematical Society}, 67(5) (2020), 635–646.\par
\endgroup
\clearpage
\pdfbookmark[1]{Appendix. Computational certificates}{appendix-bookmark}
\hypertarget{appendix-computations}{}
\section*{Appendix. Computational certificates}
The tables below give the certificate bounds for the finite reductions and the two normalized solutions used in Section~7. 
\subsection*{Finite reductions and certificates for the remaining prototiles}

\noindent\textit{Quadrilaterals.}
For $N=13$, Section~5.1 reduces $27$ spectra by sixteen multiplicity or congruence exclusions, six radial-chain tests, and five direct arguments. All eighteen entries of Table~4 bound the length of a run of small angles by four, whereas five are necessary.

For $N=11$, the $58\,800$ angle systems ($5\,820$ singular) give $73$ spectra, of which $26$ pass the initial incidence tests. Integer combinations of the incidence equations and frequency inequalities exclude the following four. The least vertex-column coefficient is zero in each case.
\begin{paperTable}
\begin{tabular}{@{}lrrrr@{}}
\paperTableHead{Spectrum identifier} & \paperTableHead{8} & \paperTableHead{9} & \paperTableHead{17} & \paperTableHead{26}\\
Angle ratio & $1:6:7:8$ & $1:6:6:7$ & $2:5:7:12$ & $2:3:5:8$\\
Least tile coefficient & $55$ & $270$ & $31\,824$ & $365$
\end{tabular}
\end{paperTable}
Each weighted sum is nonpositive, contradicting positive tile mass. Integer witnesses of positive tile mass satisfy the same constraints for the other $22$ spectra. The 9-valent star test eliminates $57$ of their $65$ cyclic orders. Section~6.1 settles the remaining eight orders.

\noindent\textit{Triangle screening.}
The two-ended test gives Table~5 for $27$ prototiles at $N=13$, three at $N=15$, and two at $N=17$. At termination, each list is empty or has strictly negative maximum curvature. At $N=11$, the $33\,612$ configurations for $1:2:4$ and the $94\,136$ for $1:2:2$ are eliminated in thirteen and four rounds, respectively. Equal angles retain their position labels, and equal sides may match across labels.

For the five generic double-angle types without whole-edge subdivision, the initial counts at side orders $a<c<b$, $a<b<c$, $b<a<c$ are $4\,924$, $1\,392$, $4\,556$. The first two lists become empty after three and two rounds, respectively. The third retains four configurations after two rounds, with maximum curvature $-2/15$. At the four subdividable length triples in Section~6.2, in the order given there, all $6\,304$, $6\,595$, $5\,801$, $5\,649$ configurations are eliminated in three rounds. These tests use no orientation classes.

\noindent\textit{Contact-segment certificates at $N=11$.}
For each nonright spectrum below the integer multipliers give $-\omega\ge-L/10^9>-1$, contradicting unit tile frequency. The first three are the Table~9 spectra. The remainder cover $1:2:5$, $1:3:8$ (Table~10), seven spectra of family~(1) in Section~6.2, and the obtuse spectrum $1:2:6$.

For right triangles, $D$ is the initial tile-column score and $H$ the maximum weighted column score. Equation~(7.2) requires $D\omega\le7H\omega$, yet $D>7H$ in every row. For $\ell=b/a$, let $I_1=(1,\sqrt3)$, $I_2=(\sqrt3,2)$, $I_3=(2,\infty)$. The fixed models for $\pi/12,\pi/7$ include their additional vertex types.

\begin{paperTable}
\begin{minipage}[t]{.36\linewidth}\centering
\paperTableSubtitle{Nonright triangles}
\begin{tabular}{@{}lrr@{}}
\paperTableHead{Angle ratio} & \paperTableHead{Identifier} & \paperTableHead{$L$}\\
$2:3:7$&831&366\\
$2:3:8$&768&2358\\
$1:4:9$&309&0\\
$1:2:5$&615&1176\\
$1:3:8$&361&1185\\
$1:4:6$&400&180\\
$2:3:4$&1027&1152\\
$2:4:5$&930&747\\
$2:5:6$&771&519\\
$2:6:7$&664&285\\
$3:4:5$&1053&228\\
$4:5:7$&1052&267\\
$1:2:6$&523&702
\end{tabular}
\par\end{minipage}\hspace{1.6em}%
\begin{minipage}[t]{.48\linewidth}\centering
\paperTableSubtitle{Right triangles}
\begin{tabular}{@{}llrrr@{}}
\paperTableHead{Parameter} & \paperTableHead{Key} & \paperTableHead{Tile types} & \paperTableHead{$D$} & \paperTableHead{$H$}\\
$\ell\in I_1$&\texttt{i1}&1272&32&2\\
$\ell\in I_2$&\texttt{i2}&1779&16&2\\
$\ell\in I_3$&\texttt{i3}&2299&16&2\\
$\ell=2$&\texttt{l2}&1305&16&2\\
$\alpha=\pi/5$&\texttt{e36}&1535&16&2\\
$\alpha=3\pi/14$&\texttt{e38}&1138&32&2\\
$\alpha=\pi/4$&\texttt{iso}&418&16&0\\
$\alpha=\pi/10$&\texttt{e18}&1944&32&2\\
$\alpha=\pi/12$&\texttt{e15}&1786&16&2\\
$\alpha=\pi/7$&\texttt{e25}&2025&16&2
\end{tabular}
\par\end{minipage}
\end{paperTable}

\noindent\textit{Coverage of the interval models.}
With $(a,b,c)=(1,\ell,\sqrt{1+\ell^2})$, the eight generic types have equal acute-angle multiplicities. Weights $1,1,2$ on the three angles sum to eight on a full fan and four on the nonstraight angles of a half-fan. The degree bounds at acute corners, right-angle corners, and subdivision vertices are $10,9,8$. Between consecutive subdivision vertices lies a complete opposite edge. Two such edges on one side both have length one since $b+1>c$. Section~6.2 excludes three consecutive whole short sides. A side with $k\ge1$ subdivision vertices and $j$ full endpoints has length at least $k-1+j$. The short side has at most one subdivision vertex and has none if either endpoint is full.

At a half-vertex the two end distances along the straight angle sum to the length of its carrier edge. Fixed end distances give the breakpoints $c=2$ and $b=2$. A comparison $u+v\ell+w\sqrt{1+\ell^2}>0$ with integer coefficients is retained if it holds anywhere in the interval, as tested by one-sided endpoint limits and any interior maximum. Equality at the interior lower bound $k-1+j$ for $b$ or $c$ is covered by strict increase to its right. Allowing different comparisons to hold at different parameters includes every actual configuration. In the interval models adjacent tiles may belong to different orientation classes anywhere in a full or half-fan. For fixed prototiles satisfying Lemma~2.5, nonexceptional full fans have no such seams, and half-fans have at most one internal seam. The isosceles model labels equal legs consistently within each pair of perpendicular directions. Fixed rational-angle models use outward length bounds and retain undecided comparisons. The value $\ell=\sqrt3$ belongs to Section~7.

Tables~9 and~10 retain the original fan counts. The first row of Table~10 gave $2231\to509\to259\to142\to121\to112\to112$, testing half-fans first, then full and half-fans. Its $410$ incidences comprise $163$ full-vertex corners, $173$ half-vertex corners, and $74$ straight angles. The $\pi/10$ row used $519$ incidence and $418$ endpoint weights. The complete original input signatures and weight vectors were not archived. The electronic appendix supplies the thirteen independent nonright matrices with multipliers, and the row weights and matrix hashes for the ten regenerated right-triangle models.

For $1:3:8$, the eight weights of Table~10 are $(-7,-7,14,0)$ at $X=(1,1,1;1)$ and $(-1,-1,0,6)$ at $Y=(3,3,0;1)$, in $(\alpha,\beta,\gamma,\text{straight angle})$ order. Their sum around each vertex is zero, and the two tile totals are $0+6$ and $-1-7+14+0$. For $1:2:6$, the sides are proportional to $1,x,x^2-1$ with $x=2\cos(\pi/9)$. The irreducible cubic $x^3-3x-1=0$ gives their rational linear independence.

\hypertarget{appendix-terminal}{}
\subsection*{Normalized solutions for the two right triangles}

For each of the two triangles in Proposition 7.1, the first three groups of balance equations in Section 7.3 admit a nonnegative rational solution with tile frequency $\omega=1$. Write $M_1,M_2,M_3,M_4$ for the successive groups of rows in the matrix $M$ of that section. Their row ranges in the order of Algorithm~1 are as follows. All row and column indices start at $1$.

\begin{paperTable}
\begin{tabular}{@{}lrr@{}}
 & \paperTableHead{$\alpha=\pi/6$} & \paperTableHead{$\alpha=\pi/8$}\\
Corner and subdivision-vertex incidences ($M_1$) & $1$--$28$ & $1$--$36$\\
Whole-edge pairings ($M_2$) & $29$--$234$ & $37$--$285$\\
Flow along angle-fan paths ($M_3$) & $235$--$102839$ & $286$--$70812$\\
Balance at the two ends of a contact segment ($M_4$) & $102840$--$106722$ & $70813$--$74925$
\end{tabular}
\end{paperTable}

The following lists specify both solutions. For the indicated denominator $d$, an index $j$ on the line labeled $k$ has $z_j=k/d$. Every unlisted coordinate is zero. The first $1959$ columns for $\pi/6$ and the first $2091$ columns for $\pi/8$ are the tile types from Table~11.

\begin{paperTable}
\paperTableSubtitle{Smallest angle $\pi/6$, denominator $d=12$.}
\begin{tabularx}{.94\linewidth}{@{}r@{\qquad}>{\raggedright\arraybackslash}X@{}}
\paperTableHead{$k$} & \paperTableHead{Column indices $j$ with $12z_j=k$}\\
1 & 1977, 2513, 2532, 2581, 2674, 2688, 2700, 2716, 2719, 3993, 4011, 4015, 4020, 186012, 186023, 186140, 186270, 186692, 186799, 186947, 186971\\
2 & 1991, 2032, 2101, 2102\\
3 & 1961\\
4 & 902, 916, 949, 1966, 1988, 2027, 496731, 497291, 498735, 501659\\
\end{tabularx}
\end{paperTable}

The three tile types at columns $902,916,949$ each have frequency $1/3$ and a right angle at a 4-valent full vertex. In the first type, both acute corners are 5-valent half-vertices and the hypotenuse has one 5-valent subdivision vertex. The other two types are unsubdivided. Their acute corners are a 5-valent half-vertex and an 8-valent full vertex, with the two acute-angle labels interchanged. Thus (6.5) reads $4+5+5+3=17$ in the first case and $4+5+8=17$ in the other two.

\begin{paperTable}
\paperTableSubtitle{Smallest angle $\pi/8$, denominator $d=20$.}
\begin{tabularx}{.94\linewidth}{@{}r@{\qquad}>{\raggedright\arraybackslash}X@{}}
\paperTableHead{$k$} & \paperTableHead{Column indices $j$ with $20z_j=k$}\\
1 & 2144, 2187, 2195, 2198, 22229, 22362, 22395, 22735, 22816, 22839, 24576, 24714, 24872, 24999, 25021, 25028\\
2 & 1526, 1766, 1904, 1923, 2002, 2094, 2095, 2096, 2100, 2124, 2175, 2176, 2189, 2211, 11181, 11298, 11338, 11416, 11421, 12656, 12750, 12761, 12809, 12815, 32719, 32763, 32925, 33152, 33313, 33334, 158222, 158626, 159823, 370897, 370901, 370921, 370960, 371005\\
3 & 2132, 2133, 2240\\
4 & 1905, 2099, 2212\\
6 & 1853\\
\end{tabularx}
\end{paperTable}

There are $36$ nonzero coordinates for $\pi/6$ and $61$ for $\pi/8$. In each case the numerators in the tile columns sum to $d$. The total masses $\sum_j z_j$ are $72/12=6$ and $119/20$, respectively, both within the bound $7\omega$ of (7.2). To check the equations, multiply each indicated column of $M$ by its listed numerator and sum. This gives $M_i(dz)=0$ for $i=1,2,3$. In $M_4(dz)$ exactly $10$ entries are nonzero for $\pi/6$ and $12$ for $\pi/8$. For example, row $102948$ gives $-1$ for the first numerator vector, and row $70862$ gives $-4$ for the second. These residuals exhibit contact records whose counts at the two ends disagree. Thus the two vectors satisfy the first three groups of equations but cannot be frequency vectors of tilings.

For the full system, summing down each column with the integer row weights of Section~7.4 gives $\max_j h_j=2$ in (7.3) for both triangles. Thus (7.2) would give $16\omega\le14\omega$, contradicting $\omega=1$.
\end{document}